%% file: main.tex
\documentclass[11pt,reqno]{amsart}
\usepackage[letterpaper,hmargin=1.14in,vmargin=1.08in,headheight=14pt]{geometry}
\usepackage[T1]{fontenc}
\usepackage{lmodern,amssymb,mathtools,booktabs,array,microtype,graphicx}
\usepackage{tikz}
\usetikzlibrary{arrows.meta,calc,decorations.markings}
\definecolor{ink}{RGB}{19,63,92}
\definecolor{sea}{RGB}{0,103,108}
\definecolor{ochre}{RGB}{157,67,26}
\usepackage[colorlinks,linkcolor=ink,citecolor=ink,urlcolor=ink,bookmarksnumbered]{hyperref}
\hypersetup{pdftitle={Double slice genera of small knots and the effect of a pair of bands},
 pdfauthor={Bo Peng},pdfsubject={Geometric topology}}
\ifdefined\pdfinfoomitdate\pdfinfoomitdate=1\fi
\ifdefined\pdftrailerid\pdftrailerid{}\fi
\newtheorem{theorem}{Theorem}[section]
\newtheorem{lemma}[theorem]{Lemma}
\newtheorem{prop}[theorem]{Proposition}
\newtheorem{cor}[theorem]{Corollary}
\newtheorem{mainthm}{Theorem}

\theoremstyle{definition}
\newtheorem{ex}[theorem]{Example}
\newtheorem{computation}[theorem]{Computation}
\theoremstyle{remark}
\newtheorem{remark}[theorem]{Remark}
\newcommand{\Z}{\mathbb Z}
\newcommand{\Q}{\mathbb Q}
\newcommand{\F}{\mathbb F}

\newcommand{\ds}{g_{\mathrm{ds}}}
\newcommand{\dst}{g_{\mathrm{ds}}^{\mathrm{top}}}
\newcommand{\K}{11\mathrm a_{327}}

\newcommand{\ka}[2]{#1\mathrm a_{#2}}
\newcommand{\kn}[2]{#1\mathrm n_{#2}}
\newcommand{\Spinc}{\operatorname{Spin}^{c}}

\newcommand{\HF}{\widehat{\mathit{HF}}}

\newcommand{\unit}{\mathbf{1}}
\newcommand{\arx}[1]{\href{https://arxiv.org/abs/#1}{arXiv:#1}}
\newcommand{\urlfile}[1]{\texttt{\detokenize{#1}}}
\DeclareMathOperator{\coker}{coker}
\DeclareMathOperator{\Tor}{Tor}

\DeclareMathOperator{\Hom}{Hom}
\DeclareMathOperator{\rk}{rk}
\DeclareMathOperator{\lk}{lk}

\DeclareMathOperator{\sign}{sign}
\DeclareMathOperator{\diag}{diag}
\DeclareMathOperator{\per}{per}
\DeclareMathOperator{\vol}{vol}
\numberwithin{equation}{section}
\allowdisplaybreaks[1]
\begin{document}
\title[Double slice genera of small knots]{Double slice genera of small knots\\
and the effect of a pair of bands}
\author{Bo Peng}
\address{Institute of Mathematical Sciences, ShanghaiTech University}
\date{}
\begin{abstract}
We determine the smooth double slice genera of forty-two prime knots
with at most twelve crossings. In particular, $\ka{12}{1019}$ and
$\ka{12}{1202}$ are doubly slice, whereas $\kn{11}{73}$ has double
slice genus one. The obstruction for $\kn{11}{73}$ uses the integer
content of a twisted Alexander determinant. For $\kn{12}{379}$ we
compare a lifted longitude with the intersection form of a definite
cover. The remaining knot in our list, $\K$, has topological double
slice genus two and smooth double slice genus two or three.
We compute the correction terms of its three-fold branched cover
and use the homology classes of two bands to obstruct smooth
sliceness of the knot obtained by surgery. The obstruction detects
knots with trivial Alexander polynomial.
\end{abstract}
\maketitle
\input{introduction}
\input{movies}
\input{lower}
\input{definite}
\input{longitude}
\input{exception}
\input{characters}
\input{floer}
\input{fillings}
\input{traces}
\input{finite}
\appendix
\input{appendix_data}

\input{crosscheck}
\input{enumeration}

\input{references}
\section*{Tool Use}
The author used OpenAI's GPT~6.3 Astra to develop proofs, search
for counterexamples, locate references, and write and test code.
The model also drafted and revised the manuscript, prepared the
\LaTeX{} source and TikZ figures, and checked arguments and
computations in separate sessions.

The computations used Spherogram for knot diagrams, SnapPy for
branched covers and triangulations, and \texttt{knot-floer-homology}
for the $\tau$ invariant. Custom Python programs used FLINT for
exact matrix and polynomial arithmetic. The finite band searches
used C++ with OpenMP and OpenCL kernels. The ancillary files
give the programs, certificates and instructions for reproducing
the calculations.

The author takes responsibility for the mathematical claims,
computations and exposition.
\end{document}

%% file: introduction.tex
\section{Introduction}\label{sec:intro}

A slice disk for a knot $K$ can be doubled along $K$. The resulting
sphere in $S^4$ may be knotted. One can ask whether a different choice
of disk on one or both sides of the equator makes the sphere unknotted.
Allowing the two sides to have positive genus gives a way to measure
the failure of such a construction.

Following Livingston and Meier~\cite{LM}, let $\ds(K)$ be the least
genus of a smooth, closed, connected, orientable unknotted surface in
the standard $S^4$ transverse to the equatorial $S^3$ with section $K$.
Here an unknotted surface bounds an embedded handlebody. We write
$\dst$ for the locally flat analogue, with a product collar along the
section. Cutting a surface along the single circle $K$ gives two
connected surfaces whose genera add. Conversely, the boundary of a
thickening of a Seifert surface gives an unknotted surface. Thus
\[
                 2g_4(K)\leq\ds(K)\leq 2g_3(K).
\]
The first inequality uses no information about how the two sides fit
together. We will need that information even for some knots of slice
genus one.

Livingston and Meier~\cite[Question~4.7]{LM} left four candidates for
smooth double sliceness through twelve crossings. Piccirillo's theorem
on the Conway knot~\cite{Pic} rules out $\kn{11}{34}$. The other three
have the following answers.

\begin{mainthm}\label{thm:three}
The knots $\ka{12}{1019}$ and $\ka{12}{1202}$ are smoothly doubly
slice. The knot $\kn{11}{73}$ has smooth double slice genus one.
\end{mainthm}

Two pairs of bands on each of the first two knots give the required
disks. The point is to place all four bands on the same diagram. After
interchanging the heights of disjoint saddles we see an unknot in the
middle and unlinks at every regular level. For the third knot we work
in the three-fold cyclic cover of the exterior. Two disks cutting out an
unknotted sphere would have to account between them for all sixteen
binary characters. At most four can extend over either disk. One
determinant in the proof is $-7(t-1)^4$. Passing to rational coefficients
would lose the obstruction supplied by the factor $7$.

Karageorghis and Swenton~\cite{KS} determined the genera of 2,909 of
the 2,977 prime knots through twelve crossings. For subsequent band
constructions see Boden et al.~\cite{Boden} and Brejevs and
Feller~\cite{BF}. Of the 55 nonsingleton intervals in the December 16,
2026 distribution of KnotInfo~\cite{KI}, twelve were settled by the
linking form obstruction in~\cite{Peng}. We consider the other 43.

\begin{mainthm}\label{thm:table}
The smooth double slice genera of the knots in Table~\ref{tab:values}
are as indicated. For the remaining knot,
\[
                 \dst(\K)=2,\qquad 2\leq\ds(\K)\leq3 .
\]
\end{mainthm}

\begin{table}[htbp]
\centering
\caption{Smooth double slice genera. The subscripts on one line
belong to the knot family in the middle column.}\label{tab:values}
\begin{tabular}{@{}ccl@{}}
\toprule
$\ds$ & Family & Subscripts\\
\midrule
0 & $12\mathrm a$ & $1019,1202$\\
\addlinespace
1 & $11\mathrm n$ & $73$\\
  & $12\mathrm a$ & $631,990$\\
\addlinespace
2 & $10$ & $103$\\
  & $11\mathrm a$ & $135,155$\\
  & $11\mathrm n$ & $71,75,167$\\
  & $12\mathrm a$ & $164,166,177,247,298,327,413,449,493,750,$\\
  && $971,1085,1194,1200,1226$\\
  & $12\mathrm n$ & $147,334,388,396,460,480,524,537,555,583,$\\
  && $737,813,846$\\
\addlinespace
3 & $12\mathrm a$ & $735$\\
  & $12\mathrm n$ & $379,577$\\
\bottomrule
\end{tabular}
\end{table}

There are two ways in which a proposed genus-two section can fail.
For $\ka{12}{735}$ and $\kn{12}{577}$ one side of the double branched
cover would give a primitive embedding of a definite lattice into
a diagonal lattice. The roots of this lattice already force a
dependence modulo three. For $\kn{12}{379}$ both sides can have
torsion. The two sides then force a particular character to extend
over one of them. Passing to the associated cover makes the
intersection form positive definite, while the lifts of the
ramification surface have negative square.

The knot $K=\K$ gives a different problem. It bounds a smooth
punctured torus. In the locally flat category there is even a
punctured torus with unknotted double, by the computation of the
algebraic genus in~\cite{FL,Lewark}. We will describe a pair of
bands on $K$ with an instructive property. The resulting knot $J$
has Alexander polynomial one. Capping the two saddles with a locally
flat disk gives a surface whose double is topologically unknotted.
Yet $J$ has no smooth slice disk. To see the obstruction we keep
track of where the bands lie on $K$.

For an oriented knot $L$, let $\Sigma_r(L)$ denote the cyclic cover
of $S^3$ of degree $r$ branched along $L$. Put $Y=\Sigma_3(K)$ and
choose the mirror of $K$ of signature $-2$, with the right-handed
trefoil of signature $-2$. The four spin structures of $Y$ include
a unique one fixed by the deck group, denoted by $\mathfrak s_0$.

\begin{mainthm}\label{thm:cover}
The manifold $Y$ is a hyperbolic L-space with
$H_1(Y)\cong(\Z/80)^2$. Its correction terms at all four spin
structures equal $1$. In the coordinates of
Section~\ref{sec:grading}, the integers
$D(x)=80d(Y,\mathfrak s_0+x)$ range from $-118$ to $138$.
The deck transformations act on row vectors through the group generated by
\[
                  C=\begin{pmatrix}0&17\\47&79\end{pmatrix}\pmod {80}.
\]
\end{mainthm}

The calculation starts with a genus-four Heegaard diagram. Of the
possible entries of its differential, only a portion come from
rectangles whose counts are immediate. We leave the other counts
unspecified. A cancellation with a single possible incoming or
outgoing arrow gives a smaller complex without introducing any new
entries. For a fixed basepoint this procedure stalls in some
$\Spinc$ structures. Moving the basepoint changes which arrows
can occur. Eight choices together suffice, and their overlaps allow
us to compare the gradings.

\begin{mainthm}\label{thm:example}
In the five-strand braid
\[
 w=(1,1,2,-1,\,-3,-2,1,-2,4,3,-2,3,3,4)
\]
for $K$, insert $(4,3,2,-1,-1,-2,-3,-4)$ after the fourth letter.
The knot $J$ obtained by closing this braid has $\Delta_J=1$ and
is not smoothly slice.
\end{mainthm}

The two central negative crossings of the inserted word are the
saddles in this example. Each saddle gives a pair of relative classes
in the three-fold cover of the trace. Their boundaries in $Y$ and
the orders of the covers obtained using just one saddle determine
the dual intersection form up to a short list. For $J$ the list has
two entries. Both violate the correction-term inequality. In contrast,
if one forgets the bands, several rank-four lattices pass every
correction-term inequality with a suitable identification of their
discriminant groups.

Sections~\ref{sec:movies}--\ref{sec:exception} prove
Theorems~\ref{thm:three} and~\ref{thm:table} independently of the
Floer calculation. Sections~\ref{sec:characters}--\ref{sec:traces}
study how the two sides of $K$ restrict one another and prove
Theorems~\ref{thm:cover} and~\ref{thm:example}.
Section~\ref{sec:finite} applies the marked obstruction to two finite
lists of band pairs. We count marked pairs, so the same terminal
knot may occur many times.

\subsection*{Conventions}
Homology has integral coefficients unless otherwise specified.
We use the boundary orientation with the outward normal first.
We identify $H_1$ of an oriented closed three-manifold with $H^2$
by Poincar\'e duality. A braid word is read from the top down,
and a positive letter $i$ means that strand $i$ passes over strand
$i+1$. In the oriented plane, with the viewer on the positive side,
we number these strands from right to left. Thus the ordered
tangents (over, under) give the positive orientation at a positive
letter. We specify the separate planar convention for plats in
Appendix~\ref{app:search}.
An overbar on an integer or letter denotes its inverse.
Mirroring and reorienting a knot preserve both double slice genera.
All the computations use the diagrams specified below and in
Appendix~\ref{app:diagrams}. The accompanying programs check finite
identities and sequences of diagram moves.

%% file: movies.tex
\section{Putting the bands on one diagram}\label{sec:movies}

Write $U_r$ for the $r$-component unlink. A link is \emph{weakly
doubly slice} if it occurs as an oriented section of a single unknotted
sphere. For a knot this is ordinary double sliceness. We allow a
simultaneous reversal of orientations. A band is a rectangle meeting
the link in two opposite edges. Surgery replaces these by the other
two edges. All bands used below are coherent, meaning that the saddle
trace is oriented compatibly with the given link.

\subsection{Changing the order of the saddles}
If several bands on a link $L$ are disjoint, write $L_S$ for the
result of using those indexed by $S$. We sometimes omit $L$ and write
$AB$ for $L_{\{A,B\}}$. In moving between two such sections, deleting
a letter means doing the dual surgery. Once the boxes containing the
saddles are fixed, one may vary their heights independently. Indeed,
away from these boxes the trace is a product. Inside each box we
translate the critical level by an isotopy supported away from its
boundary. This also explains why identifying the link type at an
intermediate level alone would give too little information.

We use two facts about unknotted surfaces. First, Donald's
criterion~\cite[Proposition~2.4]{Donald} applies to a sphere with an
unknot at level zero, all minima below zero, all maxima above zero
and every regular section completely split. All our applications have
unlinks at the regular levels of the reordered movie. Second, $r$
oriented band moves from a weakly doubly slice link give a section of
an unknotted surface of genus at most $r$
\cite[Proposition~2]{BF}. Geometrically, one places the saddle in a
collar on one side and its reverse on the other. Together these
attach a tube to the sphere. A compatible tube on an unknotted
orientable surface is an ordinary stabilization, as its peripheral
group maps onto the exterior group~\cite[Lemma~3]{BS}. This
description also works for successive moves with disconnected
intermediate links.

\begin{lemma}\label{lem:interchange}
The following conditions on disjoint bands on a knot $L$ suffice for
the indicated bounds.
\[
\begin{array}{ccl}
\toprule
\text{Bands}&\text{Unlink conditions}&\text{Bound}\\
\midrule
 A,B,C,D & AB=CD=U_3,\quad ABC=ACD=U_2,\quad ABCD=U_1 &\ds(L)=0\\
 A,B,C   & AB=U_3,\quad AC=U_1,\quad ABC=U_2 &\ds(L)\le1\\
 A,B,C,D & ABC=ABD=U_2,\quad ABCD=U_1 &\ds(L)\le2\\
\bottomrule
\end{array}
\]
Here each equality of links means ambient isotopy.
\end{lemma}

\begin{proof}
In the first case start with $AB$, undo $B$ and $A$, then perform
$C$ and $D$. Cap off each end by three standard disks. The movie
contains $L$ and has Euler characteristic $6-4=2$. After interchanging
the saddles its regular levels between the caps are
\[
 AB\longrightarrow ABC\longrightarrow ABCD
           \longrightarrow ACD\longrightarrow CD .
\]
The component counts are $3,2,1,2,3$. Thus every component reaches
the middle circle, and we have a connected oriented sphere. Put this
circle at level zero and apply Donald's criterion. Undoing the
interchange puts $L$ back on the unknotted sphere.

In the second case the movie $AB\to A\to AC$ can be read as
$AB\to ABC\to AC$. Its component counts are now $3,2,1$.
Cap with three disks below and one above, and choose level zero just
below the upper disk. We have a connected sphere since both saddles
are fusions and $4-2=2$. In the third case interchange the saddles in
$ABC\to AB\to ABD$ to obtain $ABC\to ABCD\to ABD$.
The component counts are $2,1,2$, and the four disks again give a
connected sphere. Each reordered sphere satisfies Donald's criterion.
It follows that $L_A$ in the second case and $L_{AB}$ in the third
are weakly doubly slice. The dual bands take them back to $L$ in
one and two moves respectively.
\end{proof}

\begin{figure}[htbp]
\centering
\begin{tikzpicture}[x=2.46cm,y=1cm,>=Stealth,
 every node/.style={font=\small,inner xsep=1.6pt,inner ysep=1.5pt},
 arrowstep/.style={->,line width=.7pt}]
 \foreach \x/\a/\b in {0/{L_{AB}}/{L_{AB}},1/{L_A}/{L_{ABC}},2/{L}/{L_{ABCD}},3/{L_C}/{L_{ACD}},4/{L_{CD}}/{L_{CD}}}{
   \node (a\x) at (\x,1.04) {$\a$};
   \node (b\x) at (\x,0) {$\b$};
 }
 \foreach \x/\y/\aboveop/\belowop in {0/1/-B/+C,1/2/-A/+D,2/3/+C/-B,3/4/+D/-A}{
   \draw[arrowstep,ink] ({\x+.23},1.04)--node[above=2pt] {$\aboveop$} ({\y-.23},1.04);
   \draw[arrowstep,sea] ({\x+.23},0)--node[above=2pt] {$\belowop$} ({\y-.23},0);
 }
 \foreach \x/\n in {0/3,1/2,2/1,3/2,4/3}{
   \foreach \i in {1,...,\n}
    \draw[line width=.65pt] ({\x+.156*(\i-(\n+1)/2)},-.51) circle [radius=.143cm];
 }
\end{tikzpicture}
\caption{Two orders for the same four saddles. The upper path
exhibits the desired section. The lower path exhibits an unknot
between the two fusions and the two fissions.}\label{fig:order}
\end{figure}
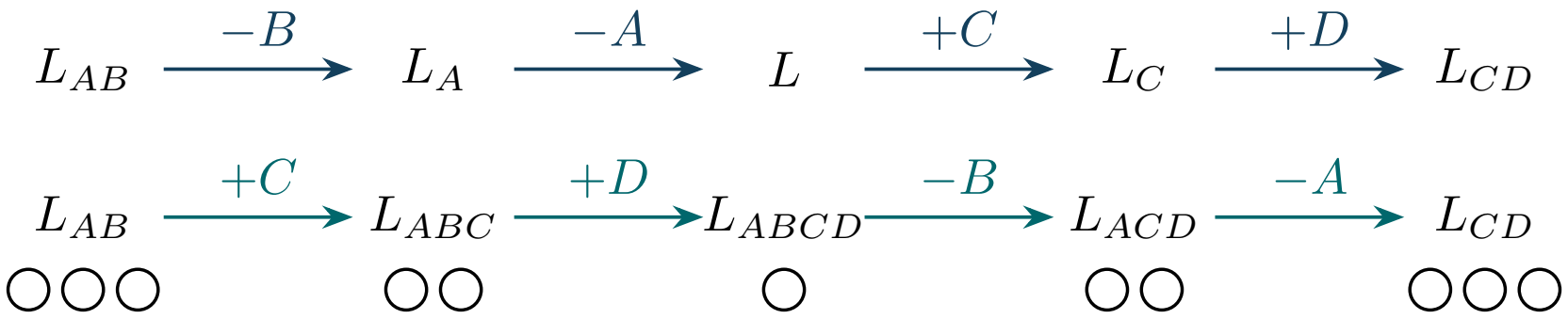

\subsection{Two doubly slice knots}
Here is a compact way to specify the rectangles, including their
mutual positions. At cut $i$ of a braid, just after the first $i$
letters, introduce the cancelling word $u u^{-1}$. A band at the
middle replaces the parallel strands in positions $|j|,|j|+1$ by
the crossing $j$. This is the inverse of oriented resolution.
We denote the band by $(i,u,j)$. Give distinct bands disjoint height
intervals, in the indicated order at equal cuts. Leaving a band unused
then removes just its insertion. This realizes all subwords on a
single marked link. In tables $\varnothing$ denotes the empty word.

\begin{prop}\label{prop:ds}
Both $\ka{12}{1019}$ and $\ka{12}{1202}$ are smoothly doubly slice.
\end{prop}
\begin{proof}
Use the five- and seven-strand words, respectively,
\[
\begin{split}
 &(-1,2,-3,4,-1,2,-3,-1,2,4,-3,4),\\
 &(-1,2,-1,2,-3,-2,4,-3,-2,5,4,-3,4,-5,6,-5,4,6).
\end{split}
\]
The bands in order of height are
\[
\begin{array}{c@{\quad}rl@{\qquad}rl}
\toprule
 &\multicolumn{2}{c}{\ka{12}{1019}}&
  \multicolumn{2}{c}{\ka{12}{1202}}\\
\midrule
 &A&(0,(1,-2),3)       & A&(2,\varnothing,3)\\
 &B&(0,(4,3,-2),-3)    & C&(5,(4,3,-2),3)\\
 &C&(7,(2,4,-3),-4)    & D&(8,(-3,-4,-4,5),-6)\\
 &D&(11,(1,-2,4,3,2,-1),2) & B&(8,(-4,-4,5),-6)\\
\bottomrule
\end{array}
\]
For instance, in $AB$ on the first knot the prefix at cut zero is
\[
 (1,-2,3,2,-1)\,(4,3,-2,-3,2,-3,-4).
\]
In $ABCD$ on the second knot the box for $D$ precedes the box for
$B$ at cut eight. The following calculation records the number of
Reidemeister moves to a crossing-free diagram. The last row gives the
number of circles left in both cases.
\[
\begin{array}{c|rrrrr}
 & AB&CD&ABC&ACD&ABCD\\\hline
 \ka{12}{1019}&29&34&25&28&34\\
 \ka{12}{1202}&36&42&39&39&44\\
 \text{circles}&3&3&2&2&1
\end{array}
\]
We describe the finite verification explicitly. At a crossing list
the four half-edges cyclically, starting under, and let $a$ exchange
the ends of each diagram edge. With $r$ the one-step rotation at a
crossing, a face is a cycle of $a r$. Erase a monogon, or a bigon
with one strand above the other at both ends, by tracing straight
through the deleted crossings. On a triangular face with a top and a
bottom strand interchange the order of the two crossings along each
side. Iterate, keeping any circles that lose their last crossing.
For $AB$ on the second knot one also inserts a bigon. The face
lists and a check of the inverse move are given in
Appendix~\ref{app:diagrams} and the two accompanying movie files.
These operations prove the five unlink conditions in the first line
of Lemma~\ref{lem:interchange}. Figure~\ref{fig:order} gives the two
orders of the saddles.
\end{proof}

\subsection{Two moves to a section of a sphere}
For six knots one can go straight to a known doubly slice knot.
Here and below the starting words are specified in Appendix~\ref{app:diagrams}.
The last column counts moves to the indicated diagram up to mirror.
\[
\begin{array}{cllcr}
\toprule
 L&A&B& L_{AB}&\text{Moves}\\
\midrule
 \ka{12}{449}&(16,(-4),3)&(16,(3,-2,-2),-1)&U_1&43\\
 \ka{12}{750}&(2,\varnothing,-1)&(5,\varnothing,-3)&9_{46}&9\\
 \kn{12}{524}&(1,(-4,-3,2),1)&(14,(5),4)&10_{155}&21\\
 \kn{12}{537}&(0,(-2),1)&(7,(-3,-2,-2),1)&10_{155}&36\\
 \kn{12}{555}&(11,\varnothing,1)&(15,\varnothing,2)&9_{46}&14\\
 \kn{12}{846}&(9,\varnothing,-3)&(12,(4),-3)&\kn{12}{636}&9\\
\bottomrule
\end{array}
\]
In the nontrivial cases the final edge pairing agrees with that of
the indicated knot by a bijection preserving cyclic orders and heights
up to global reversals. These three endpoints occur in
\cite[Theorem~1.2]{LM}. Applying the two dual bands gives $\ds(L)\le2$.

For twenty-six further knots the intermediate link itself is worth
keeping. The four bands of Table~\ref{tab:bands} take $L$ to $L_{AB}$
and exhibit $L_{AB}$ as a section of a sphere by the third line of
Lemma~\ref{lem:interchange}. In particular $L_{AB}$ has three
components for $\ka{11}{135}$, $\kn{12}{480}$ and $\kn{12}{813}$.
Requiring a knot at this stage would discard these constructions.
Here is one of the calculations in braid notation.
\begin{ex}\label{ex:75}
Use lower-case letters $a,b,c,d$ for the successive generators
and upper-case letters for their inverses in a braid word. In this
example a sans serif letter such as $\mathsf A$ denotes a band.
For $\kn{11}{75}$ move the initial letter of $AAbbbACBBBC$ to the
end, conjugate by the half twist on four strands, and stabilize by
$d$. This gives $CbbbCABBBACd$. The four boxes, in order, are
\[
\begin{array}{c|rrrr}
 &\mathsf A&\mathsf C&\mathsf D&\mathsf B\\\hline
 \text{cut}&0&2&5&5\\
 \text{insertion}&a&c&D&dcD
\end{array}
\]
Keeping $\mathsf A,\mathsf B$ and either or both of the remaining
bands gives $aCb\,x\,bbC\,y\,dcDABBBACd$, with $x=c$ or empty and
$y=D$ or empty. Commute the last $A$ past $Cd$ and cancel it
cyclically with $a$. The remaining $A$ is the only crossing on
the first strand. Destabilize at strand one and decrease all remaining
indices by one. After a cyclic permutation the result is
\[
 AAA BcBa\,x'\,aaB\,y'\,cbC ,
\]
where $x'$ is $b$ or empty and $y'$ is $C$ or empty. Commute the
last $C$ past $AAA$ and use $CBc=bCB$. We obtain
$bCBBa\,x'\,aaB\,y'\,cbAAA$. The three closures now simplify as
follows, with $\sim$ denoting equality of closed braids up to isotopy.
\[
\begin{array}{rcl}
\mathsf{ABC}
 &\sim& bCBBabaaBcbAAA \sim bCBabaBcbAAA
       \sim bCBbabBcbAAA \\
 &\sim& bCacbAAA \sim babAAA \sim abaAAA\sim bA,\\[2pt]
\mathsf{ABD}
 &\sim& bCBBaaaBCcbAAA\sim bCBB\sim CB,\\[2pt]
\mathsf{ABCD}
 &\sim& bCBBabaaBCcbAAA\sim bCBBabA\\
 &\sim& bBBabA\sim BabA\sim abAA\sim bA .
\end{array}
\]
Here $Bab=abA$ in the first and last lines. In the last calculation
the unique $C$ is removed by a second destabilization. Thus the first
two final words are on four strands and the last is on three.
Removing the remaining outer strands one at a time gives
$U_2,U_2,U_1$, as required. The determinant is $63$, so that a disk
on either side is impossible.
\end{ex}

\subsection{One move to a two-component section}\label{sec:one}
For $\ka{12}{990}$ move the first twelve letters of its five-braid to
the end and stabilize negatively. On the resulting word
\[
          (3,-4,-1,2,3,-4,-1,2,-4,2,2,3,-2,-4,-5)
\]
use, in order,
\[
 B=(0,(-3,2),-1),\quad C=(1,\varnothing,4),\quad
 A=(6,(-4,5,5,-4,2,-3),2).
\]
The link $L_A$ has two components. The groups of $AB,AC,ABC$
reduce to free groups on $3,1,2$ generators in $36,34,38$
eliminations, respectively. The precise presentation and elimination
rule are given in Appendix~\ref{app:diagrams}.

For clarity, this proves the required unlink assertions in $S^3$.
A meridian has primitive image in the abelianization, so in a free
group it generates its own centralizer. Its preferred longitude
commutes with it and has zero coefficient on that meridian. The
longitude is therefore trivial in the group. By Dehn's lemma it
bounds an embedded disk in the exterior. Extending across an annulus
to the corresponding component gives a disk disjoint from all other
components. A small ball about this disk splits off that component.
The other longitudes remain null-homotopic after removal, so induction
gives the unlink.

The first band on $\ka{12}{631}$ is easier to see in a planar
diagram. Use the half-edge convention of
Appendix~\ref{app:diagrams}. The band runs along the face path
$(22,3,38,47,32)$, passing under, over and under the three interior
edges, with no twist. The two-component result reduces by 19 moves
to the diagram with edge involution
\[
\begin{split}
 &(0\,19)(1\,26)(2\,35)(3\,34)(4\,37)(5\,20)(6\,16)(7\,38)
 (8\,15)(9\,23)\\
 &\quad(10\,27)(11\,12)(13\,18)(14\,17)(21\,28)(22\,31)
 (24\,30)(25\,32)(29\,36)(33\,39).
\end{split}
\]
Its outgoing half-edges are
$0,3,4,5,8,9,12,13,16,17,21,22,26,27,29,30,32,35,38,39$.
Place $B$ on $(4,21)$ with one negative half twist and $C$ on
$(3,7)$ with no twist. These strips lie in distinct faces.
The flags at their ends agree for the twisted strip and differ for
the untwisted strip, so both surgeries are coherent. The following
face cycles, read from left to right on the corresponding diagrams,
give the full reductions.
\[
\begin{array}{c@{\enspace}l@{\enspace}c}
 B &(4,20,41)(4,31)(9,27,40)(14,27,16)(16,41)&\\
   &\quad(20,37)(9,32)(2,15)(25)&U_3\\
 C &(33,38)(2,7)(19)(13)(24,29)(9,22)&U_1\\
 BC&(3,19,6)(33,38)(19,42)(24,29)(7)(0,13)(8,23)&U_2
\end{array}
\]
The second line of Lemma~\ref{lem:interchange} now gives a genus-one
upper bound for both knots.

\subsection{Moving one of three tubes}\label{sec:tubes}
The last two genus-two constructions have a different feature.
Three saddles to $U_2$ and two caps give a punctured torus.
Its double has genus two. We have to prove that this particular
double is unknotted.

\begin{lemma}\label{lem:tube}
Start with two split unknotted spheres and attach three disjoint
orientation-compatible tubes. Suppose the exterior group after
attaching two of them is infinite cyclic. Then the final surface is an
unknotted surface of genus two.
\end{lemma}
\begin{proof}
By Alexander duality the surface after the first two attachments is
connected. Its Euler characteristic is zero, so it is a torus $T$.
A meridian generates its exterior group. In particular the image of
the peripheral subgroup is the whole group.

Recall why this allows us to move the last tube. Its core is a cord
with its ends free to move on $T$. Paths to the ends identify its
class with a double coset of the peripheral image in the exterior
group~\cite[Theorem~5.1]{Kamada}. Here there is a single double coset.
In the smooth category, a homotopy of cords with moving feet can be
made an isotopy by general position. The oriented normal two-planes
along a core have parameter space $S^2$ and $\pi_1(S^2)=0$, so no
extra choice of twisting remains for a compatible tube.
See also~\cite[Lemma~3]{BS}.

Choose a new cord joining unused patches of the two original spheres
by a standard connecting arc outside their spanning balls. A small
perturbation misses the two other cores, and the tubes can be taken
thin. Attach this connector first. It gives the standard connected
sum of the two spheres. The other two handles are then ordinary
stabilizations, successively, since the peripheral map is onto at
each step. This proves the assertion about the original surface.
The isotopy need not preserve the equator.
\end{proof}

\begin{prop}
The knots $\ka{12}{247}$ and $\ka{12}{971}$ have smooth double slice
genus two.
\end{prop}
\begin{proof}
On the indicated braid words use the following bands.
\[
\begin{array}{cclll}
\toprule
L&\text{strands}&A&B&C\\\midrule
\ka{12}{247}&6&(8,\varnothing,-3)&(11,(-3,-2),1)&(12,\varnothing,-4)\\
\ka{12}{971}&5&(0,\varnothing,3)&(5,(-2),-1)&(10,(2),1)\\
\bottomrule
\end{array}
\]
The words before insertion are respectively
\[
 (1,-2,1,2,-3,4,-5,2,2,-3,4,-5,4),\qquad
 (1,-2,1,2,-3,2,-3,-3,2,-3,-3,-4,3,-4).
\]
The three surgeries give $U_2$ by 23 and 28 moves. Reverse them to
build the punctured torus from two disks. Doubling the disks gives
two split spheres and doubling each band gives a tube
\cite[Figure~1]{Boden}.

To compute the partial exterior group, base the Wirtinger meridians
of the unlink diagram above the projection. Inclusion gives the
group of the split sphere exterior, by van Kampen applied to the
two standard disk exteriors. Surgery along a cord $\gamma$ adds
the relation $\mu_1=\gamma\mu_2\gamma^{-1}$. Indeed the exterior
of the trace adds a $2$-handle along the loop going round one
foot, along the cord, back round the other foot and back along the
cord. In the other direction it adds a $3$-handle, which leaves the
fundamental group unchanged. In a crossing box take the short
joining arc on the incoming side. Both meridians use the same sense
around downward strands, and the paths from above agree up to this
short arc. Sliding an end through the crossing conjugates one
meridian by the other, giving the same normal relation.

Number the top meridians $1,\ldots,n$ and the new underarc at the
$i$th crossing $n+i$, starting at $i=1$. Here are the three
pairs to equate, with the relation to be delayed indicated separately.
\[
\begin{array}{c|ccc|cc}
 & A&B&C&\text{delay}&\text{remaining generator}\\\hline
\ka{12}{247}&(10,12)&(9,18)&(9,13)&B&13\\
\ka{12}{971}&(3,4)&(9,3)&(3,20)&A&19
\end{array}
\]
For example, for the first diagram the six closure equations first
identify $21=1,\,2=22,\,23=3,\,26=4,\,5=13,\,24=6$.
The two tube relations give $10=12$ and $9=13$.
Solving relations with a single occurrence of the eliminated
generator removes the remaining generators in the orders
\[
\begin{split}
 &15,25,4,22,8,16,19,20,3,11,14,17,6,18,1,7,12,\\
 &21,2,4,25,9,20,13,1,5,8,10,22,12,23,6,11,15,26,18,17,24,16,7,3,14
\end{split}
\]
for the first and second diagrams, respectively. In the first line
we have used the two tube equalities before eliminating $15$.
For a reproducible choice of relation, append the tube relations
in box order. At each step take the first shortest relator in
which the indicated generator appears once. After substitution
freely and cyclically reduce, dropping empty words and keeping the
other relations in order. In each case this leaves no relator on the
single remaining generator. Lemma~\ref{lem:tube} applies. Finally,
both determinants are $163$, a nonsquare, so neither side can be a disk.
\end{proof}

%% file: lower.tex
\section{The lower bounds in genera one and two}\label{sec:lower}

\subsection{The boundary groups of the two sides}
We record the homological restriction that will be used throughout
the paper. Suppose a closed unknotted surface has a knot $L$ as its section.
Let $Y_r=\Sigma_r(L)$ and $W_1,W_2$ be the cyclic covers of the two
balls branched over the two pieces of the surface. We take $r$ to be
a prime power. In comparing forms we orient both balls to induce
the same orientation on the boundary pair, reversing one of the two
orientations if necessary.

The exterior group of an unknotted surface is infinite cyclic generated
by a meridian. In the cyclic cover the lift of the $r$th power of
this meridian generates the exterior group and bounds a normal disk
after filling. The closed branched cover is therefore simply connected.
Mayer--Vietoris gives a surjection
\begin{equation}\label{eq:joint}
       G=H_1(Y_r)\longrightarrow H_1(W_1)\oplus H_1(W_2).
\end{equation}
The group $G$ is finite. One way to see this is to take the cover of
the knot exterior relative to the lifted meridian circle. In
characteristic $p$ for $r=p^a$, the chain complex is free over
$\F_p[t]/(t-1)^r$. Each successive quotient for the $(t-1)$-adic
filtration is the relative complex downstairs and is acyclic.
The cover of the exterior thus has the mod-$p$ homology of its
meridian circle. Filling gives a mod-$p$ homology sphere.

\begin{lemma}\label{lem:subquotient}
Let $W$ be one of these sides, $B$ its intersection matrix,
$i_*\colon G\to H_1(W)$ the boundary map induced by inclusion, and
\[
 M=\partial\Tor H_2(W,Y_r)\subset G.
\]
Then $H_2(W)$ is free, $|M|=|H_1(W)|$, and for the linking form
$\lambda$ of the oriented boundary,
\begin{equation}\label{eq:link}
 M\subset M^\perp=\ker i_*,\qquad
 (M^\perp/M,\lambda)\cong(\coker B,-B^{-1}\bmod\Z),\qquad
 |G|=|\det B|\,|M|^2 .
\end{equation}
The two subgroups $M_1,M_2$ in $G$ have trivial intersection.
\end{lemma}
\begin{proof}
Since $i_*$ is onto, $H_1(W,Y_r)=0$. Duality and universal
coefficients give $\Tor H_2(W)=0$. As $H_2(Y_r)=0$, the pair
sequence becomes
\[
 0\to H_2(W)\xrightarrow{j}H_2(W,Y_r)\xrightarrow{\partial}G
     \xrightarrow{i_*}H_1(W)\to0 .
\]
The middle group is $H^2(W)$, an extension of the dual of $H_2(W)$
by $\operatorname{Ext}(H_1(W),\Z)$. Its torsion injects into $G$.
Modulo this torsion $j$ is represented by $B$ in dual bases.
For two relative classes the linking of their boundaries equals
minus their rational intersection modulo $\Z$. To compute it, multiply
one class until it comes from an absolute class, intersect with the
other class, and divide by the multiplier. On the free quotient
this gives $-B^{-1}$ and a torsion argument gives zero. In particular
$\ker i_*\subset M^\perp$. Both groups have order $|G|/|M|$ by
nonsingularity, proving equality and the asserted quotient formula.
This is the subquotient description of~\cite[Lemma~3.1]{Lee}.
Finally~\eqref{eq:joint} implies $\ker i_{1*}+\ker i_{2*}=G$.
Taking orthogonals proves the last assertion.
\end{proof}

For a genus $h$ side the double cover has even form of rank $2h$
and signature $\sigma(L)$
\cite[Lemma~3.3]{Lee}, \cite[Lemma~2.2]{Bar}.
Indeed mod two the transfer identifies the intersection pairing with
that of the branch surface, which is alternating. The normal Euler
number of the orientable branch surface, relative to its zero
framing, vanishes. The rank also follows from
$\chi(W)=2-\chi(F)=1+2h$, since $b_1=b_3=0$.

\begin{prop}\label{prop:small}
The upper bounds of Section~\ref{sec:one} are sharp.
Each of the thirty-four knots on the genus-two lines of
Table~\ref{tab:values} has $\ds=2$.
\end{prop}
\begin{proof}
Write $V$ for a Seifert matrix and $A=V+V^t$. The branched
cover of a pushed-in Seifert surface has form $A$, so its boundary
group is $\coker A$ with pairing given by $-A^{-1}$.
If both sides are disks then both $B_i$ have rank zero.
By~\eqref{eq:link} the subgroups $M_i$ have order $\sqrt{|G|}$
and are disjoint. Hence $G=M_1\oplus M_2$.
For $\ka{12}{631}$ and $\ka{12}{990}$ the order of $G$ is $225$.
The proposed sum would be annihilated by $15$, whereas
\[
 (A_{631}^{-1})_{11}=-128/225,\qquad
 (A_{990}^{-1})_{22}=46/75 .
\]
In neither case is $15A^{-1}$ integral. This rules out genus zero.

For thirty-one of the thirty-four knots, the determinant
$|\det A|$ listed with the braid data is nonsquare. A disk on
either side would contradict~\eqref{eq:link}.
The three remaining knots all have determinant $81$.
In each case $9A^{-1}$ is integral and the upper left blocks
of size two are
\[
\begin{array}{c@{\qquad}c@{\qquad}c}
 \kn{12}{480}&\kn{12}{813}&\kn{12}{846}\\[2pt]
 \begin{pmatrix}-4&0\\0&-4\end{pmatrix}&
 \begin{pmatrix}-8&-1\\-1&2\end{pmatrix}&
 \begin{pmatrix}4&-3\\-3&4\end{pmatrix}.
\end{array}
\]
All have determinant $1$ modulo $3$. Pairing a relation on the
first two generators with those same generators shows that both
coefficients are multiples of nine. Thus $G=(\Z/9)^2$.
Sending $m/9\in\Q/\Z$ to $m\bmod3$ induces a nonsingular
pairing on $G/3G$. Its determinant is a square in $\F_3$.
A nonsingular binary form over this field with an isotropic vector
has determinant minus a square, as one sees by putting that vector
first in a basis. Consequently every isotropic subgroup lies in $3G$.

If $\ds\le1$, at least one side is a disk. Its subgroup has order
nine and hence equals $3G$. The other subgroup has trivial intersection
with it, so is zero. The other side must now have rank two, with
$B=9B_0$ since $\coker B=(\Z/9)^2$. The integral unimodular form
$B_0$ is even. Its determinant is $-1$, since an odd determinant
of an even binary form is $-1\bmod4$. The resulting pairing on
$G/3G$ has determinant class $-1$, contrary to the three displayed
blocks. The upper bounds in Section~\ref{sec:movies} complete the proof.
\end{proof}

\subsection{An integral character obstruction}\label{sec:fox}
We finish the proof of Theorem~\ref{thm:three}. It is useful to keep
the coefficient ring integral from the outset. The nonzero characters below
have order two, whereas the usual metabelian norm criterion used in
Section~\ref{sec:finite} concerns odd character order.

Let $E$ be the exterior of $\kn{11}{73}$. Suppose there are disk
exteriors $X_1,X_2$ with $Z=X_1\cup_E X_2$ the exterior of an
unknotted sphere. For any of these four spaces $P$ write
$e\colon\pi_1P\to\Z$ for the meridional exponent, $P_3$ for the
connected three-fold cyclic cover and
\[
 B(P)=\ker\big(H_1(P_3)\xrightarrow{e/3}\Z\big).
\]
The same lift of $\mu^3$ splits all four maps, where $\mu$ is
a chosen meridian. Since $Z_3\simeq S^1$, Mayer--Vietoris in the
covers gives
\begin{equation}\label{eq:span}
 B(E)\xrightarrow{\ \simeq\ }B(X_1)\oplus B(X_2).
\end{equation}
Indeed the preceding term $H_2(Z_3)$ vanishes, and the map to
$H_1(Z_3)$ is the difference of the exponents after choosing signs.
The characters of $B(E)$ with values in $\F_2$ extending to one
side or the other must therefore span the full character space.

Set $\Lambda=\Z[t,t^{-1}]$, with involution $t\mapsto t^{-1}$.
Extend a character $\chi$ by zero on $\mu^3$ and induce
$g\mapsto(-1)^{\chi(g)}t^{e(g)/3}$ from the index-three subgroup.
The resulting unitary system sends each meridian $x$ to
\begin{equation}\label{eq:induced}
 D(u)T,\qquad
 D(u)=\diag((-1)^{u_0},(-1)^{u_1},(-1)^{u_2}),\qquad
 T=\begin{pmatrix}0&1&0\\0&0&1\\t&0&0\end{pmatrix},
\end{equation}
where $u_j=\chi(\mu^jx\mu^{-j-1})$. The first meridian $\mu$
has color $000$. Conversely, for any representation of this form
with $\mu\mapsto T$, the first diagonal entry on the index-three
subgroup, divided by $t^{e/3}$, is a sign character. It kills
$\mu^3$. Conjugation by $T$ rotates the entries and recovers
the three bits. Thus the based colorings and the characters correspond
linearly. An extending character gives the same induced system on
the disk exterior.

\begin{lemma}\label{lem:length}
If $\chi$ extends over one side, the length of the twisted module
$H_1(E;\Lambda_{(\pi)}^3)$ is even for each of
\[
                  \pi=7,\quad t^2-14t+1,\quad 9t^2+14t+9 .
\]
\end{lemma}
\begin{proof}
Each element is prime in the Laurent polynomial ring. The two
primitive quadratics have discriminants $192$ and $-128$.
The involution preserves the corresponding prime ideals. Write
$R=\Lambda_{(\pi)}$, a discrete valuation ring, and suppress
the coefficient system $R^3$. In each localization $1-t$ is a unit.

Let $X$ be the disk exterior over which $\chi$ extends and $N=\partial X$,
the zero surgery. We first show acyclicity on $X$ over $\Q(t)$.
Reduce the cellular matrices modulo two before localizing. The signs
disappear, and over $\F_2(t)$ the system is restriction of scalars
from $\F_2(s)$, $s^3=t$, with a meridian acting by $s$.
The disk exterior has the homology of a circle. Specialization at
$s=1$ gives zero homology in degrees at least two, and the boundary
ranks can only increase over $\F_2(s)$. The group in degree zero
vanishes since $s-1$ is invertible. Euler characteristic zero gives
vanishing in degree one. Lifting nonzero minors back to characteristic
zero gives the desired acyclicity. Duality and the pair sequence
give it for $(X,N)$ and $N$ as well.

All these homology groups over $R$ now have finite length, denoted
by $\ell$. Since $\det(I-T)=1-t$, both $H_0(X)$ and $H_0(N)$
vanish. The surgery solid torus and its boundary are acyclic, since
the original meridian runs along the core and $I-T$ is invertible.
In particular $H_1(E)\cong H_1(N)$. Duality on $N$ gives $H_2(N)=0$.
On $X$, Poincar\'e--Lefschetz duality and universal coefficients give
\[
 \ell H_2(X,N)=\ell H_1(X),\qquad
 \ell H_1(X,N)=\ell H_2(X).
\]
Indeed the Hom terms vanish for torsion modules, and the Ext term
for $R/(\pi^k)$ has length $k$. Conjugation preserves length.
Taking alternating lengths in
\[
 0\to H_2(X)\to H_2(X,N)\to H_1(N)\to H_1(X)\to H_1(X,N)\to0
\]
therefore gives $\ell H_1(E)=2(\ell H_1(X)-\ell H_2(X))$.
\end{proof}
\begin{proof}[Proof of Theorem~\ref{thm:three}]
Proposition~\ref{prop:ds} treats the two alternating knots.
For $\kn{11}{73}$ take the four-braid
\[
                  (1,1,-2,-2,1,-3,2,2,2,-3,-3).
\]
Insert $3$ at cut eight. In the letter notation of
Example~\ref{ex:75}, use the positive braid relation first on
$bcb$ and then on the new $bcb$, cancelling inverse letters. The
successive circular words are
\[
 aaBBaCbbcbCC\sim aaBBaCbcbC\sim aaBBab
 \sim aBBaba\sim aBab\sim Baba\sim ab .
\]
The four-strand closure of $ab$ is $U_2$. McDonald's band
bound~\cite[Theorem~3.2]{McD} gives $\ds\le1$.

For the converse we give the full calculation of the character
constraint. Use the inverses of the positive meridians for the braid presentation,
and normalize $e$ to take the value one on these generators. With
upper base paths the braid action on a pair of generators is
$(a,b)\mapsto(aba^{-1},a)$ at a positive crossing and
$(a,b)\mapsto(b,b^{-1}ab)$ at a negative one.
Writing $\rho$ for cyclic left shift on three bits, the positive
action on colors is
\[
                 (u,v)\longmapsto (u+\rho(u+v),u).
\]
Use its inverse at a negative crossing. Set $u_1=000$, run the
eleven letters on each of the $8^3$ choices of $u_2,u_3,u_4$,
and retain exactly the fixed tuples. The table lists all orbits
of the simultaneous shift. Apart from the zero orbit each has
size three.

To compute the last column, start with the four block rows of $I_{12}$.
If $P,Q$ are the two current meridian matrices and $U,V$ their
Fox derivative rows, the product rule gives the updates
\begin{align*}
 +\ &\colon\quad (U,V)\mapsto ((I-PQP^{-1})U+PV,U),\\
 -\ &\colon\quad (U,V)\mapsto (V,Q^{-1}(U+(P-I)V)).
\end{align*}
Update $P,Q$ at the same time by the meridian action.
Call the final matrix of rows $J_\chi$ and let $A_\chi$ be the
upper left $9$ by $9$ submatrix of $I_{12}-J_\chi$.
\begin{equation}\label{eq:foxtable}
\begin{array}{ccc@{\qquad}l}
\toprule u_2&u_3&u_4&\det A_\chi\\\midrule
000&000&000&(t+1)^4\\
000&000&110&(t-1)^4\\
110&101&000&(t-1)^2(t^2-14t+1)\\
110&101&011&(t-1)^2(t^2-14t+1)\\
110&101&101&(t-1)^2(9t^2+14t+9)\\
110&101&110&-7(t-1)^4\\
\bottomrule
\end{array}
\end{equation}
For example the last line starts with
$T,\diag(-1,-1,1)T,\diag(-1,1,-1)T,\diag(-1,-1,1)T$.
The shift conjugates all blocks by $T$, so the determinant is
constant on each orbit.

The closure relations give the Fox matrix $I_{12}-J_\chi$ up to
choices of relator inverses. The last relation follows from the
others because the braid preserves the product of the meridians.
The last column block can be deleted because the last meridian is
conjugate to $\mu$ and $I-T$ is invertible in $R$. Equivalently,
projection off that block identifies the kernel of the first
boundary map with the other nine coordinates. Thus $A_\chi$
presents $H_1(E;R^3)$ and its determinant valuation equals the
length. The presentation complex suffices here since first homology
with these local coefficients depends only on the fundamental group.

Every one of the last four lines of~\eqref{eq:foxtable} has valuation
one at one of the three primes in Lemma~\ref{lem:length}.
In particular the last line has length one at $(7)$, where $t-1$
is a unit. The four characters left have $u_2=u_3=000$ and form a
proper subspace of the sixteen characters. They cannot span as
required by~\eqref{eq:span}. Hence $\ds(\kn{11}{73})=1$.
\end{proof}

\begin{cor}
There are exactly twenty-two smoothly doubly slice prime knots
with at most twelve crossings.
\end{cor}
\begin{proof}
Add the two knots of Proposition~\ref{prop:ds} to the twenty in
\cite[Theorem~1.2]{LM}. The only other candidates there are
$\kn{11}{73}$ and the Conway knot. The former was just excluded,
and the latter is not smoothly slice~\cite{Pic}.
\end{proof}

%% file: definite.tex
\section{Primitive embeddings and two genus-three knots}\label{sec:definite}

We next turn to $\ka{12}{735}$ and $\kn{12}{577}$. Each is the
boundary of a punctured torus in the ball. The constraint on a
\emph{pair} of such tori comes from the primitivity of an embedding.

\begin{lemma}\label{lem:primitive}
Suppose $\sigma(L)=-2$ and $Y=\Sigma_2(L)$ has cyclic first homology
of order $9p$ for $p=3$ or $11$. Suppose $Y$ bounds a smooth positive
definite manifold $P$ with $H_1(P)=0$. If $\ds(L)\le2$, then
the lattice of $P$ embeds primitively in the standard positive
diagonal lattice of rank $b_2(P)+2$.
\end{lemma}
\begin{proof}
The determinant is nonsquare, so both sides have genus one. The two
branched covers have negative definite forms of rank two.
By~\eqref{eq:link} the first homology of either cover has order
one or three. By~\eqref{eq:joint} they cannot both have order
three, since a cyclic group cannot surject onto $(\Z/3)^2$.
Choose a side $W$ with $H_1(W)=0$.

The manifold $X=P\cup_Y(-W)$ is closed, smooth and positive
definite of the stated rank, since $Y$ is a rational homology sphere.
It has $H_1(X)=0$. Donaldson's diagonalization theorem
\cite[Theorem~1]{Don87} identifies its intersection lattice with the
standard one. Moreover $H_2(Y)=0$, so $H_2(P)$ injects, and
\[
 H_2(X)/H_2(P)\lhook\joinrel\longrightarrow
 H_2(X,P)\cong H_2(W,Y)\cong H^2(W)
\]
has torsion-free target. This is the primitivity assertion.
\end{proof}

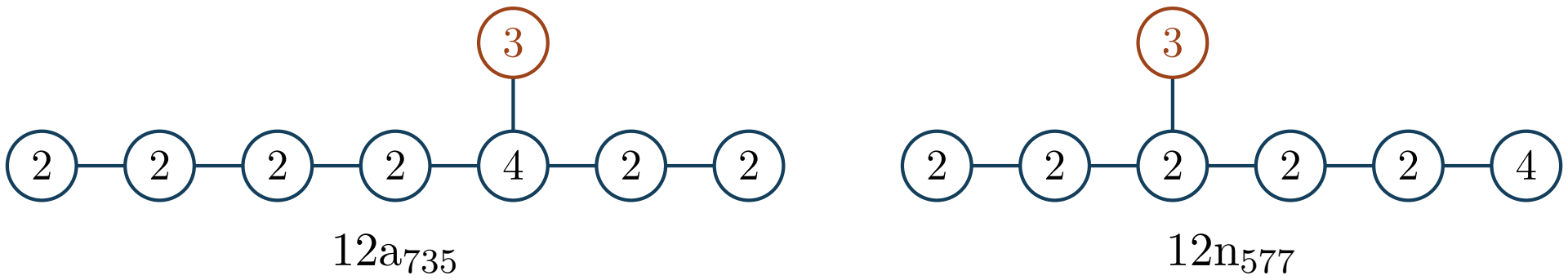
\begin{figure}[htbp]
\centering
\begin{tikzpicture}[x=.83cm,y=.83cm,
 root/.style={circle,draw=ink,thick,fill=white,minimum size=5.6mm,inner sep=.5pt,font=\small},
 special/.style={root,draw=ochre,text=ochre},edge/.style={thick,ink}]
\begin{scope}
 \draw[edge] (0,0)--(6.9,0) (4.6,0)--(4.6,1.2);
 \foreach \x in {0,1.15,2.3,3.45,5.75,6.9} \node[root] at (\x,0) {$2$};
 \node[root] at (4.6,0) {$4$};
 \node[special] at (4.6,1.2) {$3$};
 \node at (3.45,-.86) {$\ka{12}{735}$};
\end{scope}
\begin{scope}[xshift=7.25cm]
 \draw[edge] (0,0)--(5.75,0) (2.3,0)--(2.3,1.2);
 \foreach \x in {0,1.15,2.3,3.45,4.6}\node[root] at (\x,0) {$2$};
 \node[root] at (5.75,0) {$4$};
 \node[special] at (2.3,1.2) {$3$};
 \node at (2.875,-.86) {$\kn{12}{577}$};
\end{scope}
\end{tikzpicture}
\caption{The checkerboard lattice on the left and the plumbing lattice
on the right. In each case the vertex of square three is forced into
the span of the roots modulo three.}\label{fig:stars}
\end{figure}

The two positive lattices are shown in Figure~\ref{fig:stars}.
A vertex has the displayed square. Adjacent vertices pair to $-1$
and all other distinct vertices are orthogonal.

\subsection{Identifying the forms}\label{sec:forms}
We give the diagram conventions in some detail since the orientation
of the boundary matters in a definite gluing. A planar diagram is
a list of crossings in counterclockwise order from the incoming
underpass. Edges are numbered consecutively along the knot.
For $\ka{12}{735}$ use the rows
\[
\begin{array}{rrrr@{\qquad}rrrr@{\qquad}rrrr}
1&5&2&4&3&14&4&15&5&17&6&16\\
7&19&8&18&9&1&10&24&11&23&12&22\\
13&21&14&20&15&2&16&3&17&9&18&8\\
19&7&20&6&21&13&22&12&23&11&24&10
\end{array}
\]
read across each line. Number corners from zero, with corner $j$
between entries $j$ and $j+1$ cyclically. Take the checkerboard
surface for which corners zero and two lie in the complementary
regions. Following the edges gives the following pairs of regions
in crossing order, with arbitrary distinct names for the nine regions,
\[
\begin{array}{rrrrrr}
(0,2)&(4,2)&(0,4)&(7,8)&(0,10)&(11,12)\\
(13,4)&(2,4)&(0,8)&(7,4)&(13,12)&(11,10).
\end{array}
\]
Deleting vertex $4$ from the Laplacian gives the left star, centred
at $0$, with legs $(10,11,12,13)$, $(8,7)$ and $(2)$.
The alternating diagram makes all incidences equal. Choose the
mirror for which the Goeritz form is positive. At all crossings
except the second and eighth the shaded corners have both arcs
incoming or both outgoing. These ten type II crossings give
$\sigma=8-10=-2$ by the Gordon--Litherland formula~\cite{GL}.
The double cover branched over the pushed-in surface has the
indicated form and trivial first homology, since a disk and band
presentation lifts to a $0$-handle and $2$-handles.

For $\kn{12}{577}$ the numerator closure of the horizontal sum
\[
                  2/3\ +\ 1/3\ +\ (-7/10)
\]
of rational tangles represents the knot up to mirror. The plus signs
denote tangle sums. For a diagram check take negative continued
fractions $[0,-1,2]^-$, $[0,-3]^-$ and $[0,1,-2,3]^-$.
The six triangular moves in Appendix~\ref{app:diagrams} identify
the closure. In the reciprocal convention of~\cite[Section~2]{Issa}
the parameters are $M(0;3/2,3,-10/7)$. Moving an integer twist out
of each of the first two tangles changes
$(e,\alpha/\beta)$ to $(e-1,\alpha/(\beta-\alpha))$ each time.
This yields $M(-2;-3,-3/2,-10/7)$ with negative arms
\[
                [-3]^-,\qquad [-2,-2]^-,\qquad [-2,-2,-4]^- .
\]
Reverse the plumbing orientation. This gives the right star,
again with trivial first homology.

We check the orientation comparison independently. In each row of
the next display let $A=V+V^t$ for the Seifert matrix of the
signature $-2$ representative, and let $P$ also denote the positive
matrix. For the left star use the centre followed by the three legs
in the order above. For the right star take the centre, the two
vertices on the length-two arm, the short arm, then the length-three
arm. Matrix indices start at one.
\[
\begin{array}{ccll}
\toprule
L&\det P&\text{leading principal minors of }A&\text{inverse entries}\\
\midrule
\ka{12}{735}&99&2,-5,18,-99&(A^{-1})_{11}=(P^{-1})_{88}=38/99\\
\kn{12}{577}&27&-2,8,-14,21,20,19,-28,-27&(A^{-1})_{55}=(P^{-1})_{33}=28/27\\
\bottomrule
\end{array}
\]
For example the Schur complement at the centre on the right is
$2-2/3-1/3-7/10=3/10$. Multiplying by $3\cdot3\cdot10$
gives $27$, and all arms are positive definite.
The successive pivot signs in the third column give signature $-2$.
Each fraction in the last column is in lowest terms, so the
corresponding class generates the cyclic discriminant group.
Both boundary pairings use the negative inverse. An orientation
reversal would require $-1$ to be a square modulo $11$ in the
first case and modulo $3$ in the second. Thus the positive
manifolds bound the oriented covers required by
Lemma~\ref{lem:primitive}.

\subsection{The root calculation}
\begin{lemma}\label{lem:root}
A chain of $k\ge4$ vectors of square two with consecutive pairings
$-1$ and all other pairings zero in $\Z^N$ is equivalent under
signed permutation to $e_1-e_2,\ldots,e_k-e_{k+1}$.
\end{lemma}
\begin{proof}
A vector of square two uses exactly two coordinates with coefficients
$\pm1$. Consecutive vectors share exactly one coordinate. We may take
the first two to be $e_1-e_2,e_2-e_3$. The third either continues
as $e_3-e_4$ or is supported on the first two coordinates with equal
coefficients. In the latter case a fourth root orthogonal to the
first two would have equal coefficients in positions one through
three, necessarily all zero. It could not meet the third root.
For a chain already in the indicated form of length $j\ge3$, the
next root has equal coefficients in positions one through $j$,
hence zero there. Its pairing with the last root forces the
continuation, up to the sign of a new coordinate.
\end{proof}

\begin{prop}\label{prop:stars}
One has $\ds(\ka{12}{735})=\ds(\kn{12}{577})=3$.
\end{prop}
\begin{proof}
For the left star Lemma~\ref{lem:primitive} would give a primitive
embedding into $\Z^{10}$. The long leg uses five coordinates by
Lemma~\ref{lem:root}. The other legs are orthogonal to it, so their
coefficients on these five coordinates are constant and hence zero.
Write the two remaining roots as $f_1-f_2,f_2-f_3$. The vector
of square three has constant coefficients on $f_1,f_2,f_3$.
Only two unused coordinates remain and three is not a sum of two
integer squares. The vector must be $\pm(f_1+f_2+f_3)$.
It lies in the span of these two roots modulo three.

For the right star the ambient lattice would be $\Z^9$.
The five consecutive roots along the horizontal line in the figure
are $e_i-e_{i+1}$, $1\le i\le5$. The short arm has pairing $-1$
with the third root and zero with the other four. Its first six
coefficients are therefore
\[
                       (a,a,a,a+1,a+1,a+1).
\]
Their squares sum to at least three, with equality precisely for
$a=0,-1$. The last three coefficients vanish. The sum of the first
six is zero modulo three, so again the vector is in the span of the
roots modulo three. In both cases the images of basis vectors are
dependent modulo three, impossible for a primitive sublattice.

For the matching upper bounds take the six-braid for $\ka{12}{735}$
\[
             (1,-2,1,2,3,-2,3,-4,3,-4,5,4,-3,4,3,-5,2)
\]
and smooth letters $3,7,11$, numbered from one.
Free reduction gives $(1,3,-2,3,-5,2)$. Destabilize at the unique
outer letters $-5$ and $1$, in that order, to obtain $(2,-1,2,1)$
on four strands. Cycling and applying the braid relation gives
$(2,1,2,-1)\sim(1,2)$. For $\kn{12}{577}$ take the four-braid
\[
                   (1,-2,1,2,3,-2,3,2,2,2,-3,2,-3)
\]
and smooth letters $1,8,9$. The resulting diagram
reduces by the faces
\[
                 (6)(2,11)(15,38)(16,33)(20,29)(24).
\]
Both closures are $U_2$. The three saddles and the two disks give a
ribbon surface with three bands, so~\cite[Theorem~3.2]{McD}
gives $\ds\le3$.
\end{proof}

%% file: longitude.tex
\section{A lifted longitude for \texorpdfstring{$\kn{12}{379}$}{12n379}}\label{sec:longitude}

For this knot neither side of a hypothetical genus-two section has
to be an integral homology filling. There is nevertheless a character
which must extend over one of the two sides. We first find it in a
surgery diagram and then compute the linking of a lifted longitude
in a different presentation of the same cover. We will distinguish
the relevant characters in the second presentation by a mod-two
homology calculation.

\begin{prop}\label{prop:379}
The smooth double slice genus of $\kn{12}{379}$ is three.
\end{prop}

\subsection{Forcing a character}
Let $L=\kn{12}{379}$ and $Y_2=\Sigma_2(L)$. Orient $S^3$ by
the oriented page followed by the direction towards the viewer.
At a crossing put $\epsilon=+1$ when the ordered pair of projected
tangents (over, under) is positive. Here is the planar diagram,
with edges increasing in the direction of travel,
\[
\begin{array}{rrrr@{\qquad}rrrr@{\qquad}rrrr}
1&5&2&4&3&11&4&10&14&5&15&6\\
18&7&19&8&9&3&10&2&22&11&23&12\\
8&13&9&14&20&15&21&16&6&17&7&18\\
16&19&17&20&24&21&1&22&12&23&13&24 .
\end{array}
\]
A row $(u,a,v,b)$ starts at the incoming underpass and runs
counterclockwise. Thus $v=u+1$ and $\epsilon=+1$ when $a=b+1$,
with labels taken cyclically. The regions with two incoming or two
outgoing edges at a corner give one color of the checkerboard.
The opposite color gives an oriented spanning surface, since the
orientations of the adjacent arcs agree along its region boundaries.
The graph on the complementary regions has signed edges, in order,
\[
\begin{array}{rrrrrr}
41^+&15^+&42^-&36^-&54^+&10^-\\
64^-&26^-&23^-&62^-&61^-&06^- .
\end{array}
\]
Here $41^+$, for example, joins vertices $4$ and $1$.

Use the checkerboard surgery description of the branched double
cover~\cite[Sections~2.1 and 3.1]{Greene}. Delete vertex $6$,
put a small circle at each other vertex, and put a clasp along
each retained edge. With the circles coherently oriented, the
off-diagonal entries are the signed clasp numbers. The diagonal
entry is minus the signed degree before deletion. This gives
\begin{equation}\label{eq:Q379}
 Q=\begin{pmatrix}
 2&-1&0&0&0&0\\
 -1&0&0&0&1&1\\
 0&0&4&-1&-1&0\\
 0&0&-1&2&0&0\\
 0&1&-1&0&0&1\\
 0&1&0&0&1&-2
 \end{pmatrix},\qquad c=(-1,1,-1,1,1,1)^t .
\end{equation}
The signature is $2$ and the nonunit Smith factors are $3,21$.
The signature of $L$ is also $2$, since the spanning surface is
orientable. To check the overall surgery sign independently, the
symmetrized Seifert matrix $A$ has leading minors
$-2,-4,-2,8,30,63$ and $(A^{-1})_{55}=(Q^{-1})_{33}=2/7$
using one-based matrix indices. The $7$-primary projections of the two classes generate the
order-seven summands and have self-linking $-2/7$. Reversing the boundary would change their
square class, since $-1$ is a nonsquare modulo seven.

Set $G=H_1(Y_2)$. We have $Qc\equiv0\pmod3$ and $c^tQc=18$.
Thus $c$ specifies a nonzero character to $\Z/3$ on the surgery
meridians. Under the linking identification it corresponds, up to
sign, to $x=[Qc/3]\in G[3]$. In particular
$\lambda(x,x)=-18/9=0\bmod\Z$. The nondegenerate linking plane
$G[3]$ over $\F_3$ is split.

Assume now that $\ds(L)\le2$. Since $63$ is nonsquare both sides
are punctured tori, and their double covers have positive definite
even forms of rank two. Lemma~\ref{lem:subquotient} gives
$|M_i|\in\{1,3\}$. If $M_i=0$ the whole linking form would have
a positive binary presentation $B$ of determinant $63$. Its Smith
factors force $B=3B_0$ with $\det B_0=7$. The classes of $B_0e_1$
and $B_0e_2$ then generate the order-three plane. Its pairing,
multiplied through by three and read modulo three, is represented by
$-B_0$. The determinant is $1\bmod3$, contradicting splitness.

It follows that $M_1,M_2$ are disjoint isotropic lines. A split
binary plane in odd characteristic has just two isotropic lines,
so $x$ belongs to one of them. The character $c$ therefore kills
the kernel $M_i^\perp$ of the corresponding boundary inclusion.
As the inclusion is onto on first homology, $c$ extends over that
side $W$, with $H_1(W)=\Z/3$.

\subsection{The unbranched cover of the filling}
\begin{figure}[htbp]
\centering
\begin{tikzpicture}[x=1.15cm,y=1.05cm,
 pt/.style={circle,draw=ink,fill=white,thick,minimum size=5.8mm,inner sep=1pt,font=\small},
 wire/.style={line width=.94pt,line cap=round,ink},over/.style={wire,preaction={draw=white,line width=3.8pt}}]
\draw[thick,ink] (-1.6,0)--(0,0)--(1.52,0)--(3,0)--(4.45,0)
   (0,0)--(.76,1.35)--(1.52,0);
\foreach \x/\y/\v/\d in {-1.6/0/0/2,0/0/1/0,1.52/0/4/0,3/0/2/4,4.45/0/3/2,.76/1.35/5/-2}{
\node[pt] at (\x,\y) {$\v$};
\node[below,font=\scriptsize,ochre] at (\x,\y-.31) {$[\d]$};}
\begin{scope}[shift={(6.9,.53)}]
\draw[wire] (-.57,.99) .. controls (-.57,.56) and (.57,.4) .. (.57,0)
 .. controls (.57,-.4) and (-.57,-.56) .. (-.57,-.99);
\draw[wire] (.57,.99) .. controls (.57,.56) and (-.57,.4) .. (-.57,0)
 .. controls (-.57,-.4) and (.57,-.56) .. (.57,-.99);
\draw[over] (-.57,.99) .. controls (-.57,.56) and (.57,.4) .. (.57,0);
\draw[over] (-.57,0) .. controls (-.57,-.4) and (.57,-.56) .. (.57,-.99);
\draw[wire,-{Stealth[length=2mm]}] (-.57,1.18)--(-.57,.91);
\draw[wire,-{Stealth[length=2mm]}] (.57,-1.18)--(.57,-.91);
\end{scope}
\end{tikzpicture}
\caption{The reduced surgery graph after reorientation. Numbers
in brackets are framings. Each edge means a single positive clasp,
shown at right on the triangle. On a pendant edge one arc has been
reoriented and the crossing picture is mirrored, again giving linking
number $+1$.}\label{fig:clasp}
\end{figure}
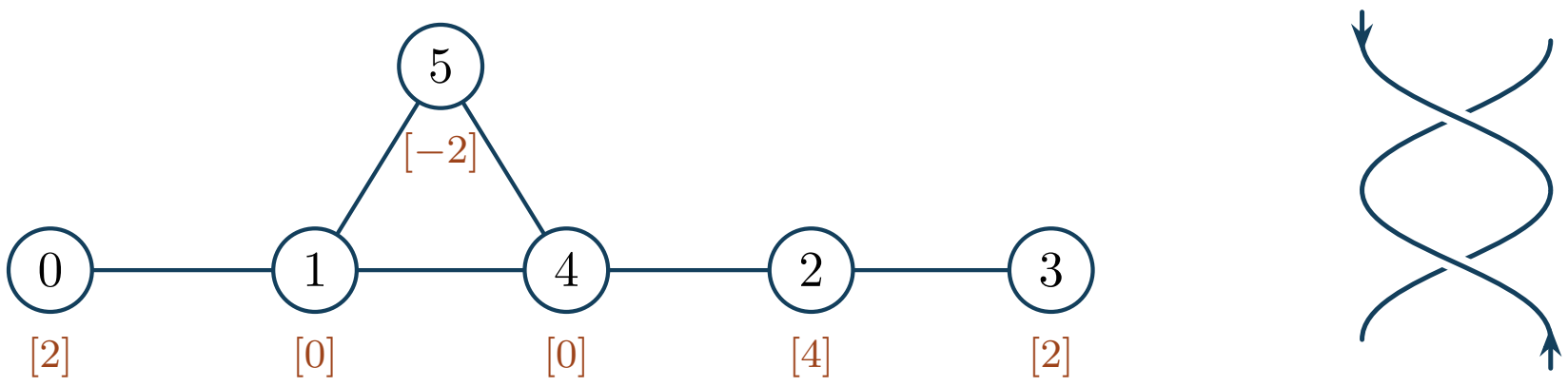

Let $\widetilde W\to W$ be the three-fold cover given by this
extension and $\widetilde Y$ its boundary. We claim that
\begin{equation}\label{eq:defcover}
 H_1(\widetilde Y;\F_2)=0,\qquad
                    \sign(\widetilde W)=b_2(\widetilde W)=8 .
\end{equation}
Reverse the two surgery components on which $c$ is negative.
Now every meridian has value one and
$Q'=\diag(c)Q\diag(c)$ has row sums $(3,3,6,3,3,0)$.
All six retained clasps have linking number $+1$.
Figure~\ref{fig:clasp} describes this particular link.

For the triangle on $1,4,5$, oriented smoothing gives one small
circle per clasp and the two boundary circles of an annulus about
the triangle. Thus six crossings give five Seifert circles. Each
of the three remaining edges adds a Hopf annulus by connected
sum along one component. The surface stays connected, with eight
disks and twelve bands. It has six boundary components and genus
zero. In particular its Seifert matrix in the basis of five boundary
circles is symmetric. Off-diagonal entries are the pairwise linking
numbers and the sum of all six boundary curves is zero, so the
matrix is
\[
 T=\begin{pmatrix}
 -1&1&0&0&0\\1&-3&0&0&1\\0&0&-2&1&1\\
 0&0&1&-1&0\\0&1&1&0&-3
 \end{pmatrix}.
\]
It is negative definite with determinant $-3$. At
$\zeta=\exp(2\pi i/3)$ the signature of the surgery link is
$\sign((2-\zeta-\bar\zeta)T)=-5$.
In the convention $\rho=\sign(W)-\sign_c(W)$, Toffoli's surgery
formula~\cite[Proposition~2.8 and (4.21)]{Toffoli} gives
\[
 \sign_c(W)-\sign(W)=-5-2+2\cdot\tfrac13\cdot\tfrac23
                         \sum_{i,j}Q'_{ij}=1 .
\]
Consequently the two nontrivial complex eigensignatures are both three.

Over $\F_4$ decompose the homology of $\widetilde Y$ into the three
characters. The trivial term vanishes since $|G|$ is odd.
For either primitive third root $\omega$ in $\F_4$ the filling
solid tori and their boundary tori are acyclic. Indeed the surgery
meridians have nontrivial image and each runs once along a filling
core. It remains to compute homology on the link exterior.
Cutting along the connected Seifert surface identifies the map on
$H_1$ in the gluing sequence with
$\omega T-T^t=(\omega-1)T$ by the two push-offs. The map on
$H_0$ is multiplication by $\omega-1$. Both are invertible,
since $\det T$ is odd. This proves the first assertion
of~\eqref{eq:defcover}.

For the filling, reduce the cellular boundary matrices over
$\Z[\zeta]$ modulo $1-\zeta$ to obtain the ordinary matrices over
$\F_3$. The rank of $\partial_1$ drops by one, since $H_0$ changes
from zero to dimension one, while the rank of $\partial_2$ cannot
increase. Hence
\[
              b_1(W;c)\le b_1(W;\F_3)-1=0 .
\]
The conjugate eigenspace vanishes as well. It follows that
$b_1(\widetilde W)=0$. Connected boundary and duality give
$b_3(\widetilde W)=0$. Now $\chi(\widetilde W)=3\chi(W)=9$,
so $b_2(\widetilde W)=8=2+3+3=\sign(\widetilde W)$.

\subsection{The zero framing}
Let $R$ be the ramification surface in $W$. The covering
involution of the double cover acts by $-1$ on $G$, since the sum
of the two translates is transfer from $S^3$ after branched filling.
It acts by $-1$ on the quotient $H_1(W)$ as well. But it fixes $R$
pointwise. Thus the image of $H_1(R)$ in the odd-order group
$H_1(W)$ vanishes and $R$ lifts to three copies $R_0,R_1,R_2$.

The oriented normal bundle of $R$ is trivial since $R$ has boundary.
A nonzero normal section projects, by the local squaring map, to a
nonzero normal section of the branch surface in the ball. Its boundary
has linking zero with $L$ since the push-off is disjoint in the ball.
Hence the parallel $R'_0$ lifts the preferred longitude along the
boundary. As $\widetilde Y$ is a rational homology sphere, $R_0$
defines a rational absolute class. Cap its boundary with the negative
of a rational Seifert surface pushed into the boundary collar.
Intersecting with $R'_0$ gives
\[
          0\le [R_0]^2 = -\lk_{\widetilde Y}(\partial R_0,\partial R'_0).
\]
Here the intersection away from the collar is zero by construction.

\subsection{Calculating the linking number}\label{sec:lifted}
The cover of the knot exterior has deck group
$D_3=\F_3\rtimes\{\pm1\}$, where the element of order two acts
by inversion. Indeed the involution lifts fixing a chosen point over
the branch curve and acts by inversion on the cyclic group.
The lifts can be enumerated by sending positive meridians to
reflections $(\alpha_i,-1)$. Normalize $\alpha_0=0$ and identify
simultaneous negations.

Index the underarcs by their next undercrossing, starting with edge
one and numbering from zero. Write $j_i$ for the overarc there.
The pairs $(j_i,\epsilon_i)$ in order are
\[
 (2,+),(5,+),(8,-),(6,-),(1,+),(11,-),
 (2,-),(9,-),(3,-),(7,-),(5,-),(10,-).
\]
Use paths based above the page and multiply paths from left to right.
The relators and preferred longitude are
\[
 r_i=x_{j_i}^{-\epsilon_i}x_ix_{j_i}^{\epsilon_i}x_{i+1}^{-1},
 \qquad \ell=\left(\prod_{i=0}^{11}x_{j_i}^{\epsilon_i}\right)x_0^6 .
\]
Indices are cyclic. For the sign, take the overarc in the positive
horizontal direction and the underarc in the positive vertical
direction. Approaching from above, passing underneath and returning
above winds positively in the oriented normal plane of the overarc.
The last factor in $\ell$ corrects the writhe $-6$.

For completeness we specify the entire linear calculation. Solve
$2\alpha_{j_i}=\alpha_i+\alpha_{i+1}$ over $\F_3$.
For each nonzero solution use the 72 directed edges
\[
   (h,s,i)\colon(h,s)\longrightarrow(h+s\alpha_i,-s)
          \qquad (h\in\F_3,\ s=\pm1).
\]
Lift each $r_i$ from all six vertices. For a negative letter
subtract the forward edge at the destination. Append to the
resulting 72 rows the three rows $m_h$ for the lifts of $x_0^2$
from $(h,1)$. These are the positive meridians of the lifted
cores. The cycle space has dimension $72-6+1=67$.
The two ranks below are the ranks of the 75 rows. To obtain the
last column, lift $\ell$ from $(0,1)$ and express its row as
$\sum b_hm_h$ modulo the relators over $\Q$.
\[
\begin{array}{c@{\qquad}cc@{\qquad}c}
\toprule
(\alpha_i)&\rk_{\Q}&\rk_{\F_2}&(b_0,b_1,b_2)\\\midrule
000100212021&67&67&(6,-3,-3)\\
021210020100&67&67&(2,-1,-1)\\
021010202121&65&65&\text{unused}\\
021110111112&67&65&(0,0,0)\\\bottomrule
\end{array}
\]
The based coloring space has dimension two, so its four projective
lines exhaust the possibilities. The first assertion of
\eqref{eq:defcover} leaves just the first two rows. In either case
the meridians freely generate the rational first homology of the
exterior of the three cores in $\widetilde Y$. Thus $b_0$ is exactly
the linking number with the first core. Both possibilities are
positive. This contradicts the inequality for $[R_0]^2$.

\begin{proof}[Conclusion of the proof of Proposition~\ref{prop:379}]
It remains to give the upper bound. In the four-braid
$(-1,2,-1,-2,3,-2,-2,-3,1,-3,-2,1,-2)$ smooth letters four, six
and seven. Cancel $(3,-3)$ and then $(-1,1)$ to get
$(-1,2,-3,-2,1,-2)$. The sole $-3$ permits a negative
destabilization. The three-strand word $(-1,2,-2,1,-2)$ reduces
to $(-2)$, whose closure is $U_2$. The band bound gives
$\ds(L)\le3$, as required.
\end{proof}

%% file: exception.tex
\section{Two categories for \texorpdfstring{$\K$}{11a327}}\label{sec:exception}

From now on $K=\K$. Write $w$ for the braid of
Theorem~\ref{thm:example}. The following Seifert matrix fixes our
choice of mirror,
\begin{equation}\label{eq:Seifert}
 V=\begin{pmatrix}
 -1&0&0&0&-1&0\\
 0&-2&0&0&-1&0\\
 0&1&1&-1&1&1\\
 0&1&0&-1&1&0\\
 0&-1&0&0&-2&0\\
 1&1&0&-1&1&1
 \end{pmatrix}.
\end{equation}
The leading minors of $V+V^t$ are $-2,8,18,-36,86,187$.
Thus $\sigma(K)=-2$ and $\det K=187$. Also
\begin{equation}\label{eq:DeltaK}
 \det(tV-V^t)=(3t^2-5t+3)(t^4-4t^3+7t^2-4t+1).
\end{equation}
Dividing the second factor by $t^2$ gives
$(t+t^{-1}-2)^2+1$. The only unit roots come from
$t+t^{-1}=5/3$, and neither lies on the arc from $e^{2\pi i/3}$
to $e^{4\pi i/3}$ through $-1$. The two nontrivial cube-root
signatures are consequently both $-2$.

\subsection{A punctured torus and a cyclic exterior}
Three bands
\[
       (6,\varnothing,-1),\qquad (6,\varnothing,-1),\qquad
       (11,\varnothing,-3)
\]
give $U_2$. For the reader wishing to check this reduction on the
braid, the successive faces are
\[
\begin{array}{l}
(30,35)(54,59)(14,24,23)(2,23,6)(23)(2,27,10)(2,19)\\
(5,12,10)(6,9,36)(6,51)(9,47,42)(42)(9,60,67)(9,24)\\
(12,62,65)(12,45)(38,63)(64).
\end{array}
\]
The three saddles followed by two disks form a connected surface
of Euler characteristic $-1$ with boundary $K$, hence a smooth
punctured torus $F_0$. McDonald's theorem gives $\ds(K)\le3$.
This use of the band bound requires no assertion about the double
of $F_0$.

In the locally flat category one can prescribe an infinite cyclic
exterior group. In fact the algebraic genus of $K$ is one
\cite[Section~6.3]{FL}, \cite{Lewark}. We give the short matrix
calculation. In the basis of~\eqref{eq:Seifert} take the rows of
\[
 U=\begin{pmatrix}
 -1&-1&0&1&1&-1\\
 0&-1&2&-2&0&-1\\
 -1&1&0&1&0&0\\
 -1&0&0&0&0&0
 \end{pmatrix},
 \qquad
 W=UVU^t=\begin{pmatrix}
 0&0&1&0\\
 0&0&3&1\\
 0&3&-3&-1\\
 0&0&-1&-1
 \end{pmatrix}.
\]
Columns $1,2,4,5$ of $U$ give a minor of determinant one.
In $tW-W^t$ the upper left block of size two is zero, and
the off-diagonal blocks are
\[
 \begin{pmatrix}t&0\\3(t-1)&t\end{pmatrix},\qquad
 \begin{pmatrix}-1&3(t-1)\\0&-1\end{pmatrix}.
\]
Their determinants multiply to $t^2$. Thus the rank-four summand
is Alexander trivial. It cuts the genus bound from three to one.
More explicitly, it can be realized by a genus-two subsurface with
connected boundary and Alexander polynomial one
\cite[Proposition~9]{FLalg}. Removing its interior leaves a
genus-one cobordism on the Seifert surface. By
\cite[Theorem~1.1 and Corollaries~1.5, 1.7]{FL} the minimum genus
of a locally flat surface with infinite cyclic exterior group equals
the algebraic genus and also the minimum genus of a locally flat
surface whose double is unknotted. It follows that $\dst(K)\le2$.
The signature bound $\dst(K)\ge|\sigma(K)|$ holds in the locally
flat category~\cite[Theorem~1.1]{OP}. This proves the equality.

\begin{proof}[Conclusion of the proof of Theorem~\ref{thm:table}]
Theorem~\ref{thm:three} and Propositions~\ref{prop:small},
\ref{prop:stars} and~\ref{prop:379} account for the $2+3+34+3$
knots of the table. For $K$ the preceding two constructions and
$\dst(K)\le\ds(K)$ give the stated bounds.
\end{proof}

\subsection{A specific locally flat cap}\label{sec:flatcap}
There is another way to see the topological upper bound that will
be useful in the smooth problem. Write $w=pq$ with $p=(1,1,2,-1)$,
and put $u=(4,3,2)$. Let $J_r$ be the closure of
$p u\sigma_1^{-r}u^{-1} q$ for $r=0,1,2$. Thus $J_0=K$,
$J_1$ is a two-component link and $J_2=J$ is the knot in
Theorem~\ref{thm:example}. The two negative crossings give the
two disjoint bands at cut four with conjugator $u$.
\begin{figure}[htbp]
\centering
\begin{tikzpicture}[x=.45cm,y=.405cm,line cap=round,
 strand/.style={draw=ink,line width=.95pt},
 bridge/.style={strand,preaction={draw=white,line width=4pt}},
 box/.style={draw=ink,fill=white,rounded corners=1.4pt,minimum width=2.36cm,minimum height=.52cm}]
\foreach \x/\r/\title in {0/0/K,10/1/J_1,20/2/J}{
 \begin{scope}[xshift=\x*.45cm]
 \node at (2,2.25) {$\title$};
 \foreach \i in {0,...,4} \draw[strand] (\i,1.6)--(\i,.2) (\i,-3.8)--(\i,-5.2);
 \node[box] at (2,.95) {$p\,u$};
 \node[box] at (2,-4.55) {$u^{-1}q$};
 \foreach \i in {0,1,2}\draw[strand] (\i,.2)--(\i,-3.8);
 \foreach \k in {0,1}{
  \begin{scope}[shift={(3,{-2*\k})}]
   \ifnum\k<\r
    \draw[strand] (1,.2)..controls (1,-.76) and (0,-.84)..(0,-1.8);
    \draw[bridge] (0,.2)..controls (0,-.76) and (1,-.84)..(1,-1.8);
   \else
    \draw[strand] (1,.2)--(1,-1.8) (0,.2)--(0,-1.8);
    \draw[sea,thick,densely dashed] (0,-.8)--(1,-.8);
   \fi
  \end{scope}
 }
 \end{scope}
}
\foreach \x in {5.7,15.7}\draw[thick,-{Stealth[length=2.2mm]}] (\x,-1.8)--++(2.65,0);
\end{tikzpicture}
\caption{The same band used twice, drawn in two boxes at distinct
heights. The braid closure is understood. The dashed arcs indicate
where the next crossings can be inserted.}\label{fig:twice}
\end{figure}
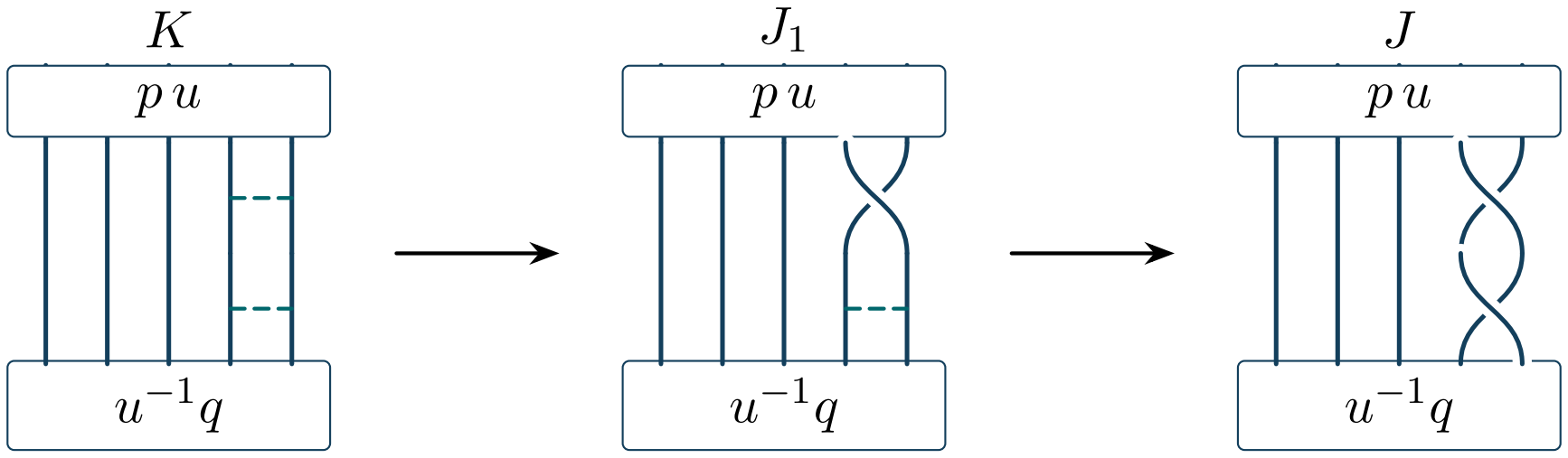

One may compute the Alexander polynomials by starting with five
variables and propagating each pair through a positive letter by
$(a,b)\mapsto(a+t(b-a),a)$ and through a negative letter by the
inverse rule. Subtract the final row of five colors from the initial
one, and delete the last variable and last equation. This gives
a based Alexander matrix by the Wirtinger relations. The product
of the meridians is preserved, so the omitted equation is redundant.
The three determinants are
\begin{equation}\label{eq:smallpolys}
\begin{array}{c|l}
 r&\text{based determinant}\\\hline
 0&t(3t^2-5t+3)(t^4-4t^3+7t^2-4t+1)\\
 1&-t(t-1)(3t^4-11t^3+19t^2-11t+3)\\
 2&t^3 .
\end{array}
\end{equation}
In particular $\Delta_J=1$. By the disk theorem
\cite[Theorem~11.7A]{FQ} choose a locally flat disk for $J$
with infinite cyclic exterior. Attach the two reversed saddles
to this disk. Each adds a $2$-handle to the exterior, so the
new group is a quotient of $\Z$. Its abelianization is $\Z$ by
duality. Thus the resulting punctured torus has infinite cyclic
exterior group. In doubling, both inclusions from the knot exterior
are the abelianization up to sign, since they take a meridian to a
generator. Van Kampen gives group $\Z$ for the double. Conway's
unknotting theorem for genus two~\cite[Theorem~1.1]{Conway}
therefore identifies this particular double as topologically
unknotted. The obstruction in Section~\ref{sec:traces} concerns
the possibility of replacing the cap by a smooth disk.

%% file: characters.tex
\section{Which punctured tori can occur together?}\label{sec:characters}

The genus-one surfaces just constructed illustrate a distinction.
For a surface $T\subset B^4$ with boundary $K$, write $W(T)$ for
its three-fold branched cover. We will show that in a genus-two
unknotted section, at least one side must have $H_1(W(T))=0$.
We give two ways of detecting sides which cannot play this role.
One works directly on a band diagram. The other applies to
compressions of a fixed Seifert surface.

\subsection{A simple deck module}
Put $G=H_1(Y)$ for $Y=\Sigma_3(K)$ as in Theorem~\ref{thm:cover}.
A presentation for $G$ is
\begin{equation}\label{eq:tripleA}
 \mathcal A=\begin{pmatrix}V+V^t&-V^t\\-V&V+V^t\end{pmatrix}.
\end{equation}
For example, cut the knot exterior along the Seifert surface and
join three copies cyclically. Alexander duality identifies the two
push-off maps with $V$ and $V^t$ up to the choice of side.
The extra cycle in the graph of spaces is the lifted meridian
and is killed by filling. The sum of the three copies of each
generator vanishes, since $V-V^t$ is unimodular. Set $z_0=x$, $z_1=y-x$, $z_2=-y$. Substitution in
$V z_i-V^t z_{i+1}=0$ for $i=0,1$ gives exactly the two block
rows in~\eqref{eq:tripleA}. The third relation follows by summing. Equivalently this is the
intersection matrix of the cover of a pushed-in Seifert surface
\cite{AK}. In the latter description use the differences of adjacent
lifts of a bounding membrane as a basis. The two sides of a single
difference contribute the two push-offs on the diagonal. Consecutive
differences have a common sheet with opposite signs, giving the
off-diagonal block.

Smith reduction gives ten unit factors and $80,80$. In particular
$H^1(Y;\F_2)$ has dimension two. If $c$ denotes the deck generator,
\begin{equation}\label{eq:deck}
                         1+c+c^2=0 \quad\text{on }G .
\end{equation}
Indeed any loop can be moved off the branch set. The transfer of
its projection is the sum of its three translates. Downstairs
the first homology is generated by a meridian, whose transfer dies
in the filling. Since $X^2+X+1$ is irreducible over $\F_2$,
the binary character space is a simple deck module.

\begin{prop}\label{prop:nonP}
If a smooth unknotted surface of genus two has section $K$, then
one of the two three-fold branched covers $W$ has
\[
 H_1(W)=0,\qquad H_2(W)\cong\Z^4,\qquad \sign(W)=-4 .
\]
Its intersection form is even and negative definite.
\end{prop}
\begin{proof}
The determinant forces two punctured tori. Dualizing~\eqref{eq:joint}
over $\F_2$ gives two disjoint invariant images in $H^1(Y;\F_2)$.
Inverting the deck generator on one side does not affect invariance.
By simplicity at least one image vanishes, so $H_1(W)$ has odd order.
Its square divides $6400$ by~\eqref{eq:link}. The possibilities
are one and five. On a quotient of order five an automorphism of
order dividing three is trivial. Equation~\eqref{eq:deck} would
then give $3=0$ on this quotient, a contradiction.
The freeness follows from Lemma~\ref{lem:subquotient}.
We have $\chi(W)=3-2(-1)=5$ and $b_1=b_3=0$. The signature is
the sum of the two cube-root signatures~\cite[Lemma~2.2]{Bar}.
Finally the cover is spin. Pull back the ambient spin structure
away from the branch surface. On a normal circle its bounding spin
structure has bounding pullback under an odd-degree map. It
therefore extends over the normal disks. This gives evenness.
\end{proof}

\subsection{A character which survives every choice of cap}
Let $\F_4=\F_2[q]/(q^2+q+1)$. Color meridians by affine maps
$z\mapsto qz+a$. A positive braid generator sends
\[
                    (a,b)\longmapsto(a+q(b-a),a).
\]
Take the inverse at a negative crossing. Simultaneous translation
of the colors allows the first color to be zero. Based fixed
colorings are the equivariant maps
$H_1(\Sigma_3(L);\F_2)\to(\F_4,+)$ with deck action $q$,
up to inverting the generator. To see this, impose the relation
$\mu^3=1$ on the knot group. Its exponent modulo three has kernel
$\pi_1\Sigma_3(L)$ by branched filling and splits by $\mu$.
Restricting the affine action to the kernel gives translations.
Conversely an equivariant homomorphism extends by sending $\mu$
to multiplication by $q$. By the transfer argument above there
is no invariant summand. In particular four based colorings mean
that the homology is a single copy of the simple binary module.

\begin{prop}\label{prop:cap}
Suppose two disjoint coherent bands take $K$ to a knot $L$ with
four based colorings. Suppose that in both saddle boxes the two
incoming colors agree for the coloring of $w$ starting with
\begin{equation}\label{eq:f4}
                       (0,1,q+1,0,q+1).
\end{equation}
Cap the result by any smooth disk for $L$, if one exists.
Every order-two character on $Y$ extends over the resulting
branched cover with values in $\Q/\Z$.
In particular no two sides so obtained form an unknotted surface.
\end{prop}
\begin{proof}
The coloring~\eqref{eq:f4} is fixed by $w$. Inserting the two
cancelling conjugators first makes the saddle relations simply
equalities of adjacent meridians. The equal colors satisfy these
relations, and a crossing of equally colored strands preserves the
colors. The affine representation thus extends across the exterior
of the saddle trace. Its restriction upstairs is by translations
and extends over branched filling, since each meridian cube acts
trivially. At each end the image contains a nonzero translation
and is stable under multiplication by $q$. It is all of $\F_4$.
Taking the two independent binary functionals gives trace characters
restricting to bases of the character spaces at both ends.

Let $B$ be the three-fold cover branched over the cap and $Y_L$
its boundary. The relative meridian filtration argument preceding
Lemma~\ref{lem:subquotient}, applied to a disk exterior, shows that
$B$ is a rational homology ball. No surjectivity assumption on
$H_1(Y_L)\to H_1(B)$ is necessary. In the exact sequence
\[
 0\to H_2(B)\to H_2(B,Y_L)\to H_1(Y_L)
       \to H_1(B)\to H_1(B,Y_L)\to0
\]
the orders of the two relative groups are $|H_1(B)|$ and
$|H_2(B)|$ by duality. The image $I$ in $H_1(B)$ therefore has
order $\sqrt{|H_1(Y_L)|}$, which is even. Pulling back
$\Hom(I,\F_2)$ gives a nonzero invariant subspace of the simple
module $H^1(Y_L;\F_2)$, hence the entire module. Embed $\F_2$
in $\Q/\Z$ by $1\mapsto1/2$. Divisibility of $\Q/\Z$ extends
each character of $I$ to $H_1(B)$. Its order on $B$ may increase.

We may now glue the cap character to the trace character by
Mayer--Vietoris. If two such sides were joined, choose the same
nonzero boundary character on both, taking account of the chosen
boundary identification. It would extend to the whole closed
branched cover, contradicting simple connectivity.
\end{proof}

Here are two finite applications. The 76 pairs in
\urlfile{327-pairs76.txt} satisfy the hypotheses of
Proposition~\ref{prop:cap}. Each line specifies two bands by a cut,
a signed index, a length and that many letters. Move the bands to
the top in the printed order by prefixing each conjugator with the
corresponding prefix of $w$. At each centre compare the adjacent
entries of~\eqref{eq:f4} transported along this prefix and conjugator.
For the terminal word, testing the $4^4$ based tuples gives exactly
the four scalar multiples of~\eqref{eq:f4}. This argument works
independently of the knot names suggested by preliminary polynomial
comparisons.

The 872 triples in \urlfile{327-872.txt} use 107 distinct band
labels. The identical equality check holds at every one of these
labels. Thus if a triple gives $U_2$, its doubled ribbon surface
has a nonabelian quotient of the exterior group. Indeed all three
tube relations preserve the coloring, and affine maps with distinct
translation parts do not commute. This excludes those doubles.

\subsection{Cutting along a three-manifold}\label{sec:cut}
The next argument gives a test for an arbitrary smooth punctured
torus $T$ with boundary $K$. Fix the genus-three Seifert surface $F$
of Appendix~\ref{sec:stripmodel}. Its integral Seifert form, up
to overall sign and transpose, in the indicated basis is
\begin{equation}\label{eq:Vr}
 V_F=\begin{pmatrix}
 -2&-1&-1&-1&-1&0\\
 0&-1&0&0&-1&0\\
 -1&0&-2&-1&0&0\\
 0&0&0&1&0&0\\
 0&0&0&1&1&0\\
 1&0&1&1&0&-1
 \end{pmatrix}.
\end{equation}
In this subsection take homology over $\F_2$. Write $V_F(x,y)=
x^t V_F y$ on columns. The form is nonsingular modulo two. Define
$S$ by $V_F(r,x)=V_F(Sx,r)$ for every $r$, and put
$P=\ker(S^3-I)$. Thus $S=(V_F^t)^{-1}V_F$.
In binary notation with the first coordinate most significant,
$P\setminus0=\{14,36,42\}$.

Choose a connected oriented hypersurface $H$ in the ball from $F$
to $T$ with common corner $K$. Such an $H$ exists. Represent the
integral meridional class on the exterior of $T$ by a map to the
circle. On the knot exterior prescribe a map with regular fiber the
truncated $F$, obtained by wrapping a bicollar once around the
circle. On the normal circle bundle of $T$ use the angular map.
The normal bundle is trivial, and changing its trivialization by a
map $T\to S^1$ removes the horizontal part of the meridional class.
The boundary framing has linking zero, so the two prescriptions
agree after adjusting the collar. Their union represents the
restriction of the meridional class, since the two boundary pieces
and their intersection are connected. As $S^1$ is a $K(\Z,1)$,
the boundary map extends by homotopy extension. Take a regular
fiber, add the radial collar to $T$ and discard any closed components.

\begin{prop}\label{prop:plane}
Let $D_H=\ker(H_1(F)\to H_1(H))$. Then $D_H$ is a totally
$V_F$-isotropic plane. There are seventeen such planes. The sixteen
different from $P$ pair perfectly with $P$ under the surface
intersection form. Moreover
\begin{enumerate}
\item if $D_H=P$, then $H^1(W(T);\F_2)\ne0$,
\item if $D_H\ne P$, then the restriction
$H^1(W(T);\F_2)\to H^1(Y;\F_2)$ is zero.
\end{enumerate}
If $H_1(Y)\to H_1(W(T))$ is onto, restriction in the first case
is an isomorphism. In an unknotted genus-two section at least one
side has $D_H\ne P$ for every choice of $H$.
\end{prop}
\begin{proof}
The boundary of $H$ has genus four. By duality the kernel on first
homology from its boundary has dimension four. Its intersection
with the six-dimensional $F$ summand has dimension at least two.
For two cycles in this intersection, bound both by chains in $H$
and push one chain off $H$. Their intersection is zero and computes
the linking of one boundary cycle with a push-off of the other.
Hence $V_F$ vanishes on $D_H$.

Here is the full finite linear algebra test for~\eqref{eq:Vr}.
For $1\le i<j\le63$, let $x,y$ be the binary columns encoded by
$i,j$. Keep $\{i,j,i\mathbin{\mathrm{xor}}j\}$ exactly when
$V_F(x,x),V_F(y,y),V_F(x,y),V_F(y,x)$ all vanish. Removing
duplicates leaves seventeen triples. For each triple, trying
each column $z$ outside its span gives no extension with
$V_F(z,z)=V_F(x,z)=V_F(z,x)=V_F(y,z)=V_F(z,y)=0$.
For each triple other than $P$, the matrix of $V_F+V_F^t$ between
$x,y$ and the columns $14,36$ has determinant one. This proves
the claims about planes, including $P\cap D_H=0$ if $P\ne D_H$.

Cut the exterior along the truncated $H$, obtaining $X$.
Pushing its faces inwards identifies its interior up to homotopy
with the complement of $H\setminus F$ in the open ball. Near $T$
this is the operation of cutting a normal disk along a radial ray.
The one-point compactification of $H\setminus F$ is $H/F$.
Alexander duality gives
\[
                  H^1(X)\cong H_2(H,F).
\]
The space $X$ is connected since $H_3(H,F)=0$. Restriction to the
cut knot exterior is the boundary map to $H_1(F)$ followed by
three-dimensional Alexander duality. Indeed a class represented
by a relative two-chain evaluates by linking with that chain,
and in a boundary collar it evaluates by linking with its boundary.
Its image is $D_H$ and its kernel $U$ has dimension $b=b_2(H)$.
On the other hand $\chi(H)=-3$, so $b_1(H)=4+b$.
The image of $H_1(F)$ in $H_1(H)$ has dimension four. Its
annihilator $E\subset H^1(H)$ also has dimension $b$.

The three-fold exterior cover consists of three copies of $X$
joined in a cycle along $H$. By Mayer--Vietoris its first cohomology
maps onto triples of classes on $X$ matching at each interface.
The kernel is the one-dimensional cohomology of the cycle graph.
The pullback of the downstairs meridional class lies in this kernel
and evaluates to one on the lifted meridian cube. Consequently
every matching triple has a unique lift vanishing on that cube.
This is precisely the condition for extension across the branched
filling, by the normal circle bundle sequence. We have thus
identified $H^1(W(T))$ with the space of matching triples.
The same argument on the boundary identifies $H^1(Y)$ with triples
of boundary vectors. On the image of $H_1(F)$ the two faces
evaluate by the two Seifert push-offs. Hence, up to reversing the
order of the three sheets, the boundary vectors are
\[
                         x,\ Sx,\ S^2x,\qquad S^3x=x .
\]
In particular a single cut copy detects every boundary class.

When $D_H\ne P$, the first vector belongs to $D_H\cap P=0$,
proving the second assertion. When $D_H=P$, consider the map
$U^3\to E^3$ given by the three differences of the restrictions
at the interfaces. If this square map has a kernel, any nonzero
kernel vector gives a nonzero matching triple. Otherwise lift
$x,Sx,S^2x$ for $0\ne x\in P$ arbitrarily to $H^1(X)^3$.
The remaining differences lie in $E^3$, so they can be corrected
using $U^3$. Again a nonzero triple results.

Under the boundary surjectivity hypothesis the restriction is
injective, and a nonzero image must be the whole simple module.
The last assertion follows from~\eqref{eq:joint} or
Proposition~\ref{prop:nonP}.
\end{proof}

For the three explicit compression systems in
Appendix~\ref{sec:stripmodel}, the hypersurface obtained by
attaching two three-dimensional $2$-handles to $F\times I$ has
$D_H=P$ and $b_2(H)=0$. In this case the correction map in the proof
has zero-dimensional source and target. All binary boundary characters
extend, whatever disjoint compressing disks are used. Thus two such
sides cannot be joined to form an unknotted surface. The same holds
for a compression side and a side from Proposition~\ref{prop:cap},
by taking coefficients in $\Q/\Z$.

%% file: floer.tex
\section{The Floer homology of the three-fold cover}\label{sec:floer}

We compute the gradings of the 6,400 summands of $\HF(Y)$.
There are three separate issues. The absolute grading of the invariant
spin structure can be found without a Heegaard diagram. To determine
the ranks we need only some of the disk counts. To use the answer
for band surgery we must also identify cycles in the knot exterior
with differences of generators. We treat these in turn.

\subsection{The absolute grading at the invariant spin structure}
By~\eqref{eq:deck}, a fixed element of $G$ is killed by three, so
is zero. The action on the four spin structures is affine over
$H^1(Y;\F_2)$ and its linear part has no fixed vector other than
zero. Thus it has a unique fixed point $\mathfrak s_0$. We use
the same notation for the induced $\Spinc$ structure, also the
unique fixed point of the action on $\Spinc(Y)$.

\begin{prop}\label{prop:spin}
In the chosen orientation,
\[
 d(Y,\mathfrak s_0)=1,\qquad
 \alpha(Y,\mathfrak s_0)=\beta(Y,\mathfrak s_0)=
 \gamma(Y,\mathfrak s_0)=\tfrac12 .
\]
For the deck action of $\Z/3$ the Baraglia--Hekmati invariants satisfy
$\delta_j(Y,\mathfrak s_0)=1/2$ for every $j\ge0$.
\end{prop}
\begin{proof}
The punctured torus $F_0$ of Section~\ref{sec:exception} gives a
branched cover $P_0$ of the ball. A second movie uses the two bands
\[
                       (6,\varnothing,1),\quad(12,(-2),1).
\]
The resulting closure reduces in 22 moves to the two-braid with
five equal crossings, up to mirror. Thus the second movie is a
genus-one cobordism from $K$ to $T(2,5)$ or its mirror. Denote
its branched cover by $X$, with outgoing end $S$.

Apply the cyclic branched cover formula~\cite[Lemma~2.2]{Bar} in
degree three to the ball and to $S^3\times I$. The base has
$H_1=0$ in both cases and the relative surface class is zero.
Both covers have $b_1=0$ and $b_2=4$. For $P_0$ the signature
is $-4$ by~\eqref{eq:DeltaK}. The two cube-root signatures of
$T(2,5)$ sum to $-8$ in the positive orientation and to $8$ for
its mirror. For instance the symmetrized simple chain model at a
cube root is tridiagonal with diagonal $-3$ and off-diagonal
entries of absolute value $\sqrt3$. Its leading minors are
$-3,6,-9,9$. The signature of $X$ is the outgoing sum minus $-4$,
so the rank bound forces the outgoing sum to be $-8$ and
$\sign(X)=-4$.

Both covers are spin by the odd-degree meridian argument of
Proposition~\ref{prop:nonP}. The resulting spin structure is
invariant, since restriction to the complement of the branch
surface is injective on spin structures. Indeed every loop can be
moved off the surface, so restriction on degree-one cohomology
is injective. In particular the structures induced on $Y$ agree.

The underlying unoriented manifold $S$ is the Brieskorn sphere
$\Sigma(2,3,5)$. Its two orientations have correction terms $\pm2$,
by the negative $E_8$ plumbing~\cite[Corollary~1.5]{OSplumb}.
For a negative definite filling $P$ the correction-term bound is
\begin{equation}\label{eq:OS}
            c_1(\mathfrak t)^2+b_2(P)\le4d(\partial P,\mathfrak t|_{\partial P})
\end{equation}
\cite[Theorem~9.6]{OSabs}. Applied to $P_0$ and $X$ it gives
\[
                   1\le d(Y,\mathfrak s_0)\le d(S)-1.
\]
For the second application remove a neighborhood of an arc joining
the two ends. This leaves the intersection form unchanged by excision
and gives boundary $(-Y)\# S$. Use orientation reversal and additivity
of $d$~\cite[Proposition~4.2 and Theorem~4.3]{OSabs}.
Thus $d(S)=2$ and $d(Y,\mathfrak s_0)=1$.

Puncturing $P_0$ gives a pair of spin cobordisms from $S^3$ to
$Y$ and from $Y$ to $S$. For each of the three $\operatorname{Pin}(2)$
invariants the negative definite inequality raises the lower bound by
$-\sign/8=1/2$ at each step. The end values are zero and one
\cite[Proposition~3.9 and Section~3.8]{Man}. Both inequalities
are therefore equalities. For the equivariant invariants use
the one-boundary and two-boundary versions of
\cite[Theorem~5.3]{BH} on $P_0$ and $X$. The action preserves
each boundary component and the spin structure, and the invariant
subspace is negative definite. As $b^+=0$ there is no shift of
$j$. The end value is $\delta_j(S)=1$ for all $j\ge0$
\cite[Remark~6.7 and Example~7.1]{BH}. Again the two inequalities
give $1/2\le\delta_j(Y,\mathfrak s_0)\le1-1/2$.
The corresponding knot invariant in the normalization of~\cite{BH}
is $4\delta_j=2$.
\end{proof}

\subsection{A bridge diagram and its lifts}\label{sec:lift}
We describe the diagram sufficiently explicitly to reconstruct its
regions and cyclic orders. Our planar diagram of $K$ has rows
\begin{equation}\label{eq:pdK}
\begin{array}{rrrr@{\quad}rrrr@{\quad}rrrr}
6&2&7&1&18&6&19&5&12&4&13&3\\
14&10&15&9&10&20&11&19&20&14&21&13\\
4&12&5&11&22&15&1&16&16&7&17&8\\
8&21&9&22&2&18&3&17
\end{array}
\end{equation}
The ordered comparison with $w$ is in
Appendix~\ref{app:diagrams}. There are eight positive crossings,
and pairing slots $0,1$ and $2,3$ gives seven circles. The
alternating diagram signature $7-1-8=-2$ fixes the sign.

Replace overpasses in this projection to obtain three upper bridges
$A_0,A_1,A_2$ alternating with lower bridges $B_0,B_1,B_2$ in the
order $A_0B_0A_1B_1A_2B_2$. At each replacement, cutting out the
old and new overpass gives the same oriented immersed arc with
the same ordered ends, crossing signs and rotations. Its connected
rotation system determines its embedding on the sphere. Both removed
intervals can be taken above this arc and isotoped there relative to
their ends. Appendix~\ref{app:bridge} gives the replacements and
the final crossing order. The successive crossing counts are
\[
                      11,13,15,16,18,20,26,42,60 .
\]
The price of more crossings is offset by a Heegaard splitting of
small genus.

The three-fold cover of the bridge sphere branched at six points
has Euler characteristic $3\cdot2-6\cdot2=-6$. In either ball cut
off a ball about each trivial arc by a disk. Each of these three
balls lifts to one ball and the central ball has three lifts.
The nine lifted disks have dual graph $K_{3,3}$. Retaining the four
disks complementary to a spanning tree cuts the covering handlebody
to a ball. Use the upper disks for $\alpha$ and the lower ones
for $\beta$. We orient the projection sphere as seen from above.
This is opposite to its orientation as boundary of the upper ball.
With the $\alpha$-side convention of~\cite[Section~2.1]{OS}
the diagram computes $-Y$.

\begin{figure}[htbp]
\centering
\begin{tikzpicture}[x=1cm,y=1cm,>=Stealth,
 centerball/.style={circle,draw=ink,fill=white,minimum size=6mm,inner sep=.8pt,font=\small},
 tree/.style={draw=black!55,line width=.8pt},chosen/.style={draw=sea,thick,dashed}]
\foreach \i in {0,1,2}{
 \node[centerball] (C\i) at ({1.45*\i},1.75) {$s_{\i}$};
 \node[centerball] (A\i) at ({1.45*\i},0) {$A_{\i}$};
}
\foreach \i in {0,1,2}\draw[tree] (C\i)--(A1);
\foreach \i in {0,2}{
 \draw[tree] (C2)--(A\i);
 \foreach \j in {0,1}\draw[chosen] (C\j)--(A\i);
}
\begin{scope}[shift={(7.15,.84)}]
\fill[ink!8] (-1.55,-.28) rectangle (1.55,.28);
\fill[sea!10] (-.34,-1.12) rectangle (.34,1.12);
\draw[ink,thick,->] (-1.55,-.28)--(1.55,-.28);
\draw[ink,thick,<-] (-1.55,.28)--(1.55,.28);
\draw[sea,thick,->] (.34,-1.12)--(.34,1.12);
\draw[sea,thick,<-] (-.34,-1.12)--(-.34,1.12);
\foreach \i/\j/\sgn in {.34/-.28/+,-.34/.28/+,.34/.28/-,-.34/-.28/-}{
 \node[circle,inner sep=0pt,fill=white,font=\small] at (\i,\j) {$\sgn$};
}
\node[right,font=\small] at (1.56,-.28) {$a=+$};
\node[right,font=\small] at (1.56,.28) {$a=-$};
\node[below,font=\small] at (.34,-1.12) {$b=+$};
\node[below,font=\small] at (-.45,-1.12) {$b=-$};
\end{scope}
\end{tikzpicture}
\caption{Left, the four chosen upper disks (dashed) and the
complementary tree. Right, the four local signs at a positive
crossing of oriented bridges. The horizontal strip belongs to $A$.}
\label{fig:lifts}
\end{figure}
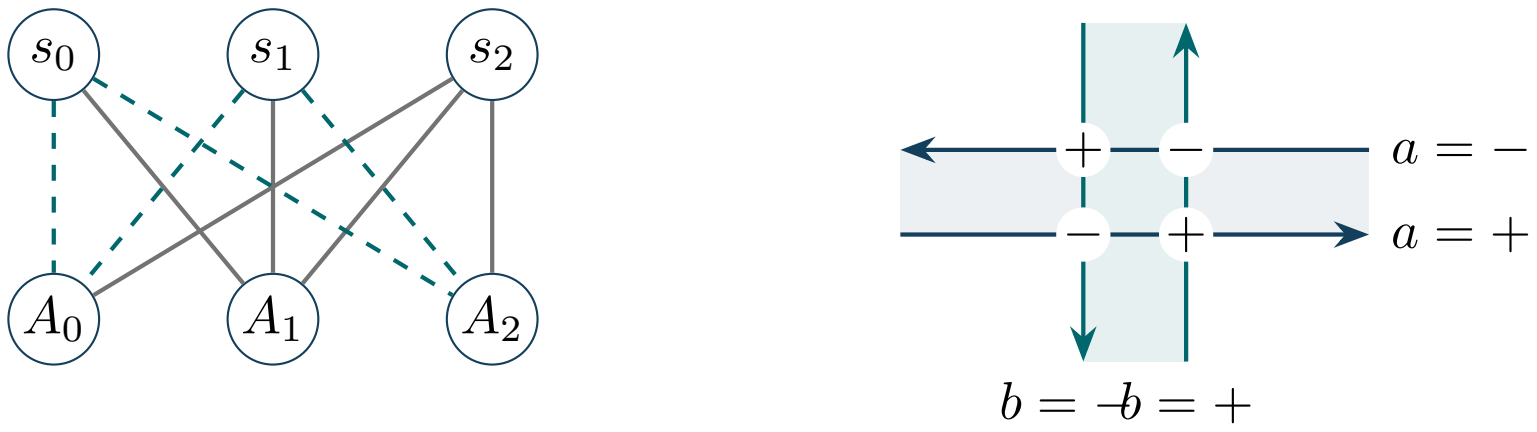

Number the lifts of a disk by $3i+k$, with $i$ the bridge index
and $k$ the sheet in $\Z/3$. Take the curves around thin strips
about the projected bridges, traversing the right edge forwards.
Use the $A$ arcs as branch cuts. At a crossing let $z$ be the sign
of the pair of tangents $(A,B)$. Denote the two sides of a strip
by $+1$ on the right and $-1$ on the left. Along a forward $B$
the two sides $a$ of $A$ occur in order $z,-z$. Along a forward
$A$ the sides $b$ of $B$ occur in order $-z,z$. The intersection
sign is $zab$, as in Figure~\ref{fig:lifts}.

More precisely, if $t$ is the sum of the preceding crossing signs
along $B$, a point on the $k$th lift of the $B$ strip meets lift
\begin{equation}\label{eq:sheet}
            k+t+z\,\unit_{a\ne z}+\unit_{b=-1}\pmod3
\end{equation}
of the $A$ strip. Crossing the cut changes the level by $z$.
The extra one on the left comes from passing the incident cut
once at the terminal cap. Number the bridge endpoints in order
from zero, starting at the beginning of $A_0$. Each endpoint
contributes two intersections, one per side $b$ of $B$, with
sign $(-1)^p b$ at endpoint $p$. Their offsets are $t+\unit_{b=-1}$,
using $t=0$ at the initial end of $B$ and the full sum at the
terminal end. On the $A$ circle the initial cap encounters
$b=-1,+1$, followed by the right side of $A$, the terminal cap
with $b=+1,-1$, and the left side in reverse order.

There is initially one arbitrary sheet shift for each $B$ family.
The three disks incident to one central ball have boundary sum zero
in homology with consistent orientations. Fix the first shift at
zero. Among the nine remaining choices precisely one makes the sum
of the corresponding three columns of the full signed intersection
matrix zero in every row. Since the geometric labeling has this
property, this determines the relative shifts.

Choose indices $(0,1,6,7)$ for $\alpha$ and $(0,1,7,8)$ for
$\beta$. On each side the unselected edges form the star at the
middle branch ball together with one edge to each other branch ball.
The signed and unsigned intersection matrices are
\begin{equation}\label{eq:intersection}
 M=\begin{pmatrix}
 -7&-3&-4&1\\10&-7&3&-4\\-3&6&-3&-5\\-3&-3&8&-3
 \end{pmatrix},\qquad
 N=\begin{pmatrix}
 11&11&8&9\\12&11&9&8\\5&6&7&7\\5&5&8&7
 \end{pmatrix}.
\end{equation}
There are 129 vertices and 258 edges. Following the left sides
of the edges gives 111 quadrilateral and twelve hexagonal boundary
walks. The graph is connected. The complementary surfaces together
have Euler characteristic $-6-129+258=123$, equal to the number
of boundary walks. Each component has Euler characteristic at most
its number of boundary circles, with equality only for a disk.
Thus these 123 walks really do give disk regions.

\subsection{A partial differential suffices}\label{sec:cancellation}
A generator is a choice of one intersection on each $\alpha$ and
each $\beta$. Its sign is the permutation sign times the product
of the four local signs. Thus the total number of generators is
$\per N=92,938$ and their signed sum is $\det M=6,400$.
We need to show that enough generators cancel in each $\Spinc$
structure.

To label the blocks, let $E$ send a domain to minus the boundary
of its $\alpha$ boundary. At each intersection add the four
sector multiplicities with alternating signs, starting with $+$
on the left of the outgoing $\alpha$ edge. A repeated region is
counted once for each incident sector. Solve the rational equations
\begin{equation}\label{eq:corner}
                E D_{\mathbf x\mathbf y}
                       =\unit_{\mathbf x}-\unit_{\mathbf y}.
\end{equation}
The right side is the difference of the two indicator vectors.
The kernel consists of constants. For an explicit inverse, use
the incidence graph on the four $\alpha$ and four $\beta$ circles,
with an edge at each intersection. Omit the seven rows of a spanning
tree and the column of region zero. The remaining $122$ by $122$
matrix has determinant of absolute value $6,400$ and inverse with
denominators dividing $80$. Put the omitted coefficient equal to
zero and check all 129 equations against a fixed reference generator.
Linearity then checks every pair. In particular there are no nonzero
pointed periodic domains and the diagram is admissible.

The two generators lie in the same $\Spinc$ structure precisely
when~\eqref{eq:corner} has an integral solution. Indeed their
difference cycle must bound modulo the full $\alpha$ and $\beta$
circles, which is exactly the integral domain condition
\cite[Definition~2.11 and Proposition~2.15]{OS}.
Grouping fractional parts gives $6,400$ blocks, of maximum size
$109$, each with signed sum one. This last statement computes the
Euler characteristic. The following observation will give the rank.

\begin{lemma}\label{lem:pivot}
Let a finite graded chain complex have a specified set of possible
arrows containing the support of its differential. Suppose an arrow
$x\to y$ has unit coefficient and is the only possible arrow out
of $x$ or the only possible arrow into $y$. Deleting $x,y$ and all
incident arrows, with the other coefficients unchanged, gives a
chain homotopy equivalent complex.
\end{lemma}
\begin{proof}
Write $d_{ij}$ for the coefficient from $i$ to $j$. Replace $y$
by $d(x)$ and split off the contractible pair generated by $x,d(x)$.
On the complementary generators the induced coefficient is
$d_{ij}-d_{iy}d_{xy}^{-1}d_{xj}$. One of the two outside factors
in the second term is zero by hypothesis. The usual elimination
preserves the grading of the remaining generators.
\end{proof}

We explain exactly which arrows we retain and which coefficients
we use. For each ordered pair of opposite signs in a block,
subtract the minimum coefficient of $D_{\mathbf x\mathbf y}$
from every region. This is the unique nonnegative representative
that can have multiplicity zero at any basepoint. For a region
with $k$ corners write $e=1-k/4$ and extend by linearity. Let
$n_{\mathbf x}$ be the sum over the four points of $\mathbf x$ of
the averages of the four adjacent multiplicities. The index is
\begin{equation}\label{eq:index}
        \mu(D)=e(D)+n_{\mathbf x}(D)+n_{\mathbf y}(D)
\end{equation}
by Lipshitz's formula~\cite[Section~4]{Lip,LipErr}.
A differential changes parity, has index one and has a positive
domain missing the basepoint. Before imposing the basepoint condition
the index-one counts are
\[
\begin{array}{c|rrrr|r}
 \max D&1&2&3&4&\text{total}\\\hline
 \#&327,118&313,644&26,389&270&667,421 .
\end{array}
\]
For a chosen basepoint discard precisely the domains containing it.
Every other candidate stays in the list, even if its count is unknown.

\begin{lemma}\label{lem:rectangle}
In the above list, suppose $D$ is a union of quadrilateral regions
of multiplicity one, forming an embedded disk with four convex
corners. Suppose the generators differ in two coordinates, the
moving points occupy the four corners and the stationary points
miss the disk. Then the corresponding coefficient is a unit for a
suitable common choice of Floer data.
\end{lemma}
\begin{proof}
We recall the local rectangle count of~\cite[proof of Theorem~3.4]{SW}.
In the cylindrical description with split complex structure the
nonconstant part projects with degree one over the interior of
the disk. Positivity and the single quadrant at each corner
identify its compactification with the rectangle. The other two
coordinates give trivial strips. For the projection to the strip,
map the rectangle conformally to the upper half-plane. The alternating
four ends prescribe two zeros and two poles for the exponential of
the strip coordinate. The rational function with these zeros and
poles is unique up to a positive real factor. Its two zeros and
poles interlace on the real circle, so with the boundary sign fixed
it takes the upper half-plane to itself. The positive factor is strip
translation. The local regularity argument in~\cite[Theorem~3.4]{SW}
gives one regular solution modulo translation.

Here the diagram also has hexagons. We use the local count only in
the direction just proved. To justify simultaneous use, each candidate
of index one has an edge between multiplicities zero and one, checked
on the region list. This gives the boundary injectivity used for
generic perturbation of the curves in the split setting
\cite[Proposition~3.9, Lemma~3.10 and the ensuing discussion]{Lip}.
Equivalently, for the rectangles take generic Floer data sufficiently
close to the regular local problem. In a broken limit every
nonconstant subdomain would be supported on the same quadrilaterals,
so would have Euler measure zero and positive integral index by
its moving corners. A nonzero periodic domain missing the basepoint
is impossible. Sphere bubbles and boundary degenerations are excluded
by the zero basepoint multiplicity and the connected complements of
the complete disk systems. Thus index one precludes breaking.
Compactness and regularity preserve the count under a sufficiently
small perturbation, common to the finite set of rectangles.
\end{proof}

To identify these disks we test that all coefficients are zero or
one, exactly two coordinates move, exactly one quadrant occurs
at each moving point and none at the stationary points. On the
support we check edge connectivity and exclude opposite pairs of
quadrants and vertices with three quadrants. We require four
one-quadrant vertices, all constituent faces quadrilateral, and
vertices minus edges plus faces equal to one. The support is then
a connected orientable surface with boundary of Euler characteristic
one, hence a disk. Its sides run alternately along the two curve
families. This gives 930 distinct supports and 108,080 unit entries
before the basepoint test. For each basepoint we repeatedly apply
Lemma~\ref{lem:pivot}, stopping as soon as one generator remains
or no eligible arrow exists.
\subsection{Changing the basepoint}\label{sec:grading}
We now compare different choices of a \emph{single} basepoint.
There are two changes to keep track of, a translation of the labels
and a change in the relative grading. Use the numbering of
Appendix~\ref{app:bridge}. For $\mathbf o=(3,41,82,108)$ normalize
$D_{\mathbf x\mathbf o}$ to vanish on region zero. With basepoint
there assign to a generator the row
\begin{equation}\label{eq:label}
 \ell(\mathbf x)=80\big(D_{\mathbf x\mathbf o}(1),
                         D_{\mathbf x\mathbf o}(4)\big)\pmod {80}.
\end{equation}
These two entries distinguish all 6,400 fractional parts. We check
that they give affine coordinates using the following independent
description of the first homology.

Intersect a cycle with the $\alpha$ disks. The resulting column $h$
is defined modulo the columns of $M$, since the $\beta$ disks
supply the relations. The presentation $\Z^4/M\Z^4$ therefore
embeds into $(\Z/80)^4$ by $h\mapsto80M^{-1}h\bmod80$, with
\[
 80M^{-1}=\begin{pmatrix}
 -5&3&-1&-4\\-8&-5&3&-1\\-6&-3&-3&7\\-3&-6&-10&-3
 \end{pmatrix}.
\]
For generator differences push the $\alpha$ portions of the
difference cycle off the $\alpha$ curves. On each oriented $\beta$
curve accumulate the signed intersections starting at any point.
At a positive intersection include it before recording the negative
of the running column and at a negative one include it afterwards.
This is the endpoint rule for pushing the ends to the left of
$\alpha$. Sum the four recorded columns and subtract the reference
sum. The arbitrary starting columns cancel. The images of the
resulting columns under the displayed map, grouped by~\eqref{eq:label},
are constant on each block and agree at every $(i,j)$ with $i$
times the image at $(1,0)$ plus $j$ times the image at $(0,1)$.
This checks the linear identification on the entire group.

Moving the basepoint from the right to the left of $\alpha_i$ adds
the class of the $i$th coordinate column
\cite[Definition~2.11 and Lemma~2.19]{OS}.
Integrating these increments along paths avoiding $\beta$ gives
the translation $t_z$ for region $z$. In particular $\ell+t_z$
is the label at $z$. Path independence is checked on the edges
of the dual graph.

For the relative grading between any two generators, even in
different torsion $\Spinc$ structures, use the rational domain
in~\eqref{eq:index} normalized to vanish at the basepoint
\cite[Proposition~2.13 and Theorem~4.1]{LL}. This amounts to
clearing the denominators, evaluating the three linear terms, and
dividing by the common denominator. Write $g_z$ for $80$ times
this grading relative to $\mathbf o$. Then
\[
 g_z(\mathbf x)=g_0(\mathbf x)-160D_{\mathbf x\mathbf o}(z).
\]
Indeed subtracting a copy of the entire Heegaard surface decreases
the formula by $-6+4+4=2$.

There is a useful check on the direction of the translation.
In each block the generators of the majority sign have a common
grading modulo two. Every cancellation removes two generators of
opposite signs. The majority grading residue is therefore determined
by homology even in an incompletely reduced block. In units of
$1/80$, let $f$ be these residues at basepoint zero. Its second
differences in the two coordinate directions are
\[
                (\Delta_i\Delta_j f)_{ij}
                 =2\begin{pmatrix}66&71\\71&34\end{pmatrix}
                    \pmod {160}
\]
at every entry. The matrix after dividing by two is invertible
modulo 80. Thus a translation changing $f$ by a constant must be
zero, by taking first differences. For all 123 choices of region
the translations computed from paths agree with those obtained by
matching these residues up to an additive constant.

\begin{computation}\label{comp:rank}
For each hexagonal basepoint, retain the possible arrows and mark
the rectangle units as above. Scan the generators in the order of
Appendix~\ref{app:bridge}, inspecting the outgoing arrows before
the incoming ones. At the first eligible unit delete the pair and
restart the scan. The first eight basepoints give the following
table. The column headed \emph{common} counts blocks reduced to one
generator both here and at basepoint zero. The offset is added to
$g_z$ to agree with $g_0$ on the common surviving gradings.
\[
\begin{array}{r@{\quad}c@{\qquad}rrrr}
\toprule
 z&t_z&\text{reduced}&\text{common}&\text{offset}&\text{union}\\
\midrule
 0 &(0,0)&5389&5389&0&5389\\
 17&(58,26)&5389&4572&-92&6206\\
 37&(71,6)&5389&4654&-84&6321\\
 40&(28,67)&5389&4624&-130&6378\\
 42&(25,45)&5389&4551&-160&6390\\
 51&(9,57)&5389&4524&-184&6398\\
 53&(17,28)&5388&4554&-116&6398\\
 68&(78,27)&5389&4553&-130&6400\\
\bottomrule
\end{array}
\]
Each offset is constant over the full common set. After adding
the offsets, the answers agree on all pairwise overlaps.
\end{computation}

\begin{ex}\label{ex:basepoint}
Consider the label $(63,49)$. At basepoint zero the block has
three generators with the following possible arrows
\[
 (36,68,97,127)\longrightarrow (35,68,98,128)
                         \longleftarrow (34,69,99,104).
\]
Neither coefficient is determined by the rectangle test. At basepoint
17 the same $\Spinc$ structure is represented by the block originally
labeled $(63,49)-(58,26)=(5,23)$. The arrows are now
\[
 (21,62,96,123)\longrightarrow(24,59,95,122)
                         \xleftarrow{\ \pm1\ }(25,58,95,122).
\]
Regions 49 and 84 form the rectangle for the right arrow. It is the
only possible outgoing arrow of its source, so it cancels regardless
of the other coefficient. The three gradings in the second calculation
are $20,-60,20$ in our units. The first generator remains and gives
$20-92=-72$ on the common scale.
\end{ex}

\subsection{Centering the table}
Write $L$ for the resulting array. Its minimum and maximum are
$-196$ and $60$. Every block has now been reduced to a single
generator. Thus $Y$ is an L-space, and the sole hat generator of
each block is in degree $d$ for its orientation. This follows from
the $U$ exact sequence~\cite[Section~2]{OSabs}, since the plus
group in such a block consists of a single tower.

To identify the spin origin recall that conjugation preserves the
grading and acts by inversion about a spin structure. Fix a maximum
at $u$. For every maximum $v$ (allowing $v=u$), test the
solutions of $2a=u+v$ by comparing $L(2a-x)$ with $L(x)$ on
the whole array. This gives just
\[
                (4,1),\ (4,41),\ (44,1),\ (44,41).
\]
These are the four spin structures and each has value $-138$.
To distinguish the invariant one put $f_a(x)=L(a+x)-L(a)$.
For each of the four choices, direct subtraction gives
$f_a(i,j)=r i^2+2sij+t j^2\bmod160$, where $r,t$ are the
values on the coordinate rows and $2s=f_a(1,1)-r-t$.
Enumerate ordered pairs of rows $u,v$ of norms $r,t\bmod160$
with mixed pairing $s\bmod80$ and unit determinant. For their
matrix $B$, retain precisely
\[
                 B^2+B+I=0\pmod {80},\qquad f_a(xB)=f_a(x)
                   \quad\text{for all }x ,
\]
the last equality over the integers. These conditions hold for
the actual deck action by~\eqref{eq:deck}. The sole centre left
is $a=(4,1)$ and the two matrices are
\begin{equation}\label{eq:C}
 C=\begin{pmatrix}0&17\\47&79\end{pmatrix},
 \qquad C^{-1}=\begin{pmatrix}79&63\\33&0\end{pmatrix}\pmod {80}.
\end{equation}
Since the diagram computes $-Y$, orientation reversal and
Proposition~\ref{prop:spin} give
\begin{equation}\label{eq:D}
 \boxed{\ D(x)=80d(Y,\mathfrak s_0+x)
       =80-\big(L(a+x)-L(a)\big)=-58-L(a+x).\ }
\end{equation}
It follows that $\min D=-118$, $\max D=138$, and $D=80$ at
all four spin structures. Reversing the order of pivot selection
gives the identical array. Appendix~\ref{app:crosscheck} proves
hyperbolicity and checks the grading differences by cellular
torsion, completing Theorem~\ref{thm:cover}.

%% file: fillings.tex
\section{Testing a filling without a specified movie}\label{sec:fillings}

Suppose $W$ is the side in Proposition~\ref{prop:nonP}.
We ask whether the full list of correction terms rules out its
intersection form. Write $H$ for the negative of this form, so
that lengths below are positive. A \emph{marking} will mean a
specified isomorphism from the group of boundary differences
$G$ to the discriminant group of the lattice, respecting the
quadratic congruence and intertwining the deck actions up to
inversion.

\subsection{The four lattices}
\begin{prop}\label{prop:four}
There is a basis in which $H$ has the form
\begin{equation}\label{eq:form}
 B(a,b,u,v)=
 \begin{pmatrix}
 2a&-a&u&v\\
 -a&2a&-u-v&u\\
 u&-u-v&2b&-b\\
 v&u&-b&2b
 \end{pmatrix}
\end{equation}
with $(a,b,u,v)$ one of
$(1,27,1,0)$, $(3,9,1,0)$, $(4,7,2,0)$ and $(5,7,5,0)$.
In this basis the action on columns is $R\oplus R$ with
$R=\left(\begin{smallmatrix}0&-1\\1&-1\end{smallmatrix}\right)$.
\end{prop}
\begin{proof}
In rational homology the deck invariants are the homology of the
quotient ball. Indeed one can subdivide equivariantly with
pointwise cell stabilizers and pass to coinvariants, an exact
operation in characteristic zero. There is no invariant class in
degree two. Thus the deck action $s$ satisfies $1+s+s^2=0$ on
the free integral lattice. This makes it a torsion-free module of
rank two over the Euclidean ring $\Z[\zeta]$, $\zeta^2+\zeta+1=0$.
It is therefore free.

Choose a shortest nonzero vector $x$. Since $sx$ has the same length
as $x$ and $s^2x=-x-sx$, one has
$\langle x,sx\rangle=-\langle x,x\rangle/2$. Multiplication by
an Eisenstein integer multiplies squared length by its norm.
Consequently $x$ is primitive over $\Z[\zeta]$ and extends to
a basis $x,y$. In the integral basis $x,sx,y,sy$ invariance gives
\eqref{eq:form}, where $u=\langle x,y\rangle$ and
$v=\langle x,sy\rangle$. Since $H_1(W)=0$ its discriminant group
is $G$. Taking the determinant and using positive definiteness gives
\begin{equation}\label{eq:norm}
              3ab-(u^2+uv+v^2)=80 .
\end{equation}

Adding $x$ or $sx$ to $y$ translates $(u,v)$ by $(2a,-a)$ or
$(-a,-a)$. In the metric of $u^2+uv+v^2$ these generate the
triangular lattice of side $\sqrt3\,a$. Subdivide a fundamental
parallelogram into two equilateral triangles. Each point lies within
the circumradius $a$ of a vertex. Thus we may assume
$u^2+uv+v^2\le a^2$. Since $b\ge a$ we obtain $2a^2\le80$.

For each $a=1,\ldots,6$ loop over $-2a\le u,v\le2a$, discard norms
greater than $a^2$, and put $b=(80+u^2+uv+v^2)/(3a)$. Retain
integral $b\ge a$ and Smith factors $1,1,80,80$. This leaves 24
tuples. Acting on the second basis element by
$\pm1,\pm s,\pm s^2$ gives six tuples for each of the four displayed
representatives. For example $y\mapsto sy$ sends $(u,v)$ to
$(v,-u-v)$. This accounts for all 24 tuples.
\end{proof}

\subsection{The full set of correction-term inequalities}
For a class $w\in\Z^4/H\Z^4$ set
\[
 N_H(w)=\min_{[v]=w}80v^tH^{-1}v,\qquad Z(x)=D(x)-80 .
\]
The spin structure on $W$ restricts to $\mathfrak s_0$.
Twisting its $\Spinc$ structure by $v$ gives Chern class $2v$
and boundary difference $[v]$. All such classes occur, since
$H^2(W)\to H^2(Y)$ is onto. By~\eqref{eq:OS} and the
grading congruence~\cite[Theorem~1.2]{OSabs}, a necessary
condition on a marking $M$ in row coordinates is
\begin{equation}\label{eq:ineq}
                   Z(x)+N_H(xM)\in160\Z_{\ge0}
                        \quad(x\in G).
\end{equation}
The modulus comes from
$d(Y,\mathfrak s_0+x)\equiv(4-4v^tH^{-1}v)/4\bmod2$.
The norm residue is independent of the lift because $H$ is even.
For comparison consider the cobordism $X$ of
Proposition~\ref{prop:spin}. Read backwards from the integral
homology sphere, each saddle contributes relative homology
concentrated in degree two, as proved in
Theorem~\ref{thm:marked} below. Hence $H_1(X)=0$. Its quotient
$S^3\times I$ has zero second homology. It is spin and its
distinguished boundary spin structure is $\mathfrak s_0$.
For this kind of equivariant cap the inequality has $-Z$ in
place of $Z$, since the outgoing end has $d=2$. The two tests
allow independent markings.

For precision, take coordinates on the quotient from Smith reduction.
If $UHV_1$ is diagonal, the final two coordinates of $Uv$ give
$[v]$. The action on covectors is inverse transpose, so in these
coordinates the column action is the lower right block of
$U(s^{-1})^t U^{-1}$ modulo 80. For each sign in the preceding
test we enumerate the two rows of $M$ using the two norm residues
modulo 160 and the mixed pairing modulo 80, exactly as for
\eqref{eq:C}. We retain unit determinants and the two possible
intertwining equations. This leaves 288 markings for each test
on each representative.

To compute $N_H$ use a rational $LDL^t$ decomposition of
$80H^{-1}$. For a fixed bound, choose the last coordinate first.
Each remaining square has a rational centre determined by the
coordinates already chosen. Clearing denominators and taking an
integer square root gives the full integer interval at that step.
Begin with bound 160 and double until every class is represented.
All omitted vectors then have greater length than some representative
of their own class. Taking the minimum in each class and testing
all $6,400$ entries for every marking gives
\begin{equation}\label{eq:pass}
\begin{array}{c@{\qquad}rrr}
\toprule
 (a,b,u,v)&\max N_H&\text{pass with } Z&\text{pass with }-Z\\
\midrule
 (1,27,1,0)&1458&24&288\\
 (3,9,1,0)&594&48&288\\
 (4,7,2,0)&504&48&288\\
 (5,7,5,0)&490&0&288\\
\bottomrule
\end{array}
\end{equation}
For a concrete marking of the first form use as discriminant
generators the last two coordinate covectors multiplied on the
right, as a pair of columns, by
$P=\left(\begin{smallmatrix}1&34\\9&57\end{smallmatrix}\right)$.
Then
\[
              M=\begin{pmatrix}38&17\\71&17\end{pmatrix}
                  \pmod {80}
\]
satisfies~\eqref{eq:ineq} with equality at 661 classes.
This example explains the need for the additional geometric data
in the next section.

\begin{remark}\label{rem:brown}
One can also see compatibility at the level of quadratic forms.
On the two indicated generators the discriminant quadratic
function of the negative lattice is $x H_0 x^t/160\bmod\Z$, where
\[
 H_0=-P^t\begin{pmatrix}2&1\\1&2\end{pmatrix}P
       \equiv\begin{pmatrix}138&143\\143&114\end{pmatrix}\pmod {160}.
\]
This is the discriminant form of~\eqref{eq:tripleA} in the
corresponding Smith coordinates, with the inverse-form convention.
The order-$16$ and order-$5$ factors in each coordinate are
generated by multiplication by $5$ and $16$ respectively.
The two exponential sums are $16$ and $-5$. To check these small
integers, count the values of the numerator for $5H_0\bmod32$
on $(\Z/16)^2$ and $16H_0\bmod10$ on $(\Z/5)^2$.
Use the counts as polynomial coefficients and reduce modulo
$\Phi_{32}$ and $\Phi_{10}$ respectively. Adding $80$ independently
to either diagonal entry of $H_0$ gives the same sums.
The normalized sum is therefore $16(-5)/80=-1$, giving Brown
invariant four modulo eight, in agreement with signature $-4$.
Both primary parts are essential to this sign.
\end{remark}

%% file: traces.tex
\section{The obstruction for a specified pair of bands}\label{sec:traces}

The marking in~\eqref{eq:ineq} was allowed to vary because a
punctured torus came with no distinguished relative cycles. Two
saddles provide exactly such cycles. The covers obtained after
one saddle determine the diagonal blocks of the dual form.

\subsection{The boundary class of a band}\label{sec:marking}
In a band box choose a common path to the two local meridians.
The product of one meridian and the inverse of the other has
exponent zero and lifts to a loop. Its class in $G$ is the
\emph{label} of the band. The meridians must use the same sense
relative to the orientation of the knot, even for oppositely
directed strands. Changing the initial sheet and exchanging the
two ends multiply the label by $\pm C^k$. Reversing both meridians
also changes the difference by such a unit.

We determine the labels in the coordinates of~\eqref{eq:D}.
Orient the edges $e_{ik}$ of the upper graph in Figure~\ref{fig:lifts}
from the central ball on sheet $k$ to the branch ball at $A_i$.
A meridian path crosses $e_{i0}$ and returns along $e_{i1}$ to
the next central ball. Its difference from the corresponding path
at $A_1$ is a cycle. Contract the unselected tree, so that the
selected edges give the coordinate columns of the intersection
vector $h$ in Section~\ref{sec:grading}.
Using $80M^{-1}h$ and the linear identification there gives
\[
\begin{array}{c|ccc}
 &k=0&k=1&k=2\\\hline
 A_0&(19,77)&(19,6)&(42,77)\\
 A_1&(0,0)&(0,0)&(0,0)\\
 A_2&(10,7)&(9,3)&(61,70)
\end{array}
\]
for the consecutive differences $e_{ik}-e_{i,k+1}$ relative to
$A_1$. Moving one column to the right is multiplication by $C$.
This fixes the action on the selected lifts.

For oriented diagram paths the affine color rule follows by
multiplying in $G\rtimes\langle C\rangle$. Two adjacent
meridian colors $a,b$ in our braid convention change by
\begin{equation}\label{eq:action}
       (a,b)\longmapsto(a+(b-a)C,a)
\end{equation}
at a positive letter and by the inverse action at a negative one.
The sign of the exponent can be checked without a choice of
longitude. On the ascending planar diagram use $C^{-1}$ for the
positive crossing step. This is the unique one of the two choices
which closes all three upper-bridge colors above. Undoing each
overpass replacement keeps the color on that overpass and uses
the two exterior colors at every replaced underpass. When reading
a segment backwards use its outgoing color. The ordered comparison
with $w$ reverses travel around the knot, changing $C^{-1}$ to $C$.
Subtract the first top color to get
\begin{equation}\label{eq:top}
             (0,0),\quad(79,58),\quad(77,15),\quad(6,14),\quad(67,17).
\end{equation}
Appendix~\ref{app:bridge} gives the intervening edge colors.
In particular these coordinates are tied to the disk system used
to compute $d$.

For a band $(i,u,j)$ act on~\eqref{eq:top} by the original prefix
of length $i$ followed by $u$ and subtract the two entries at
$|j|,|j|+1$. Read the two bands separately on the original knot,
since the unused box has just the cancelling conjugator. This last
point is important when two bands share a cut.

\subsection{The relative intersection form}
For an oriented link use the cyclic cover sending all positive
meridians to one. For $x,y$ two disjoint bands on $K$ denote their
separate outputs by $L_x,L_y$ and the common output by $J'$.
We use $x,y$ also for the labels, and $Z=D-80$ as before.

\begin{theorem}\label{thm:marked}
Suppose $J'$ is a knot, $\Sigma_3(J')$ is an integral homology
sphere and $J'$ is smoothly slice. Then the one-band groups are
finite of orders
\[
 |H_1(\Sigma_3(L_x))|=3m^2,\qquad
 |H_1(\Sigma_3(L_y))|=3n^2
\]
for positive integers $m,n$. There are integers $u,v$ satisfying
\begin{equation}\label{eq:uv}
                       u^2+uv+v^2=3mn-80
\end{equation}
such that, with $B=B(m,n,u,v)$ as in~\eqref{eq:form},
\begin{equation}\label{eq:marked}
 tBt^t+Z(t_1x+t_2xC+t_3y+t_4yC)\in160\Z_{\ge0}
                      \qquad(t\in\Z^4).
\end{equation}
\end{theorem}
\begin{proof}
Let $X$ be the three-fold cover of the reversed trace from $J'$
to $K$. The two nontrivial cube-root signatures of a slice knot
vanish. By~\cite[Lemma~2.2]{Bar}, $b_2(X)=4$ and
$\sign(X)=-4$. The spin structure obtained by odd branching
restricts to $\mathfrak s_0$ at $Y$.

Consider first one saddle, in a ball times an interval. Its branch
surface is the unknotted disk given by the graph of the saddle
height, so the local cover is a four-ball. At either end the cover
of the two trivial strings is a genus-two handlebody $H'$.
To see its integral generators, use the two meridians of the
strings and impose their cube relations. The resulting group is
$C_3*C_3$. In the graph of the homomorphism to $C_3$ sending both
positive meridians to one, there are three vertices with two edges
from each vertex to the next. Filling kills each of the two
three-edge cycles. The differences of parallel edges then have
sum zero and the first two differences freely generate the homology.
This describes a basis $\eta,\eta C$ of $H_1(H')$ in which $\eta$
is the meridian difference just used to label the band.

The part outside the two balls is a product relative to either
end, and the intersections with the balls are products as well.
Relative Mayer--Vietoris therefore identifies the relative groups at
each end with the sum of the two local groups $H_*(B^4,H')$,
concentrated in degree two and free of rank two per saddle.
Using the integral homology sphere end gives $H_1(X)=0$ and
$\Lambda_X=H_2(X)$ free of rank four. The same end also gives
\[
 H_2(X,Y)\ \cong\ H_2(X,\partial X)
      \ \cong\ H^2(X)\ \cong\ \Lambda_X^* .
\]
Consequently $x,xC,y,yC$ are the boundaries of an \emph{integral
basis} of the dual lattice. The exact sequence at $Y$ presents
$G$ by the absolute form, so the absolute determinant is $6,400$
and the exponent of the discriminant group is $80$.

Change signs to use positive norms. Write $G^*$ for the matrix
of the positive dual form in this relative basis. Then $80G^*$
is integral. To determine its $x$ block, reverse $y$ first.
This gives the subtrace from $\Sigma_3(J')$ to $\Sigma_3(L_x)$.
Its absolute homology in degree two has rank two and embeds
primitively in $\Lambda_X$, since the relative degree-two group
for the remaining saddle is free and the degree-three group vanishes.
It annihilates the two relative classes at $x$ by disjoint support.
By rank and primitivity it is exactly their integral annihilator.

The subtrace has zero first homology and the restriction of a
definite form is nonsingular. Its pair sequence therefore gives
finite boundary homology at $\Sigma_3(L_x)$ of order the absolute
determinant of this restriction. Use the absolute basis dual to
our relative basis. Jacobi's complementary minor identity now gives
\[
  \det(80 G^*_{xx})
    =\frac{80^2}{6400}\,|H_1(\Sigma_3(L_x))|
    =|H_1(\Sigma_3(L_x))|.
\]
Interchanging the saddles gives the other block. An invariant
symmetric integral form on $\eta,\eta C$ is
$m\left(\begin{smallmatrix}2&-1\\-1&2\end{smallmatrix}\right)$,
since $\eta C^2=-\eta-\eta C$. The determinant is $3m^2$.
Invariance of the mixed block gives $80G^*=B(m,n,u,v)$.
Since its determinant equals $80^4/6400=6400$, positive
definiteness gives~\eqref{eq:uv}.

Finally glue the branched cover of a slice disk to the $J'$ end.
It is a rational ball by the meridian filtration argument. Every
twist by a relative basis combination $t$ extends across this cap
using its spin structure, since the common boundary has $H^2=0$.
The rational intersection form is unchanged. The squared first
Chern class of the extension is $-4tBt^t/80$ and its boundary
difference is $t_1x+t_2xC+t_3y+t_4yC$. Applying~\eqref{eq:OS}
and its grading congruence gives~\eqref{eq:marked}.
\end{proof}

The theorem gives a finite way of ruling out a disk. The tests
at $e_1+e_3$ and $e_1+e_4$, after subtracting the tests at the
individual basis vectors, give
\begin{equation}\label{eq:polar}
 u\equiv\frac{Z(x)+Z(y)-Z(x+y)}2,\qquad
 v\equiv\frac{Z(x)+Z(yC)-Z(x+yC)}2\pmod {80}.
\end{equation}
Each numerator must be even. If $N=3mn-80\ge0$, completing
the square in~\eqref{eq:uv} gives
$|u|,|v|\le\sqrt{4N/3}$. For each integral pair left by these
conditions one violating vector suffices. This procedure is
unchanged by replacing either label by a signed deck translate,
since that is an integral change of the corresponding local basis.

\begin{proof}[Proof of Theorem~\ref{thm:example}]
The determinant for $r=2$ in~\eqref{eq:smallpolys} gives
$\Delta_J=1$, so $\Sigma_3(J)$ is an integral homology sphere.
The two bands have the same one-band link $J_1$. The norm of the
$r=1$ determinant at a primitive cube root is $2187=3\cdot27^2$,
so $m=n=27$. Acting on~\eqref{eq:top} by $pu$ gives first colors
$(76,2),(3,11)$. Their difference is $(73,71)$. Negating both
labels we may take
\[
                 x=y=(7,9),\quad xC=(23,30).
\]
From~\eqref{eq:D} we read $D(x)=D(xC)=26$, $D(2x)=24$ and
$D(x+xC)=26$. Thus~\eqref{eq:polar} gives
$u\equiv-26$, $v\equiv-27\pmod {80}$.
Here $N=2107$ and the bound on the absolute values is $53$ after
rounding down. Only two pairs satisfy~\eqref{eq:uv}. For each the
following table gives the vector, its norm numerator, and the value
at its actual boundary class $z$.
\[
\begin{array}{rr@{\qquad}c@{\qquad}rcr}
\toprule u&v&t&tBt^t&z&D(z)\\\midrule
 -26&53&(1,-2,-2,-3)&14&(38,1)&-94\\
 -26&-27&(-3,-1,-2,-3)&14&(33,75)&-94\\
\bottomrule
\end{array}
\]
For instance in the first row $z=-x-5xC=(38,1)$ modulo 80.
Both left sides of~\eqref{eq:marked} are $14-94-80=-160$.
This excludes a smooth disk for $J$.
\end{proof}

%% file: finite.tex
\section{A finite family of two-saddle cobordisms}\label{sec:finite}

A smooth disk at the far end of two saddles would produce a
punctured torus for $K$. Proposition~\ref{prop:cap} suggests looking
for terminals $L$ with $H_1(\Sigma_3(L);\F_2)=0$, where the
character used there is unavailable. This motivates an extra
selection condition in the following computation. It is important
that this condition is imposed by choice. It is not a necessary
condition for sliceness.

\begin{computation}\label{comp:lists}
Use the ordered pairs in Appendix~\ref{app:search}. Retain knots
with no mod-two triple-cover character whose Alexander polynomial
is a Fox--Milnor norm. The resulting lists consist of 62,228
five-braid and 120,423 six-plat records. Every recorded terminal
knot has a smooth slice obstruction.
\end{computation}

Here are the counts before and after the successive tests. The
penultimate column requires both an odd square determinant and
the stated condition on the triple cover. The last column requires
the full polynomial factorization.
\[
\begin{array}{lrrr@{\quad}rr}
\toprule
 &\max |u|&\sum |u|\le&\text{pairs}&\text{two tests}&\text{norm}\\
\midrule
 \text{five-braid}&10&18&17,148,211,552,336&296,828,198&62,228\\
 \text{two six-plats}&7&9&1,678,920,695&874,307&120,423\\
\bottomrule
\end{array}
\]
The counts include distinct markings of the same knot.
In particular the first column of counts refers to a specified
list of representatives. The five-braid construction uses a
finite key to discard repetitions, so the length limits alone
do not specify this list.

\subsection{What the marked obstruction detects}
Theorem~\ref{thm:marked} applies to the following sublists. We
compute the labels, the two one-band orders and every admissible
mixed block separately for each record. The last column needs a
different obstruction.
\begin{equation}\label{eq:tracecount}
\begin{array}{lrrrr}
\toprule
 & |H_1(\Sigma_3(L))|=1 & \text{of these, }\Delta_L=1 &
 \text{excluded by~\eqref{eq:marked}}&\text{left}\\
\midrule
 \text{five-braid}&236&115&235&1\\
 \text{two six-plats}&5,573&5,197&5,558&15\\
\bottomrule
\end{array}
\end{equation}
In particular \emph{every} trivial-polynomial record is excluded.
For a check of a single exclusion one needs just the two labels,
the integers $m,n$, the mixed entries satisfying~\eqref{eq:polar}
and~\eqref{eq:uv}, and one vector for each such pair. The vector
is verified by multiplying out the quadratic form and looking up
one entry of $D$. After independent signed deck translates and
interchange of the bands, the exclusions reduce to 91 and 75
distinct sets of these data, respectively. The last sixteen
records in~\eqref{eq:tracecount} admit the character obstruction
below, all in degree two.

\subsection{A simple root test for twisted polynomials}\label{sec:jet}
We give the details of the remaining large computation, in
particular why the finite-field test suffices. Fix a terminal knot
$L$, a prime covering degree $d$ and a distinct odd prime $q$ with
$d\mid q-1$. Write $A=H_1(\Sigma_d(L))$. Suppose $L$ is slice.
By the twisted Alexander norm theorem
\cite[Theorems~7.1, 8.1 and the remark following Theorem~8.1]{HKL},
there is a deck-invariant metabolizer $P\subset A$ such that each
nonzero character to $\Z/q$ killing $P$ gives a norm over
$k=\Q(\zeta_q)$, up to units and factors of $t-1$. Here $t$
records one turn of the lifted meridian $\mu^d$. This includes
$d=2$. If a nonzero $q$-character exists then $q\mid |A/P|$,
since $|A/P|^2=|A|$. Its character space is a nonzero invariant
subspace of the character space of $A$. The deck action splits
into eigenlines over $\F_q$. There is no invariant line of
eigenvalue one, by the transfer argument and $q\ne d$.
Thus some nontrivial eigencharacter annihilates $P$.

For each $s\ne1$ with $s^d=1$ in $\F_q$, impose the affine
crossing rule $(a,b)\mapsto(a+s(b-a),a)$ and fix one meridian
color to zero. The splitting argument of
Section~\ref{sec:characters} identifies the solutions with the
corresponding eigencharacters. If this based system has nullity
$e_s$, we check exactly $(q^{e_s}-1)/(q-1)$ distinct projective
lines. Multiplying a character by a unit applies a Galois
automorphism commuting with the norm involution. One obstruction
per line therefore suffices.

Let $T_d$ have ones on the superdiagonal, $t$ in position $(d,1)$,
and zeros elsewhere. For a meridian of color $a$ use
\[
 \rho(x_a)=\diag(\zeta_q^a,\zeta_q^{sa},\ldots,
                       \zeta_q^{s^{d-1}a})T_d .
\]
Conjugation by $T_d$ rotates the exponents. Since $T_d^d=tI$,
these are the induced matrices in the cover variable. At a
Wirtinger relation $xy=zw$ take the row
\[
            dx+\rho(x)dy-dz-\rho(z)dw .
\]
Include the overarc equalities if the four edges are numbered
separately. Omit one redundant crossing or closure relation and
one meridian column block. Call the resulting square matrix $A(t)$.
Indeed the product of braid meridians is preserved, and in a
connected planar knot diagram any one Wirtinger crossing relation
follows from the others. Elimination of extra underarcs uses unit
pivots. Since $\det(\rho(x_a)-I)=\pm(t-1)$, the usual Fox
denominator and the reduction of the twisted polynomial affect
only powers of $t-1$ and units. We may therefore test the integral
Laurent determinant $F(t)=\det A(t)$ itself away from $0,1$.

\begin{lemma}\label{lem:jet}
Let $p$ be an odd prime with $q\mid p+1$. Choose an element of
order $q$ in $\F_{p^2}$ for the reduction of $\zeta_q$.
If the reduction of $F$ has a simple root $\theta\ne1$ with
$\theta^{p+1}=1$, then $F$ cannot have the form
\begin{equation}\label{eq:FM}
    a t^b(t-1)^e f(t)\overline{f(t^{-1})},
       \qquad a\in k^\times,\quad b,e\in\Z,\quad f\in k[t^{\pm1}] .
\end{equation}
\end{lemma}
\begin{proof}
At the chosen prime above $p$, complex conjugation reduces to
Frobenius, since $\zeta_q^p$ reduces to $\zeta_q^{-1}$.
In particular this prime is stable under conjugation. Work in
the corresponding discrete valuation ring. Clear any negative
power of $t-1$ and rescale $f$ to have integral coefficients
with a unit among them. Its conjugate reciprocal is primitive
as well, and so is their product, since its reduction is a product
of nonzero polynomials over a field. The adjusted scalar must
be a unit because $F$ has nonzero reduction. Now the involution
takes a root $\theta$ to $\theta^{-p}=\theta$. Its multiplicity in
the reduced product is even. The factors removed at zero and one
cannot change that multiplicity.
\end{proof}

We test simplicity directly on the matrix. Put $A_0=A(\theta)$,
$A_1=A'(\theta)$ and $N=\dim A_0$. Over the prime field, replacing
each field element by its two-by-two multiplication matrix, the two
rank conditions are
\begin{equation}\label{eq:jet}
 \rk A_0=2N-2,\qquad
 \rk\begin{pmatrix}A_0&A_1\\0&A_0\end{pmatrix}=4N-2.
\end{equation}
Indeed over the quadratic field the first condition gives a
one-dimensional kernel. Put $A_0$ in the form $\diag(I,0)$.
After the matching row and column operations the derivative
in the last corner is nonzero precisely when the determinant
has simple zero. That same entry raises the rank of the doubled
matrix from $2N-2$ to $2N-1$ over $\F_{p^2}$.

For an example take the bands $(0,\varnothing,-2)$ and
$(10,(2),-1)$ on $w$. At $d=2,q=3$ the nontrivial eigenvalue
is $s=2$ and the based space has the single projective representative
$(0,2,0,1,0)$. Take $p=11$ and let $\lambda$ satisfy
$\lambda^2+7\lambda+2=0$ over $\F_{11}$. The substitutions
$\zeta_3\mapsto7+10\lambda$ and $\theta=1+9\lambda$
give~\eqref{eq:jet} with $N=2(5+18-1)=44$.
This test detects a self-conjugate simple root. It uses a different
choice of reducing prime from the degree test of~\cite[Lemma~8.6]{HKL}.

\subsection{The characters of order nine}
Six plat representatives use the prime-power version of the norm
theorem~\cite[Theorem~3.3 and Sections~3.11, 3.20]{DG}.
Each based Fox matrix at $-1$ has determinant of absolute value
$729$ and corank one modulo three. Thus the double cover group
is cyclic of order $729$ and its only subgroup of order $27$ is
$27A$. Every character of order nine kills it.
The deck action is $-1$ and each supplied character takes a value
prime to three.

Here one must also compare the variable for the base meridian
with the variable for its double lift. We use $p=197\equiv-1\bmod9$.
For each record the image of $\zeta_9$ has order nine, and the
simple root satisfies $\theta^{99}=1$, $\theta\ne1$.
The norm-one group has order $198$, so $\theta$ has a square root
in that group. Substituting $t=T^2$ corresponds to conjugating
the induced shift by diagonal powers of $T$, where $T$ counts
the base meridian. The root remains simple because $p$ is odd.
The preferred longitude is trivial in the character system since
it bounds a lifted Seifert surface. On inverting $T^2-1$ the
peripheral torus and the filling solid torus have acyclic complexes
by contraction in the meridian direction. Thus the comparison with
zero surgery contributes no factor at the root. The proof of
Lemma~\ref{lem:jet} now applies verbatim in the ninth cyclotomic field.

\subsection{The partition of the two lists}\label{sec:partition}
For the five-braid list the character test excludes $62,110$
records, checking $70,175$ projective lines. The remaining records
consist of $115$ with $\Delta=1$ covered by~\eqref{eq:tracecount}
and three smoothly concordant to such knots. The first count
already includes some of the $235$ marked exclusions.
Indeed the character checks use degrees $2,3,5$ on
$58,520$, $3,578$, $12$ records, respectively. The largest
character prime is $18,661$.

For the plats the $114,850$ records with nontrivial triple-cover
homology reduce to $43,754$ diagram classes. We use only
Reidemeister I and II deletions followed by exact isomorphism of
spherical diagrams to form these classes. A common representative
therefore certifies the terminal knot type. The table also shows
the two kinds of integral homology sphere records, which keep their
original markings.
\begin{equation}\label{eq:partition}
\begin{array}{lrr}
\toprule
\text{Obstruction or concordance target}&\text{representatives}&
 \text{marked pairs}\\\midrule
 \text{prime character, degree }2&37,914&98,259\\
 \text{prime character, degree }3&5,387&15,241\\
 \text{prime character, degree }5&35&107\\
 \text{prime character, degree }7&2&2\\
 \text{order nine, degree }2&6&6\\
 \tau\ne0&173&600\\
 \text{annulus to a knot with }\tau\ne0&9&17\\
 \text{rational knot}&161&471\\
 \text{sum of rational knots}&15&19\\
 \text{annulus to a rational knot}&27&82\\
 \text{annulus to a knot of Theorem~\ref{thm:marked}}&25&46\\
\midrule
 \text{nontrivial triple-cover homology}&43,754&114,850\\
 \text{integral sphere, character test}& &15\\
 \text{integral sphere, marked test}& &5,558\\
\bottomrule
\end{array}
\end{equation}

We give the details for the smaller categories. A coherent saddle
from a knot to the split union of a knot and a circle, followed by
a disk on the circle, has connected oriented trace of Euler
characteristic zero. It is an annulus. For each such transfer the
moves exhibit the split circle and identify the other diagram,
including its crossing information. The 46 transfers in the last
group use six specified trivial-polynomial knots from the marked
test. This is why we need an obstruction to a disk for the terminal
knot itself. For the $\tau$ cases the knot Floer computation~\cite{HFK}
uses the resulting planar diagram and gives $|\tau|>0$.
Apply $|\tau|\le g_4$~\cite{Tau}.

For the remaining cases, the diagram maps identify numerator
closures of rational tangles, or their connected sums, up to the
indicated mirrors. A smooth slice disk gives a rational homology
ball in the double cover. The extending $\Spinc$ structures form
a coset of order $\sqrt{|H_1|}$ by the pair sequence and duality,
and $d$ vanishes on it by~\eqref{eq:OS} in both orientations.
For coprime $p>q>0$ use the lens space recursion, up to the common
orientation convention~\cite[Proposition~4.8]{OSabs},
\[
 d_{p,q}(i)=\frac{(2i+1-p-q)^2-pq}{4pq}
                 -d_{q,p\bmod q}(i\bmod q),\qquad d_{1,0}=0 .
\]
For $L(25,2)$ the only zeros are $8,13,18$, fewer than five.
For the sum of $L(15,4)$ and $L(15,2)$ the counts with like
and opposite signs are respectively zero and one, both less
than fifteen. These checks complete the partition.

The obstruction has a geometric limit. A general punctured torus
need not supply either the two local relative bases or the two
intermediate links in Theorem~\ref{thm:marked}. Even among saddle
constructions, a terminal with a mod-two character is outside this
enumeration. A genus-two section would still have to join two
punctured tori with the compatibility of
Proposition~\ref{prop:nonP}. Whether such a smooth section exists
remains open here.

%% file: appendix_data.tex
\section{Diagram data}\label{app:diagrams}

\subsection{Reading the tables}
Table~\ref{tab:words} gives the braid used in each construction.
A lower-case letter in position $i$ of the alphabet is $\sigma_i$,
and the upper-case letter is $\sigma_i^{-1}$. We give the number
of strands explicitly. For the diagrams obtained from the tabulated
KnotInfo braid by changing its starting point, conjugating or
stabilizing, we give the word \emph{after} these operations.
In particular conjugation by a half twist on $n$ strands replaces
an index $i$ by $n-i$ without changing its sign. The last
stabilization appends the signed outer generator. The input
matrices and original braid and planar diagram data are the entries
of~\cite{KI}. The knot names are attached by these diagram data.
The determinants may be calculated either from the matrices or
from the based braid determinant at $-1$.

\begin{table}[p]
\centering
\caption{Braid words used for the 43 knots. The determinant column
is the absolute value of the Alexander polynomial at $-1$.}
\label{tab:words}
\small
\setlength{\tabcolsep}{9pt}
\begin{tabular}{@{}crrl@{}}
\toprule Knot & $n$ & Determinant& Word\\\midrule
\input words.tex
\bottomrule
\end{tabular}
\end{table}

In Table~\ref{tab:bands} the entry $A_i[\mathtt{u}]\mathtt{g}$
means the band named $A$ at cut $i$ with conjugator $\mathtt{u}$
and signed central letter $\mathtt{g}$. Empty brackets are omitted.
For example the second entry in the first row gives the insertion
\[
                  A_3[\mathtt{dCaB}]\mathtt A
                  \ \longmapsto\ (4,-3,1,-2,-1,2,-1,3,-4)
\]
at cut three. Bands in a row are
in order of height, even at tied cuts. The column $r$ counts
components after $A,B$. The final triple is the number of face moves
to $U_2,U_2,U_1$ for $ABC,ABD,ABCD$, in that order.

\begin{table}[htbp]
\centering
\caption{Twenty-six applications of the third case of
Lemma~\ref{lem:interchange}. Each row is applied to the word
of Table~\ref{tab:words}.}\label{tab:bands}
\small
\setlength{\tabcolsep}{4pt}
\renewcommand{\arraystretch}{1.12}
\begin{tabular}{@{}cllllcr@{}}
\toprule
Knot &\multicolumn{4}{c}{Bands in height order}&$r$&Moves\\
\midrule
\input bands.tex
\bottomrule
\end{tabular}
\end{table}

\subsection{Planar moves and group presentations}\label{app:plans}
Use half-edges $4i+j$, where crossings and cyclic slots both start
at zero. The opposite slot is $j+2\bmod4$. Even slots are under.
In a planar diagram, equal edge labels specify the involution $a$.
For a positive braid letter the top slots in strand order are
$(3,0)$ and the bottom slots are $(2,1)$. For a negative letter
they are $(0,1)$ and $(3,2)$. Join each output to the next input
on its strand position and finally close the braid. A strand with
no crossing contributes a separate circle. Write $r$ for cyclic
successor at a crossing and $o=r^2$.

In a move $(d_1,\ldots,d_k)$ check $a r(d_i)=d_{i+1}$
cyclically and require $k$ distinct crossings. A monogon can
be deleted. For a bigon or triangle the list must contain both
parities. For the bigon this gives one arc above the other at
both crossings. For the triangle the three strand heights give
a total order. When deleting crossings, follow opposite slots
through them and record any closed component which disappears
from the pairing. For a triangle with interior edge
$x=r(d_i),y=a(x)$ put the new interior edge between $o(x)$
and $o(y)$. Reattach the old external ends at $o(x),o(y)$ to
$y,x$, respectively. Perform all three replacements at once.
These are exactly the first three Reidemeister moves. For an
inverse bigon $+(x,y)$ require the two different edges to lie
on a common face. Put the first over the second twice, append
the two crossings, and check that deletion recovers the old
diagram. In particular $AB$ for $\ka{12}{1202}$ uses $+(0,30)$.

No deletion renumbers other crossings. At each step the involution
is fixed-point free on live slots and the component count is
unchanged. For $v$ crossings and $c$ nonempty connected components
of the projection, the face count is $v+2c$. We use a sphere for
each projection component, which amounts to separating split
sublinks. For an isomorphism of connected diagrams, choose the
image of one slot and propagate along edges and rotations. Require
a bijection and a single choice of sense and height change over
the whole projection. Reversing exactly one of cyclic sense and
height gives a mirror. When an oriented identification is required,
also propagate the outgoing flags through the moves.

For a strip path $(x_0,\ldots,x_k)$ the segment from $x_i$ to
$a(x_{i+1})$ lies in their common face. The crossed edges and
visited faces are distinct. Cut the two end edges, join by the
two sides of the strip and cross the intermediate edges at the
indicated heights. With no twist the two paths start at $x_0,a(x_0)$
and arrive at $x_k,a(x_k)$ respectively. A negative half twist
adds one crossing, entering at $2,3$ and continuing the two
sides in order $1,0$ after the interchange. At every stage opposite
slots and the two ends of a live edge have opposite flags.

For $\ka{12}{631}$ the starting planar diagram is
\[
\begin{array}{rrrr@{\qquad}rrrr@{\qquad}rrrr}
1&5&2&4&3&13&4&12&5&19&6&18\\
7&16&8&17&9&20&10&21&11&3&12&2\\
13&11&14&10&15&8&16&9&17&22&18&23\\
19&1&20&24&21&14&22&15&23&6&24&7 .
\end{array}
\]
Take slot zero outgoing. After the strip in Section~\ref{sec:one}
the moves to the displayed two-component diagram are
\[
\begin{array}{l}
(2,51,22)(2,55,7)(2)(35,66,47)(22,37,58)(22,35)\\
(7,37,62)(7,46,71)(6,15,47)(7,46,29)(7,42)(24,48,55)\\
(17,48,37)(38,51,47)(38)(31,52,51)(30,45,53)(18,53,26)(26,31).
\end{array}
\]
The final map takes slot 8 to slot 0 preserving both sense and
height. For the tangle check on $\kn{12}{577}$, take the
intermediate planar diagram
\[
\begin{array}{rrrr@{\qquad}rrrr@{\qquad}rrrr}
6&10&7&9&8&18&9&17&16&8&17&7\\
20&5&21&6&4&19&5&20&18&3&19&4\\
21&11&22&10&15&23&16&22&23&15&0&14\\
13&3&14&2&1&13&2&12&11&1&12&0 .
\end{array}
\]
This is the numerator closure of Section~\ref{sec:forms}, as can
be verified by joining the east endpoints of each tangle to the
west endpoints of the next. Each next digit in a negative continued
fraction acts by a quarter turn and addition of the indicated
integer tangle, starting at the last digit. Apply
\[
 (0,27,14)(3,18,24)(0,27,22)(11,30,14)(10,18,31)(11,30,22)
\]
to obtain the tabulated diagram up to isomorphism.

For the group check start with $n$ generators for the top
meridians. Each crossing adds the next generator $q$.
Replace an incoming pair $a,b$ by $(q,a)$ with $q=aba^{-1}$
at a positive letter and by $(b,q)$ with $q=b^{-1}ab$ at a
negative one. Use relators $aba^{-1}q^{-1}$ and $b^{-1}abq^{-1}$
and append bottom-times-top-inverse in strand order. Cyclically
reduce and discard trivial words. In the lists a pair $(i,g)$
eliminates generator $g$ from relator $i$, counting relations
from zero and generators from one. The generator must occur
exactly once. Solve, substitute in all other relations, reduce
and renumber the remaining relations in order. These are Tietze
transformations. A final list of $k$ generators with no relations
therefore proves freeness of rank $k$.

\subsection{A Seifert surface with three compression systems}
\label{sec:stripmodel}
We describe the surface used in Section~\ref{sec:cut}. Take six
disks numbered from zero. In surface orientation their cyclic
lists of incident strips are
\[
\begin{array}{c|l@{\qquad}c|l}
 0&0,1,10&1&0,7,3,9,5,2,10,8\\
 2&1,6,4&3&2,6\\
 4&3,5,4&5&7,9,8 .
\end{array}
\]
Orient the strip cores from disks 1 and 2 towards the other disks,
and give each strip one half twist. Strips $7,8,9$ are positive,
the others negative. Project the source disks in their listed order
and the target disks in reverse order. To specify the projection,
split the list at disk one into its negative and positive sublists,
preserving the order in each. The two rotation systems are planar.
Their face lengths are $4,4,2,4,2$ and $2,2,2$, respectively.
Cut off disk one from each planar block and place the negative block
on the left. Join the full disk to the blocks by the stable shuffle
in which each positive strip passes under the negative strips it
must cross. Thus all strip crossings away from the twists are
specified by the seven inversions in the list at disk one.

For the boundary draw both edges of each strip and join successive
edges around each disk. The diagram reduces in 21 planar moves to
\eqref{eq:pdK} up to mirror. Its connected surface has Euler
characteristic $6-11=-5$ and one boundary component. In the order
of the eleven strips an integral cycle basis is given by the rows of
\[
 \begin{pmatrix}
1&-1&0&-1&1&0&0&0&0&0&0\\
0&0&0&-1&0&1&0&0&0&0&0\\
1&-1&-1&0&0&0&1&0&0&0&0\\
0&0&0&0&0&0&0&-1&1&0&0\\
0&0&0&0&0&0&0&-1&0&1&0\\
-1&0&0&0&0&0&0&0&0&0&1
 \end{pmatrix}.
\]
Indeed the columns numbered $4,5,6,8,9,10$ are the identity,
and the remaining edges form a tree. With $s_i$ the twist signs
and $I$ the set of inversions, the symmetric and skew parts of
the pairing on cycles are, up to sign,
\begin{align*}
 G(x,y)&=\sum s_i x_i y_i-\sum_{(i,j)\in I}(x_i y_j+x_j y_i),\\
 J(x,y)&=\tfrac12\sum_{\text{disks }d}\ \sum_{i<_d j}
                                      (x_i y_j-x_j y_i).
\end{align*}
For the first formula add the linkings with the two normal
push-offs. Disk intersections cancel, a half twist contributes
its sign and each shuffle crossing contributes the two mixed terms.
For the second formula a pair of chords on a disk gives signed
intersection one in absolute value for alternating ends and zero
otherwise, as given by the half sum. When two tracks use the same
strip their relative order reverses at the opposite disk and the
extra terms cancel. Hence $(G+J)/2$ gives~\eqref{eq:Vr}, up to
sign and transpose.

For an explicit compression take
\[
 A=(1,-1,-1,0,0,0,1,0,-1,1,0),\qquad
 B=(0,0,1,-1,1,0,-1,1,0,-1,0),\qquad C=A+B .
\]
The minor on strips 0 and 4 is one. The three pairs $(A,B)$,
$(A,C)$ and $(B,C)$ are bases of a single primitive plane,
reducing to $P$ in Proposition~\ref{prop:plane}. For each pair
$x,y$ put $|x_i|+|y_i|$ parallel tracks in strip $i$. Order the
ends consecutively around each disk, numbering from zero.
The half twist reverses track order between disks.
In the following table each two-digit string joins the two
specified ends by a chord.
\[
\begin{array}{c|cccccc}
 &0&1&2&3&4&5\\\hline
 A,B&01&07\ 12\ 36\ 45&01\ 23&03\ 12&01&01\ 23\\
 A,C&03\ 12&07\ 16\ 23\ 45&03\ 12&01&01&03\ 12\\
 B,C&01&07\ 14\ 23\ 56&03\ 12&01&03\ 12&03\ 12
\end{array}
\]
The chords are noninterleaving. Tracing them gives the indicated
cycles, whose diagrams reduce to $U_2$ in $10,4,8$ moves.
Their surface framings vanish by $G(x,x)=0$. Cutting along either
pair leaves a connected surface, since a separated component
away from the boundary would give a nontrivial signed relation
between the two cycles. Disjoint disks for the unlink thicken
using the zero framings to attach two three-dimensional $2$-handles
to $F\times I$. The new face is a punctured torus. As a check,
gluing two such compression bodies along the identical $F$ gives
first homology $H_1(F)/\langle A,B\rangle$ of rank four. The
character argument in Section~\ref{sec:cut} excludes unknottedness
even if one allows a different filling of the resulting surface.
\subsection{A one-band obstruction}
One of the nearby links illustrates why a fusion must respect the
orientation. On~\eqref{eq:pdK} put a strip along $(26,19,14,39)$
passing under and then over, with one negative half twist.
Let $L$ be the resulting oriented two-component link. Its least
genus as a section of a single connected unknotted orientable
surface is three.

Indeed, after 16 face moves and compression of the numbering,
$|\lk(L_1,L_2)|=1$. A flat fusion along $(0,1)$ gives a trefoil
up to mirror. Giving that strip an extra negative full twist gives,
up to mirror, the closed four-braid
\[
                   (-1,2,3,1,3,2,-1,2,3,1,2,-1,2).
\]
The two identifications use planar moves, with the latter checked
by bringing the two diagrams to a common diagram. The exponent
sum is seven, so the slice--Bennequin inequality~\cite{Rud} gives
slice genus at least $(7-4+1)/2=2$. Any connected surface on one
side of $L$ of genus $h$ would give a surface of genus $h+1$
after this fusion. Thus $h\ge1$. Disconnected sides are impossible,
since disjoint spanning surfaces in a ball would give linking
number zero. Gluing along two boundary circles now gives genus
at least $1+1+1=3$. Conversely double a genus-one Seifert surface
of the trefoil and attach the dual of the flat fusion by a tube.
The peripheral map for the standard genus-two surface is
onto, so this is an ordinary stabilization~\cite[Lemma~3]{BS}.
This gives the required genus-three upper bound.

\subsection{The three-bridge calculation}\label{app:bridge}
To compare the five-braid $w$ with~\eqref{eq:pdK}, use the
following sequence in the half-edge convention above:
\[
\begin{array}{l}
(14,27,23)(2,23,6)(23)+(48,36)(36,44,63)(36,51,57)\\
(33,36,55)(36)(17,52,32)(17)+(43,15)(31,64,43)\\
(47,64,60)(30,47)(14,68,43)(6,43).
\end{array}
\]
The final isomorphism sends slot 0 to slot 2 of~\eqref{eq:pdK},
preserving rotation and height. The braid orientation is opposite
to the direction of increasing edge labels.

Here are instructions for recovering the bridge projection from
the latter diagram. Record a positive visit at an overpass and a
negative visit at an underpass, numbered by crossing starting at
one. Separately record the sign of each oriented crossing.
In the following table a negative direction means temporarily
reverse the visit list. Rotate it to start at the indicated
zero-based position. The first block is a nonempty string $A$ of
overpasses followed by a visit $-u$. Move the single overpass
$u$ along the other side of this block by the rule below. For
repeated operations use position one after the first step. Undo
the temporary reversal after each operation. Delete the indicated
monogons and bigons after the batch, using crossing numbers here,
then rotate to the first positive visit preceded by a negative
one and renumber in order of positive visits.
\[
\begin{array}{c|rrrrrrrr}
 \text{position}&1&20&9&26&25&23&41&25\\
 \text{direction}&-&+&+&-&-&+&+&+\\
 \text{repetitions}&1&1&1&1&1&1&2&4\\
 \text{crossings after batch}&13&15&16&18&20&26&42&60
\end{array}
\]
In batch three delete crossing 17. In batch eight delete the
pairs $(23,47)$ and $(48,25)$ and then the singles 46 and 53.
There are no other deletions.

For the replacement give each $a\in A$ two new numbers
$a',a''$ consecutively, in order of $A$, beginning just after the
last crossing number. Their signs are minus the sign of $a$ and
the sign of $a$, respectively. Move $-u$ before $A$. Replace the
positive visit $u$ by the string of primed letters in reverse
order, then $u$, then the double-primed letters in forward order.
Replace $-a$ by $(-a'',-a,-a')$ if $a,u$ have the same crossing
sign and by its reverse otherwise. Cutting out the new overpass
and deleting the corresponding undercrossings gives the same
remaining arc as cutting out $u$ originally. The sphere test for
the visit list and the face tests at deletions verify the isotopies.

The final overpasses are the consecutive ranges $1$--$23$,
$24$--$46$ and $47$--$60$. The intervening underpasses, listed
by absolute value in order of traversal, are
\[
\begin{array}{r@{\ }l}
 B_0:&51,14,41,2,37,18,47,20,35,4,43,12,27,60,29,10,45,6,33,56,\\
 B_1:&8,31,58,25,54,21,48,17,38,1,40,15,50,23,52,13,42,3,36,19,\\
 B_2:&28,11,44,5,34,55,24,57,32,7,46,9,30,59,26,53,22,49,16,39 .
\end{array}
\]
The positive crossing signs occur at
\[
\begin{gathered}
 2,3,5,6,8,9,12,15,18,19,21,22,25,26,28,29,\\
 32,35,38,39,41,42,44,45,48,49,51,52,55,56,58,59 .
\end{gathered}
\]
The shifts to add to the initial $B$-lift indices in
\eqref{eq:sheet} are $(0,2,2)$. Number the intersections in order
of the $\alpha$ circles, first by arc and then by lift, following
each circle from the beginning of its initial cap. Delete
intersections on discarded circles and compress the surviving
numbers from zero, preserving order. At vertex $i$ number its
outgoing half-edges $4i,\ldots,4i+3$ in the order
$\alpha^+,\beta^+,\alpha^-,\beta^-$. Follow a half-edge to its
mate, then subtract the local sign from the slot modulo four.
These cycles trace the faces on the left. Sort faces by their
least half-edge, starting at zero. For example face zero is
$(0,5,156,161,222,217)$. Sort generators first by the permutation
of the $\beta$ circles, then lexicographically by their four
intersection numbers in $\alpha$ order. These conventions fix
all labels used in Section~\ref{sec:floer}.

As an intermediate check on the marking, the two edges $2i-1,2i$
of~\eqref{eq:pdK} have equal colors for $i=1,\ldots,11$. Their
successive values, before normalizing the first braid color, are
\[
\begin{gathered}
(13,72),(19,6),(19,77),(12,50),(1,4),(0,0),\\
(0,9),(7,21),(9,74),(10,7),(4,79).
\end{gathered}
\]
They are obtained by transporting the three upper colors backwards
through the preceding batches. At a triangle move keep the colors
on the six outside ends and solve the crossing equations. At a
deletion retain the colors of surviving ends. These rules also
recover~\eqref{eq:top} by following the sixteen moves above backwards.

%% file: words.tex
$10_{103}$ & 5 & 75 & \texttt{CBBBaBBaCCBcabcd}\\
$\ka{11}{135}$ & 5 & 153 & \texttt{AbAbCbAbcDcD}\\
$\ka{11}{155}$ & 6 & 171 & \texttt{DDCdbcDABccBBAe}\\
$\ka{11}{327}$ & 5 & 187 & \texttt{aabACBaBdcBccd}\\
$\kn{11}{71}$ & 5 & 63 & \texttt{cbbcaBBBaacD}\\
$\kn{11}{73}$ & 4 & 9 & \texttt{aaBBaCbbbCC}\\
$\kn{11}{75}$ & 5 & 63 & \texttt{CbbbCABBBACd}\\
$\kn{11}{167}$ & 5 & 63 & \texttt{CCbAbCbAcccbcD}\\
$\ka{12}{164}$ & 6 & 171 & \texttt{dcBccddCBacaBBBadbCDE}\\
$\ka{12}{166}$ & 5 & 171 & \texttt{abbaaBCCCdbdCd}\\
$\ka{12}{177}$ & 6 & 171 & \texttt{AeDcDEdCdCbCACb}\\
$\ka{12}{247}$ & 6 & 163 & \texttt{aBabCdEbbCdEd}\\
$\ka{12}{298}$ & 5 & 171 & \texttt{aBcDBcDaaBBB}\\
$\ka{12}{327}$ & 6 & 175 & \texttt{CCBaBDaDCbbCAbCde}\\
$\ka{12}{413}$ & 6 & 279 & \texttt{CbddCbAbCbAde}\\
$\ka{12}{449}$ & 6 & 187 & \texttt{abbcDBABcBDeDcBDE}\\
$\ka{12}{493}$ & 5 & 171 & \texttt{AbcAcDcccBcBDC}\\
$\ka{12}{631}$ & 5 & 225 & \texttt{AbbCdCaabCbDDC}\\
$\ka{12}{735}$ & 6 & 99 & \texttt{aBabcBcDcDedCdcEb}\\
$\ka{12}{750}$ & 6 & 135 & \texttt{abbcBAcDcDedCdBEcbb}\\
$\ka{12}{971}$ & 5 & 163 & \texttt{aBabCbCCbCCDcD}\\
$\ka{12}{990}$ & 6 & 225 & \texttt{cDAbcDAbDbbcBDE}\\
$\ka{12}{1019}$ & 5 & 361 & \texttt{AbCdAbCAbdCd}\\
$\ka{12}{1085}$ & 6 & 187 & \texttt{aadecDeBCDDbbCbAb}\\
$\ka{12}{1194}$ & 5 & 175 & \texttt{aBabCCbCbCbCCD}\\
$\ka{12}{1200}$ & 5 & 195 & \texttt{bCCbCCbCbaBCad}\\
$\ka{12}{1202}$ & 7 & 169 & \texttt{AbAbCBdCBedCdEfEdf}\\
$\ka{12}{1226}$ & 4 & 147 & \texttt{bbbAAAbAAbAAc}\\
$\kn{12}{147}$ & 5 & 75 & \texttt{cbBcacBBaaBCBaaBCd}\\
$\kn{12}{334}$ & 6 & 63 & \texttt{DCCdaBcBabCbCDe}\\
$\kn{12}{379}$ & 4 & 63 & \texttt{AbABcBBCaCBaB}\\
$\kn{12}{388}$ & 5 & 45 & \texttt{abCdbCdaaBBB}\\
$\kn{12}{396}$ & 6 & 67 & \texttt{dcCCAdCbAbCdcBcBCDE}\\
$\kn{12}{460}$ & 6 & 63 & \texttt{AbcDAcDBcbDCe}\\
$\kn{12}{480}$ & 5 & 81 & \texttt{AbcAcDBcbDbC}\\
$\kn{12}{524}$ & 6 & 91 & \texttt{AbcABcdEccbCdcE}\\
$\kn{12}{537}$ & 5 & 115 & \texttt{AbcdAbCbdCbdCC}\\
$\kn{12}{555}$ & 5 & 135 & \texttt{aBCDcDCBAAbbcDcB}\\
$\kn{12}{577}$ & 4 & 27 & \texttt{aBabcBcbbbCbC}\\
$\kn{12}{583}$ & 5 & 63 & \texttt{AbCdACddccdBcB}\\
$\kn{12}{737}$ & 5 & 45 & \texttt{cbaCabCbACbcBd}\\
$\kn{12}{813}$ & 5 & 81 & \texttt{AbCdABdBcBcDcD}\\
$\kn{12}{846}$ & 5 & 81 & \texttt{ABcBcBaaBcdCBd}\\

%% file: bands.tex
$10_{103}$ & $C_{0}\mathtt{c}$ & $A_{3}[\mathtt{dCaB}]\mathtt{A}$ & $D_{3}\mathtt{b}$ & $B_{9}[\mathtt{Bc}]\mathtt{b}$ & 1 & 32, 31, 28\\
$\ka{11}{135}$ & $A_{2}[\mathtt{bC}]\mathtt{B}$ & $C_{5}[\mathtt{aB}]\mathtt{a}$ & $B_{7}[\mathtt{Bc}]\mathtt{B}$ & $D_{10}[\mathtt{C}]\mathtt{B}$ & 3 & 33, 32, 35\\
$\ka{11}{155}$ & $C_{1}[\mathtt{C}]\mathtt{B}$ & $A_{6}[\mathtt{dE}]\mathtt{d}$ & $D_{11}\mathtt{b}$ & $B_{12}[\mathtt{d}]\mathtt{c}$ & 1 & 23, 28, 29\\
$\kn{11}{71}$ & $A_{1}\mathtt{B}$ & $B_{3}[\mathtt{d}]\mathtt{C}$ & $C_{7}\mathtt{C}$ & $D_{12}\mathtt{C}$ & 1 & 15, 12, 12\\
$\kn{11}{75}$ & $A_{0}\mathtt{a}$ & $C_{2}\mathtt{c}$ & $D_{5}\mathtt{D}$ & $B_{5}[\mathtt{d}]\mathtt{c}$ & 1 & 14, 10, 11\\
$\kn{11}{167}$ & $C_{1}\mathtt{B}$ & $A_{5}[\mathtt{D}]\mathtt{c}$ & $D_{6}\mathtt{B}$ & $B_{13}\mathtt{D}$ & 1 & 20, 22, 17\\
$\ka{12}{164}$ & $A_{4}[\mathtt{De}]\mathtt{d}$ & $C_{13}\mathtt{A}$ & $B_{16}[\mathtt{C}]\mathtt{B}$ & $D_{16}\mathtt{A}$ & 1 & 27, 32, 31\\
$\ka{12}{166}$ & $A_{3}[\mathtt{aaBDCb}]\mathtt{A}$ & $B_{3}[\mathtt{D}]\mathtt{C}$ & $C_{8}\mathtt{D}$ & $D_{11}\mathtt{c}$ & 1 & 24, 26, 26\\
$\ka{12}{177}$ & $A_{0}\mathtt{c}$ & $C_{0}\mathtt{E}$ & $D_{8}[\mathtt{C}]\mathtt{b}$ & $B_{9}\mathtt{c}$ & 1 & 12, 22, 14\\
$\ka{12}{298}$ & $A_{0}\mathtt{C}$ & $C_{3}\mathtt{b}$ & $B_{4}\mathtt{c}$ & $D_{5}[\mathtt{B}]\mathtt{a}$ & 1 & 13, 18, 16\\
$\ka{12}{327}$ & $C_{0}[\mathtt{cB}]\mathtt{a}$ & $A_{1}[\mathtt{dd}]\mathtt{c}$ & $D_{10}\mathtt{c}$ & $B_{12}[\mathtt{E}]\mathtt{d}$ & 1 & 35, 29, 37\\
$\ka{12}{413}$ & $A_{2}[\mathtt{dEdc}]\mathtt{B}$ & $C_{2}\mathtt{B}$ & $D_{5}[\mathtt{e}]\mathtt{D}$ & $B_{6}[\mathtt{dC}]\mathtt{B}$ & 1 & 38, 38, 44\\
$\ka{12}{493}$ & $A_{0}\mathtt{B}$ & $B_{0}\mathtt{B}$ & $C_{5}\mathtt{b}$ & $D_{9}\mathtt{d}$ & 1 & 22, 17, 18\\
$\ka{12}{1085}$ & $A_{3}[\mathtt{ecDeBCDDc}]\mathtt{B}$ & $C_{3}\mathtt{C}$ & $B_{11}[\mathtt{c}]\mathtt{B}$ & $D_{12}\mathtt{c}$ & 1 & 49, 27, 40\\
$\ka{12}{1194}$ & $C_{5}[\mathtt{B}]\mathtt{A}$ & $A_{6}[\mathtt{dd}]\mathtt{c}$ & $D_{8}[\mathtt{Dc}]\mathtt{B}$ & $B_{11}[\mathtt{DD}]\mathtt{c}$ & 1 & 28, 32, 30\\
$\ka{12}{1200}$ & $A_{3}\mathtt{D}$ & $B_{6}\mathtt{d}$ & $C_{6}\mathtt{c}$ & $D_{13}[\mathtt{C}]\mathtt{b}$ & 1 & 18, 22, 19\\
$\ka{12}{1226}$ & $C_{2}[\mathtt{b}]\mathtt{c}$ & $D_{2}\mathtt{a}$ & $A_{5}[\mathtt{CC}]\mathtt{B}$ & $B_{8}[\mathtt{c}]\mathtt{B}$ & 1 & 22, 23, 24\\
$\kn{12}{147}$ & $A_{0}[\mathtt{bb}]\mathtt{A}$ & $C_{5}\mathtt{b}$ & $B_{9}[\mathtt{dC}]\mathtt{B}$ & $D_{9}\mathtt{A}$ & 1 & 28, 26, 27\\
$\kn{12}{334}$ & $C_{0}\mathtt{A}$ & $A_{0}\mathtt{c}$ & $B_{4}[\mathtt{E}]\mathtt{D}$ & $D_{11}[\mathtt{d}]\mathtt{c}$ & 1 & 15, 26, 17\\
$\kn{12}{388}$ & $A_{1}[\mathtt{bdd}]\mathtt{C}$ & $C_{1}\mathtt{A}$ & $D_{2}\mathtt{c}$ & $B_{7}\mathtt{c}$ & 1 & 24, 15, 17\\
$\kn{12}{396}$ & $C_{6}\mathtt{c}$ & $D_{7}[\mathtt{B}]\mathtt{a}$ & $A_{8}[\mathtt{EdC}]\mathtt{B}$ & $B_{12}\mathtt{C}$ & 1 & 30, 33, 33\\
$\kn{12}{460}$ & $A_{0}\mathtt{B}$ & $C_{0}\mathtt{d}$ & $B_{4}[\mathtt{De}]\mathtt{d}$ & $D_{11}\mathtt{c}$ & 1 & 26, 15, 16\\
$\kn{12}{480}$ & $C_{0}\mathtt{a}$ & $D_{4}\mathtt{b}$ & $A_{5}[\mathtt{c}]\mathtt{B}$ & $B_{12}\mathtt{B}$ & 3 & 14, 20, 15\\
$\kn{12}{583}$ & $A_{3}\mathtt{B}$ & $C_{3}\mathtt{D}$ & $B_{8}[\mathtt{Cb}]\mathtt{A}$ & $D_{11}[\mathtt{d}]\mathtt{C}$ & 1 & 23, 29, 26\\
$\kn{12}{737}$ & $C_{5}\mathtt{B}$ & $A_{6}[\mathtt{D}]\mathtt{C}$ & $B_{7}[\mathtt{d}]\mathtt{C}$ & $D_{7}\mathtt{B}$ & 1 & 20, 20, 17\\
$\kn{12}{813}$ & $C_{1}\mathtt{B}$ & $A_{2}[\mathtt{b}]\mathtt{a}$ & $D_{2}\mathtt{c}$ & $B_{10}[\mathtt{Cb}]\mathtt{A}$ & 3 & 21, 19, 19\\

%% file: crosscheck.tex
\section{Hyperbolic structure and a torsion check}\label{app:crosscheck}

\subsection{The marked filling}
Construct the exterior of the closed braid $w$ with its meridian
marked. Give that meridian orbifold filling coefficient $(3,0)$
before taking the connected cyclic cover of degree three. The
lifted meridian is primitive in the cover and has slope $(1,0)$
in the returned basis. This constructs $\Sigma_3(K)$ with its
filling slope specified. Drilling a dual curve, filling the old
cusp and restoring the meridian of the new cusp gives the
one-cusped surgery presentation used here. We use the combinatorial
cover, drilling and retriangulation routines of SnapPy~\cite{SnapPy}.
The decorated oriented isomorphism signature, split over two lines
without intervening spaces, is
\begin{center}
\small\ttfamily
LvLvPvAvzvMvQvAMvPQQMPQQQkeghhimrpuzytqsAyywCHBIxAEEDGIGJKFKGIJK\\
wdxgrjxxmvnrnvqfrkuedhkatcvbbrfccsjvoc\_BcaB(1,0).
\end{center}
The scripts reconstruct this triangulation from the braid as well
as directly from the signature.

\begin{prop}\label{prop:volume}
The filled manifold $Y$ is hyperbolic and
$30.34253702<\vol(Y)<30.34253704$.
\end{prop}
\begin{proof}
There are 37 tetrahedra. For each shape $z$ take the principal
logarithms of $z,1/(1-z),1-1/z$. Use the edge rows and the
integral meridian row of the gluing matrix, with right sides
$2\pi i$. The edge rows sum to twice the all-ones vector,
and the three logs per tetrahedron sum to $\pi i$ in the upper
half-plane. Thus the first edge row follows from the remaining
equations. Denote the square residual function by $F$.
A row with triple $(a,b,c)$ at a tetrahedron has complex derivative
$(a-c)/z+(b-c)/(1-z)$ there.

Starting from approximate shapes, take three Newton steps and use
the midpoints $z_0$ as exact dyadic centres. Take $R$ to be the
midpoint of the inverse Jacobian computed at $z_0$. On the product
of boxes of real and imaginary radii $2^{-100}$, interval arithmetic
with 192-bit precision gives
\[
 \min_i\Im z_i>0.1495,\quad
 \|I-RF'(z)\|_\infty<2^{-60},\quad
 \|RF(z_0)\|_\infty<2^{-102}.
\]
The derivative bound implies that $R$ is invertible and
$z\mapsto z-RF(z)$ contracts the closed complex sup-norm ball
of radius $2^{-100}$ about $z_0$ into itself. This ball is contained
in the boxes. The fixed point is a positive solution with the
prescribed logarithmic angle sums. The hyperbolic gluing and
filling criterion~\cite{HIK} gives the hyperbolic structure.
Summing
$\Im\operatorname{Li}_2(z)+\arg(1-z)\log|z|$ over the same
boxes gives the stated enclosure.
\end{proof}

\subsection{A second complex}
We compare the whole grading array with a calculation on a closed
one-vertex triangulation. The numerical comparison is useful because
this calculation has no Heegaard regions or choices of differential.
To interpret it as correction terms we use the L-space result from
Section~\ref{sec:floer}.

The same marked cyclic cover, filled and retriangulated, yields
47 tetrahedra. Use one oriented representative of each edge
and face. A Smith reduction on the face boundaries gives the
classes of the edges in $G$. Lift the tetrahedra to the maximal
abelian cover by aligning them along a spanning tree of the dual
graph. Remove the tree faces and the corresponding pairs of
cells. In the remaining chain complex over $\Z[G]$ the ranks
are $(1,48,48,1)$ in degrees zero through three.

Here are the boundary conventions. An edge of class $h$ has
boundary $X^h-1$. In an oriented face $[i,j,k]$ use
$[j,k]-[i,k]+[i,j]$, each term translated by the developed
position of the initial endpoint of the chosen oriented edge.
For a nontree face choose its lift on the first incident tetrahedron.
The two lifts on its sides differ by some $h\in G$, obtained by
subtracting the positions of the same corner. Its coefficient
in the top boundary is $\pm(1-X^h)$, with sign given by the
first incidence. Check both consecutive products in the group
ring. The middle boundary at augmentation has determinant $-6400$.

For a nontrivial character $\chi$ select the first nonvanishing
entries $r,c$ of $\partial_1(\chi),\partial_3(\chi)$ respectively.
The torsion coefficient with the common sign temporarily left open is
\[
 F(\chi)=
 \frac{\operatorname{cof}_{rc}(\partial_2(\chi))}
      {\partial_{1,r}(\chi)\partial_{3,c}(\chi)} .
\]
This follows by taking the pivot edge, the nonpivot faces and the
three-cell as lifts of boundary bases. The cofactor sign absorbs
the positions of the two deleted indices. If the middle complex
has homology the numerator vanishes. Set $F(1)=0$. Varying the
cell lifts changes the torsion by a monomial, hence translates
the coefficient array. The indexing by Euler structures agrees
affinely with that by $\Spinc$ structures
\cite[Theorem~7.6 and Remark~7.9]{Mas}, \cite[(1.1)]{DM}.
We allow both overall signs and a change of basis in the comparison.

\subsection{An exact character sum}
Let $T(x)$ be the array with augmentation zero satisfying
\begin{equation}\label{eq:crt}
 6400\operatorname{cof}_{rc}(\partial_2(\chi))=
 \partial_{1,r}(\chi)\partial_{3,c}(\chi)
                     \sum_{x\in G}T(x)\chi(-x)
\end{equation}
at all nontrivial characters. It is $6,400$ times the torsion
coefficient array in these conventions. To reconstruct it evaluate
the equations over four prime fields with moduli
\[
          536872001,\quad536872321,\quad536873761,\quad536874001 .
\]
All four primes are $1\bmod80$. In the first field take the inverse
character transform and lift to centred integer representatives.
Check augmentation and~\eqref{eq:crt} for all 6,399 nontrivial
characters in every field.

For clarity, these modular checks imply the characteristic-zero
identities. Fix a pair of character exponents. The choices of
$r,c$ depend only on vanishing exponents. Multiplication by a
unit modulo 80 permutes the nontrivial characters, so every
primitive root substitution has been tested. Clear denominators
as in~\eqref{eq:crt} and reduce modulo $\Phi_{80}$. The remainder
therefore vanishes modulo each prime. Each column of the minor
has at most three monomial terms with signs, giving coefficient
$\ell^1$-bound $3^{47}$ by expansion. The product of the two
boundary entries has bound four. Among powers $X^j$ for $0\le j<80$
the maximum coefficient $\ell^1$-norm after reduction modulo
$\Phi_{80}$ is four. Hence each remainder coefficient is bounded by
\[
  4\left(6400\cdot3^{47}+4\sum_x|T(x)|\right)
                =680673647589312084345438720 .
\]
This is smaller than the product of the four primes, so each
coefficient is zero.

\subsection{Comparison of gradings}
For a rational homology sphere the difference between renormalized
Euler characteristic and signed torsion is independent of the
$\Spinc$ structure, with the appropriate global sign
\cite[Theorem~3.4]{Rus}, \cite[Theorem~12]{GW}.
The reduced group vanishes for an L-space. Thus differences of
correction terms agree up to the sign convention with twice the
torsion differences. The expected factor in the units of
\eqref{eq:D} is $2\cdot80/6400=1/40$.

The inversion-centre test of Section~\ref{sec:grading}, applied
to $T$, gives $(27,37),(27,77),(67,37),(67,77)$.
Only $b=(27,37)$ admits a symmetry satisfying~\eqref{eq:deck}
about that centre, and $T(b)=3036$.
Form $z(x)=(T(b+x)-3036)/40$. To compare with $L$, try both signs
and fix the additive constant by the minimum for each sign. Try each
spin centre and all invertible matrices taking the quadratic grading
residues to each other. For each candidate check every entry over
the integers. There are twelve matches, all satisfying
\[
 L\big(xF+(4,1)\big)=-138-z(x).
\]
One is $F=\left(\begin{smallmatrix}13&1\\1&70\end{smallmatrix}\right)$
with inverse $\left(\begin{smallmatrix}30&11\\11&17\end{smallmatrix}\right)$
modulo 80. This checks the array up to affine coordinates. The
marking of a specific band comes from the lifted disks in
Section~\ref{sec:marking}.

%% file: enumeration.tex
\section{Specifying and checking the two lists}\label{app:search}

We specify the inputs to Computation~\ref{comp:lists} independently
of the obstruction tests. In each case a band has a conjugator $u$.
Its cost is the number of letters in $u$, excluding the prefix of
the original diagram and the central operation. Each ordered pair
has two costs. The two restrictions in the table of
Section~\ref{sec:finite} apply to their maximum and sum.

\subsection{Five strands}
Start with $w$ from Theorem~\ref{thm:example}. An index $i$ runs
from 0 to 13. If $p_i$ is the prefix of length $i$, the band
$(i,u,j)$ contributes
\[
              b(i,u,j)=(p_i u)\sigma_{|j|}^{\operatorname{sgn}j}
                              (p_i u)^{-1}
\]
at the top.
Use $b_1b_2w$ in that order even when the first cut is larger.
This convention fixes the relative position of the two lifted arcs.

Here is the exact representative selection. Use the unreduced
Burau block $\left(\begin{smallmatrix}1-t&t\\1&0\end{smallmatrix}\right)$,
multiplying in written order. For a conjugated generator evaluate
at $t=4\bmod1,000,003$, subtract the identity, and read the
25 least nonnegative residues in row order. Starting with $h=13849$,
replace $h$ at each entry $x$ by
\[
                ((h\mathbin{\mathrm{xor}}x)\,1099511628211)
                           \bmod 2^{64}.
\]
Use the final integer as key. The queue starts with the four
positive generators with empty conjugators, in increasing order.
For a new key, prepend each of $1,-1,2,-2,3,-3,4,-4$ to the
conjugator in turn. In processing a word, append a letter by
looking back past commuting letters and cancelling an inverse
at the first noncommuting position if present. Enqueue only a
length increase and stop extending at length ten. At each new
local key apply the fourteen prefixes, in increasing order and
with the two signs of the central generator in positive then
negative order. Use a second, global set of keys for these
prefixed bands. The numbers first retained at costs zero to ten
are
\[
\begin{gathered}
44,\ 64,\ 230,\ 836,\ 3024,\ 10998,\ 39960,\ 145154,\\
527380,\ 1917206,\ 6976004 .
\end{gathered}
\]
These rules define the representative list even in the event of
key collisions. In particular the calculation needs no faithfulness
assumption about a specialized Burau representation.

\subsection{A determinant update}
The large number of pairs makes a useful simplification possible.
At $-1$ work in the four-dimensional space spanned by consecutive
sums of coordinate vectors in $\Z^5$. With $J_{i+1,i}=1$,
$J_{i,i+1}=-1$ and other entries zero, the signed generators act
as $I+\epsilon e_i e_i^tJ$. Indeed on the original five colors
the block adds the difference of two adjacent entries to both,
with sign $\epsilon$. In the indicated basis this difference is
the corresponding row of $J$. Let $W$ be the matrix of $w$.
Then $\det(I-W)=-187$ and
\[
 G=187J(I-W)^{-1}=
 \begin{pmatrix}
 -103&-175&9&11\\
 12&-25&-159&55\\
 9&28&21&-99\\
 11&55&88&-121
 \end{pmatrix},\qquad 187JW(I-W)^{-1}=G^t.
\]
For a prefixed band let $v$ be the image of $e_{|j|}$ by its
conjugator, including the prefix. The band acts by
$S=I+\epsilon vv^tJ$. Put
$a_i=187\epsilon_i-v_i^tGv_i$ and $b_{ij}=v_i^tGv_j$.
Since $\det S_i=1$,
\begin{align*}
 \det(I-S_i S_j W)
 &=\det(S_i^{-1}-S_j W)\\
 &=\det(I-W-\epsilon_i v_i v_i^t J-\epsilon_j v_j v_j^t JW).
\end{align*}
The two by two determinant lemma gives the two equal mixed
factors $b_{ij}$ by the transpose identity above. In the symmetric
Alexander normalization the signed value at $-1$ is therefore
\begin{equation}\label{eq:fast}
                         (a_i a_j-b_{ij}^2)/187 .
\end{equation}
For the normalization, the unreduced cofactor deleting the first
row and column is multiplied by $t^{(4-\operatorname{wr})/2}$
for a five-strand knot. At $-1$ this cofactor agrees with
the determinant on the four-dimensional subspace, since the
alternating sum of the five entries of the constant vector is one.
The writhe of $w$ is four and the extra sign for two letters is
$-\epsilon_i\epsilon_j$.

A norm $\Delta(t)=f(t)f(t^{-1})$ normalized by $\Delta(1)=1$
has positive odd square value at $-1$. The two $a$'s are even
(also checked individually). For a positive odd square the numerator
of~\eqref{eq:fast} is $3\bmod8$, so $b_{ij}$ is odd and
$a_i a_j\equiv4\bmod8$. Hence both $a$'s are $2\bmod4$ and have
the same sign. Further, $|b_{ij}|$ cannot exceed $\max|a|$,
which is $2,763,626$ at the largest radius. The accelerated
calculation uses the low 32 bits of the dot product for a preliminary
test. A true solution is in this signed range. Every emitted
candidate is checked with full precision. The square-root estimate
is adjusted by integer comparisons. Blocks exceeding the output
capacity are subdivided and repeated.

For the mod-two test evaluate the full based cofactor in $\F_4$
at $q^2+q+1=0$. The matrix at the original knot is singular,
so we tabulate the ordinary product for every pair of the at most
80 specialized band matrices. For the remaining records evaluate
at $t+t^{-1}=-1,0,1$ in the corresponding quadratic integer
rings. A norm must be nonnegative and each inert prime must occur
to even valuation. These are the Eisenstein, Gaussian and
Eisenstein tests respectively. For the sign test use
$t+t^{-1}=j/8$, $-15\le j\le15$ with $8\nmid j$, clearing
denominators in the recurrence for $t^k+t^{-k}$. All these tests
precede factorization. For a reciprocal integral polynomial we
factor over $\Z$, pair the nonreciprocal factors with their
reversals and require even multiplicities of the self-reciprocal
factors. Finally multiply out the proposed factor and its reversal.

The five disjoint stages take each new range minus all preceding
ones. Thus the fourth stage has costs summing to 17 or 18, and
the fifth has maximum cost ten. The column headed \emph{sign}
includes the three quadratic norm tests.
\[
\begin{array}{rr@{\quad}rrr}
\toprule
\text{radius}&\text{total limit}&\text{square and }\F_4&
         \text{sign}&\text{factorization}\\\midrule
7&12&565,051&16,988&5,424\\
8&14&3,841,188&64,343&8,072\\
9&16&31,270,335&339,898&16,377\\
9&18&92,181,668&674,592&8,009\\
10&18&168,969,956&1,319,304&24,346\\\bottomrule
\end{array}
\]
As controls we compute the original full matrices directly on
the $114,244$ pairs at radius two and $1,378,276$ pairs at
radius three, with total limits four and six. These give 67 and
550 records after the first two tests. The endpoint checks
reconstruct the entire braid and recompute its Alexander polynomial
independently of~\eqref{eq:fast}.

\subsection{The two six-plats}
For the plat descriptions alone number the positions left to right.
A positive symbol means that the top left strand passes over the
top right one. Equal edge labels at the top and bottom of a row
are joined by noncrossing arcs. We subtract one from the edge labels
of~\eqref{eq:pdK}. The two descriptions are
\[
\begin{array}{c@{\quad}c@{\quad}c}
\toprule
 \text{top}&\text{word}&\text{bottom}\\\midrule
 (5,0,0,14,14,5)&(-1,-3,2,-3,4,-3,4,-5,4,-3,2)&(1,1,17,11,11,17)\\
 (0,0,14,14,9,9)&(-4,-2,3,-4,5,-2,1,-2,3,3,-2)&(5,5,18,10,10,18)\\
\bottomrule
\end{array}
\]
For a positive symbol the crossing slots in order are top right,
top left, bottom left, bottom right. For a negative symbol use
top left, bottom left, bottom right, top right. At each step exactly
one unused crossing of~\eqref{eq:pdK} matches the two incoming
edges, allowing rotation by two slots. This recovers the displayed
bottom rows after all eleven crossings.

Start with the five adjacent positive generators. Extend a
conjugator by prepending a letter, trying the positive indices
in increasing order and then their negatives in the same order.
Omit immediate cancellations. Retain the first representative
of each distinct Artin action of the conjugated positive generator
on the free group of rank six. The counts at radii zero to seven are
\[
                     5,\ 8,\ 28,\ 102,\ 390,\ 1508,\ 5888,\ 23202 .
\]
For each representative and each cut from zero through eleven,
propagate the original directions through its conjugator. Like
directions permit either sign of crossing. Opposite directions
give an upper cap and lower cup. Either replacement preserves
the original directions below the box after the inverse conjugator.
This gives $525,958$ and $520,762$ bands. Use nondecreasing cuts,
allowing both orders at a tie, with sum of costs at most nine.

For clarity, the cap operation can be treated in the same linear
calculation as a crossing. At $t=-1$ let $T$ insert the two free
top colors, with the other normalized to zero. Write $B$ for
the original braid action and $R$ for two bottom differences.
Put $P=RBT$, $D_0=\det P=\pm187$. For the prefix through a
conjugator with action $H$, put
\[
       u=H^{-1}(e_k+e_{k+1}),\qquad
       v=(e_k-e_{k+1})^tH .
\]
A band adds $u z$ to the initial vector and imposes
$v x-\epsilon z=0$ on its input. Here $\epsilon=\pm1$ for a
crossing and zero for a cap. In the latter case $z$ is the new
cup color minus the common input color. For two bands in order,
use variables for the two top colors and the two increments.
The four by four presentation is
\[
 \begin{pmatrix}
 P & RBu_1 & RBu_2\\
 v_1T&-\epsilon_1&0\\
 v_2T&v_2u_1&-\epsilon_2
 \end{pmatrix}.
\]
Eliminate $P$ and multiply the two by two Schur complement by
$D_0$. Its absolute determinant divided by $187$ is the desired
determinant. The two off-diagonal entries agree. For instance
this may be checked bilinearly on the five adjacent sums $u$,
which span the subspace of alternating sum zero. On this subspace
$v^t=Ju$ with $J_{ij}=(-1)^{j-i-1}$ for $i<j$ and $J$ skew.
The program checks this identity on every listed band and the
mixed equality on the five basis vectors.

At general $t$ use one variable per top arc, fixing the first to
zero. If $a$ is the over color and $b$ the incoming under color,
the outgoing under color is $a+t^e(b-a)$, where $e$ is the
symbol sign times the direction of the over strand (down is $+1$).
A cap imposes one equality and introduces one new cup variable.
Use two bottom equalities. The third follows from the product
relation on the punctured sphere. This is Wirtinger elimination
by unit pivots. At $t=1$ the based coloring space simply records
components modulo constants, so odd determinant at $-1$ detects
a knot. At a primitive cube root the same presentation, using
the basis $1,t$ of $\Z[t]/(t^2+t+1)$, computes the branched
cover order as the absolute norm of the determinant. To see the
last assertion, lift the meridian edges to the cyclic cover and
kill the sum of their three translates by filling. Two lifts of
the reference meridian form a tree and the third is killed by
its sum relation. The other edges have exactly the indicated
module of two translates. The lifted crossing relations give the
displayed affine rule. This applies also to the separate one-band
links of Theorem~\ref{thm:marked}.

Of $1,678,920,695$ ordered pairs, $827,597,746$ give knots and
$2,944,042$ have odd square determinant. The mod-two test retains
$874,307$ and full factorization retains $120,423$. The latter
have $3,357$ distinct normalized polynomials. For the actual band
labels use the edge colors of Appendix~\ref{app:bridge}, replacing
$t$ by the chosen deck action. Test both choices of generator
against the entire bottom edge row. Read the two adjacent
positive meridians just before each central operation independently
and take their difference. This includes the cap cases.

\subsection{Reproduction}
The ancillary files contain the original diagram inputs, ordered
band data, planar moves, character witnesses, integer vectors for
the marked tests and the three grading arrays. The row and column
indices of the arrays start at zero. The file \urlfile{d80.csv}
contains the integers $D$ of~\eqref{eq:D}. The program
\urlfile{run.py} verifies the individual certificates and can also
regenerate the two enumerations. The commands, dependencies and
expected counts are in \urlfile{REPRODUCE.md}. The proofs of
Theorems~\ref{thm:three} and~\ref{thm:table} use none of these
large enumerations.